\documentclass[10pt]{amsart}

\usepackage{amsfonts}
\usepackage{mathrsfs}
\usepackage{amscd}
\usepackage{amsmath}
\usepackage{amssymb}
\usepackage{latexsym}
\usepackage{lscape}
\usepackage{xypic}
\usepackage{comment}
\usepackage{amscd}
\usepackage{wasysym}  
\usepackage{stmaryrd}  
\usepackage{tikz}
\usetikzlibrary{arrows.meta}
\tikzset{
  strand vertex/.style={circle,fill=white,inner sep=1pt,minimum size=6mm},
  initial index/.style={strand vertex,draw,thin},
  strand arrow/.style={-{Stealth[length=1.6mm,width=1.2mm]},semithick}
}
\usepackage{appendix}
\usepackage{geometry}
\usepackage[nice]{nicefrac}
\usepackage{dsfont}
\usepackage{tikz-cd} 

\usepackage[pagebackref,hyperindex,linktocpage=true]{hyperref}
\hypersetup{
    colorlinks,
    linkcolor={red!50!black},
    citecolor={blue!50!black},
    urlcolor={blue!80!black}
}

\usepackage{color}

\newtheorem{thm}{Theorem}[section]

\newtheorem{prop}[thm]{Proposition}
\newtheorem{lem}[thm]{Lemma}

\newtheorem{lem-def}[thm]{Lemma-Definition}
\newtheorem{cor}[thm]{Corollary}
\newtheorem{conject}[thm]{Conjecture}

\theoremstyle{definition}

\newtheorem{ex}[thm]{Example}

\newtheorem{rmk}[thm]{Remark}
\newtheorem{dfn}[thm]{Definition}

\numberwithin{equation}{section}

\newcommand{\nc}{\newcommand}

\nc{\on}{\operatorname}
\nc{\fraka}{{\mathfrak a}} \nc{\bba}{{\mathbf a}}
\nc{\frakb}{{\mathfrak b}}
\nc{\frakc}{{\mathfrak c}}
\nc{\frakd}{{\mathfrak d}}
\nc{\frake}{{\mathfrak e}}
\nc{\frakf}{{\mathfrak f}}
\nc{\frakg}{{\mathfrak g}}
\nc{\frakh}{{\mathfrak h}}
\nc{\fraki}{{\mathfrak i}}
\nc{\frakj}{{\mathfrak j}}
\nc{\frakk}{{\mathfrak k}}
\nc{\frakl}{{\mathfrak l}}
\nc{\frakm}{{\mathfrak m}}
\nc{\frakn}{{\mathfrak n}}
\nc{\frako}{{\mathfrak o}}
\nc{\frakp}{{\mathfrak p}}
\nc{\frakq}{{\mathfrak q}}
\nc{\frakr}{{\mathfrak r}}
\nc{\fraks}{{\mathfrak s}}
\nc{\frakt}{{\mathfrak t}}
\nc{\fraku}{{\mathfrak u}}
\nc{\frakv}{{\mathfrak v}}
\nc{\frakw}{{\mathfrak w}}
\nc{\frakx}{{\mathfrak x}}
\nc{\fraky}{{\mathfrak y}}
\nc{\frakz}{{\mathfrak z}}
\nc{\frakA}{{\mathfrak A}}
\nc{\frakB}{{\mathfrak B}}
\nc{\frakC}{{\mathfrak C}}
\nc{\frakD}{{\mathfrak D}}
\nc{\frakE}{{\mathfrak E}}
\nc{\frakF}{{\mathfrak F}}
\nc{\frakG}{{\mathfrak G}}
\nc{\frakH}{{\mathfrak H}}
\nc{\frakI}{{\mathfrak I}}
\nc{\frakJ}{{\mathfrak J}}
\nc{\frakK}{{\mathfrak K}}
\nc{\frakL}{{\mathfrak L}}
\nc{\frakM}{{\mathfrak M}}
\nc{\frakN}{{\mathfrak N}}
\nc{\frakO}{{\mathfrak O}}
\nc{\frakP}{{\mathfrak P}}
\nc{\frakQ}{{\mathfrak Q}}
\nc{\frakR}{{\mathfrak R}}
\nc{\frakS}{{\mathfrak S}}
\nc{\frakT}{{\mathfrak T}}
\nc{\frakU}{{\mathfrak U}}
\nc{\frakV}{{\mathfrak V}}
\nc{\frakW}{{\mathfrak W}}
\nc{\frakX}{{\mathfrak X}}
\nc{\frakY}{{\mathfrak Y}}
\nc{\frakZ}{{\mathfrak Z}}
\nc{\bbA}{{\mathbb A}}
\nc{\bbB}{{\mathbb B}}
\nc{\bbC}{{\mathbb C}}
\nc{\bbD}{{\mathbb D}}
\nc{\bbE}{{\mathbb E}}
\nc{\bbF}{{\mathbb F}} \nc{\bbf}{{\mathbf f}}
\nc{\bbG}{{\mathbb G}}
\nc{\bbH}{{\mathbb H}}
\nc{\bbI}{{\mathbb I}}
\nc{\bbJ}{{\mathbb J}}
\nc{\bbK}{{\mathbb K}}
\nc{\bbL}{{\mathbb L}}
\nc{\bbM}{{\mathbb M}}
\nc{\bbN}{{\mathbb N}}
\nc{\bbO}{{\mathbb O}}
\nc{\bbP}{{\mathbb P}}
\nc{\bbQ}{{\mathbb Q}}
\nc{\bbR}{{\mathbb R}}
\nc{\bbS}{{\mathbb S}}
\nc{\bbT}{{\mathbb T}}
\nc{\bbU}{{\mathbb U}}
\nc{\bbV}{{\mathbb V}}
\nc{\bbW}{{\mathbb W}}
\nc{\bbX}{{\mathbb X}}
\nc{\bbY}{{\mathbb Y}}
\nc{\bbZ}{{\mathbb Z}}
\nc{\calA}{{\mathcal A}}
\nc{\calB}{{\mathcal B}}
\nc{\calC}{{\mathcal C}}
\nc{\calD}{{\mathcal D}}
\nc{\calE}{{\mathcal E}}
\nc{\calF}{{\mathcal F}}
\nc{\calG}{{\mathcal G}}
\nc{\calH}{{\mathcal H}}
\nc{\calI}{{\mathcal I}}
\nc{\calJ}{{\mathcal J}}
\nc{\calK}{{\mathcal K}}
\nc{\calL}{{\mathcal L}}
\nc{\calM}{{\mathcal M}}
\nc{\calN}{{\mathcal N}}
\nc{\calO}{{\mathcal O}}
\nc{\calP}{{\mathcal P}}
\nc{\calQ}{{\mathcal Q}}
\nc{\calR}{{\mathcal R}}
\nc{\calS}{{\mathcal S}}
\nc{\calT}{{\mathcal T}}
\nc{\calU}{{\mathcal U}}
\nc{\calV}{{\mathcal V}}
\nc{\calW}{{\mathcal W}}
\nc{\calX}{{\mathcal X}}
\nc{\calY}{{\mathcal Y}}
\nc{\calZ}{{\mathcal Z}}

\nc{\scrA}{{\mathscr A}}
\nc{\scrB}{{\mathscr B}}
\nc{\scrR}{{\mathscr R}}

\nc{\bnu}{{\bar{ \nu}}}

\nc{\olO}{\bar{\calO}}

\nc{\al}{{\alpha}} 
\nc{\be}{{\beta}}
\nc{\ga}{{\gamma}} \nc{\Ga}{{\Gamma}}
 \nc{\hGa}{\widehat{\Gamma}}
\nc{\ve}{{\varepsilon}} 
\nc{\la}{{\lambda}} \nc{\La}{{\Lambda}}
\nc{\om}{\omega} \nc{\Om}{\Omega} 
\nc{\sig}{{\sigma}} \nc{\Sig}{{\Sigma}}

\nc{\tnb}{\psi_{\rm tame}}
\nc{\oM}{\overline{{M}}}
\nc{\op}{{\on{op}}}
\nc{\ad}{{\on{ad}}}
\nc{\alg}{{\on{alg}}}
\nc{\Ad}{{\on{Ad}}}
\nc{\Adm}{{\on{Adm}}} \nc{\aff}{{\on{af}}}
\nc{\Aut}{{\on{Aut}}}
\nc{\Bun}{{\on{Bun}}}
\nc{\cha}{{\on{char}}}
\nc{\der}{{\on{der}}}
\nc{\Der}{{\on{Der}}}
\nc{\diag}{{\on{diag}}}
\nc{\End}{{\on{End}}}
\nc{\Fl}{{\calF\!\ell}}
\nc{\Tr}{{\on{Transp}}}
\nc{\TR}{{\calT\!\calR}}
\nc{\Gal}{{\on{Gal}}}
\nc{\Gr}{{\on{Gr}}}
\nc{\rH}{{\on{H}}}
\nc{\Hom}{{\on{Hom}}}
\nc{\IC}{{\on{IC}}}
\nc{\id}{{\on{id}}}
\nc{\Id}{{\on{Id}}}
\nc{\ind}{{\on{ind}}}
\nc{\Ind}{{\on{Ind}}}
\nc{\Lie}{{\on{Lie}}}
\nc{\Pic}{{\on{Pic}}}
\nc{\pr}{{\on{pr}}}
\nc{\Res}{{\on{Res}}}
\nc{\res}{{\on{res}}} \nc{\Sat}{{\on{Sat}}}
\nc{\s}{{\on{sc}}}
\nc{\drv}{{\on{der}}}
\nc{\sgn}{{\on{sgn}}}
\nc{\Spec}{{\on{Spec}}}\nc{\Spf}{\on{Spf}} 
\nc{\Sph}{\on{Sph}}
\nc{\St}{{\on{St}}}
\nc{\tr}{{\on{tr}}}
\nc{\Mod}{{\mathrm{-Mod}}}
\nc{\Hilb}{{\on{Hilb}}} 
\nc{\Ext}{{\on{Ext}}} 
\nc{\vs}{{\on{Vec}}}
\nc{\ev}{{\on{ev}}}
\nc{\nO}{{\breve{\calO}}}
\nc{\tS}{{\tilde{S}}}
\nc{\spe}{{\on{sp}}}
\nc{\loc}{{\on{loc}}}

\nc{\nscrR}{{\mathscr{R}^{\on{nr}}}}

\nc{\GL}{{\on{GL}}}
\nc{\U}{{\on{U}}}
\nc{\Gl}{\on{Gl}} 
\nc{\GSp}{{\on{GSp}}}
\nc{\gl}{{\frakg\frakl}}
\nc{\SL}{{\on{SL}}} 
\nc{\SU}{{\on{SU}}} 
\nc{\SO}{{\on{SO}}}
\nc{\PGL}{{\on{PGL}}}

\nc{\Conv}{{\on{Conv}}}
\nc{\Rep}{{\on{Rep}}}
\nc{\Dom}{{\on{Dom}}}
\nc{\red}{{\on{red}}}
\nc{\act}{{\on{act}}}
\nc{\nr}{{\on{nr}}}
\nc{\ctf}{{\on{ctf}}}

\nc{\str}{{\on{-}}} 
\nc{\os}{{\bar{s}}}
\nc{\oeta}{{\bar{\eta}}}

\nc{\hookto}{\hookrightarrow}
\nc{\longto}{\longrightarrow}
\nc{\leftto}{\leftarrow}
\nc{\onto}{\twoheadrightarrow}
\nc{\lonto}{\twoheadleftarrow}

\nc{\uG}{{\underline{G}}}
\nc{\uA}{{\underline{A}}}
\nc{\uS}{{\underline{S}}}
\nc{\uT}{{\underline{T}}}
\nc{\uM}{{\underline{M}}}
\nc{\uP}{{\underline{P}}}
\nc{\uB}{{\underline{B}}}
\nc{\uN}{{\underline{N}}}

\nc{\ucG}{{\underline{\calG}}}
\nc{\ucA}{{\underline{\calA}}}
\nc{\ucS}{{\underline{\calS}}}
\nc{\ucT}{{\underline{\calT}}}
\nc{\ucM}{{\underline{\calM}}}
\nc{\ucP}{{\underline{\calP}}}
\nc{\ucN}{{\underline{\calN}}}

\nc{\bF}{{\breve{F}}}

\nc{\oFl}{{\overline{\Fl}}} 
\nc{\bU}{{\overline{U}}}
\nc{\tGr}{{\tilde{\Gr}}}
\nc{\cGr}{\calG\! r}
\nc{\oGr}{\overline{\on{Gr}}} 
\nc{\ocGr}{\overline{\calG\! r}}
\nc{\co}{{\colon}}
\nc{\sch}[1]{(Sch/{#1})}
\nc{\HypLoc}[1]{HypLoc({#1})}

\nc{\ohtimes}{\stackrel{!}{\otimes}}
\nc{\boxtilde}{\widetilde{\boxtimes}}
\nc{\vstar}{{\varhexstar}}

\nc{\Div}{\on{Div}}

\nc{\bslash}{\backslash}
\nc{\algQl}{{\bar{\bbQ}_\ell}}
\nc{\sF}{{\bar{F}}}
\nc{\nF}{{\breve{F}}}
\nc{\nW}{{W^{\on{nr}}}}
\nc{\sk}{{\bar{k}}}
\nc{\cont}{\on{c}}
\nc{\Supp}{\on{Supp}}
\nc{\blt}{\bullet}  
\nc{\dom}{\on{dom}}
\nc{\scon}{{\on{sc}}} 
\nc{\Affine}{\on{Aff}} 
\nc{\nscrA}{\mathscr{A}^{\on{nr}}} 
\nc{\nfraka}{{\bbf^{\on{nr}}}}
\nc{\ran}{{\rangle}}
\nc{\lan}{{\langle}}
\nc{\bk}{{\bar{k}}}
\nc{\tF}{{\tilde{F}}}
\nc{\sS}{{\bar{S}}}
\nc{\LG}{{^\text{L}\hspace{-0.04cm}G}}
\nc{\LL}{{^\text{L}\hspace{-0.07cm}L}}

\nc{\pot}[1]{ [\hspace{-0,5mm}[ {#1} ]\hspace{-0,5mm}] }
\nc{\rpot}[1]{ (\hspace{-0,7mm}( {#1} )\hspace{-0,7mm}) }

\nc{\defined}{\hspace{0.1cm}\stackrel{\text{\tiny \rm def}}{=}\hspace{0.1cm}}

\begin{document}

\title{Uniform Lifting of Points on Local Models with Prescribed Residue Fields}
\author{Qihang Li}

\address{Yau Mathematical Sciences Center, Tsinghua University, Haidian District, Beijing, China}
\email{mathlqh@mail.tsinghua.edu.cn}

\maketitle

\begin{abstract}
We study the lifting of points in the special fibers of local models of Shimura varieties without extending their residue fields. For each generalized Pappas--Zhu local model attached to a split connected reductive group, we prove the existence of a uniform ramification bound $N$. For every finite extension $k$ of the base residue field, every $k$-point of the special fiber lifts over every complete DVR extending the base DVR with residue field $k$ and relative ramification index at least $N$. For the standard minuscule local models for $\mathrm{GL}_n$ and the Siegel local models for $\mathrm{GSp}_{2g}$ over $\mathbb Z_p$, we give three proofs. At Iwahori level, the strand and Grassmann necklace constructions give explicit lifts of the standard orbit representatives. The resulting numerical ramification bounds apply at every parahoric level. In particular, the Grassmann necklace construction shows that $N=n$ and $N=2g$ suffice in the two cases, respectively. The third method uses curves in the special fiber and establishes the general uniform lifting theorem. Via the local model diagram, these results also yield lifts with unchanged residue fields on the corresponding integral models of Shimura varieties.
\end{abstract}

\setcounter{tocdepth}{1}
\tableofcontents
\setcounter{section}{0}

\thispagestyle{empty}

\section{Introduction}

Let $F$ be the completion of the reflex field of a Shimura variety at a place above a prime number $p$, and fix a level subgroup $K_p$ at $p$. A basic question in the study of the arithmetic of the variety is how to extend it from $\Spec(F)$ to an integral model over $\Spec(\mathcal O_F)$. For a large class of Shimura varieties, such models are known when $K_p$ is a \textit{parahoric} subgroup in the sense of Bruhat and Tits~\cite{BT84}, including the case of \textit{Iwahori} level. For constructions in the PEL case, see~\cite{RZ96}, and for Shimura varieties of abelian type, see~\cite{KP18,KPZ24}.

In this paper, we study the following lifting problem for integral models. Given a closed point $x$ of the special fiber of an integral model $\mathcal A$, can $x$ be lifted to an $R$-valued point of $\mathcal A$ for some extension of discrete valuation rings $\mathcal O_F \subset R$ with residue field $\kappa(x)$? The requirement that the residue field remain unchanged imposes an additional constraint beyond general lifting results such as \cite[Proposition 2.7]{M25}, which allow extensions of the residue field.

When $\mathcal A$ is smooth over $\mathcal O_F$, corresponding to the good reduction case, the existence of such lifts follows from the infinitesimal lifting property \cite[Tag 02H6]{StaPro} together with completeness. More precisely, a closed point $x$ lifts over a finite unramified extension of $\mathcal O_F$ with residue field $\kappa(x)$. In general, however, $\mathcal A$ need not be smooth over $\mathcal O_F$, and the existence of lifts requires further analysis.

A standard approach to studying bad reduction is to introduce a local model $\mathcal M$, which describes the \'etale-local singularities of $\mathcal A$. For further details, we refer to the survey~\cite{PRS}. Via the \emph{local model diagram}, the lifting problem for $\mathcal A$ can be reduced to the corresponding problem for $\mathcal M$ (see Lemma~\ref{reduce_to_local}).

For modular curves, this reduction makes it possible to see explicitly why ramification may be necessary. The relevant Shimura datum is $(\mathrm{GL}_2,\mathfrak H^\pm)$, where $\mathfrak H^\pm$ is the union of the upper and lower half-planes. When the level at $p$ is Iwahori and the prime-to-$p$ level is sufficiently small, the integral model $\mathcal A$ over $\Spec(\mathbb Z_p)$ parametrizes degree-$p$ isogenies of elliptic curves
\[
E_1 \xrightarrow{\,f\,} E_2
\]
together with the prescribed prime-to-$p$ level structure, which we suppress from the notation. If $x$ is a singular closed point of the special fiber with residue field $k$, then Oort--Tate theory applied to the kernel of the isogeny shows that $x$ has no lift over the Witt ring $W(k)$ \cite{OT}. In the corresponding local model, this obstruction can be read off directly from the equation of an affine chart.

\begin{ex}\label{Iwahori_GL_2_example}
Consider the Iwahori local model $\mathcal M$ for $\mathrm{GL}_2$ and $\mu=(1,0)$. The unique singular point of its special fiber has an affine neighborhood in $\mathcal M$ of the form
\[
U \simeq \Spec\bigl(\mathbb Z_p[x,y]/(xy-p)\bigr),
\]
where the singular point corresponds to the origin of $U_{\mathbb F_p}$. See~\cite[Example~2.4]{PRS}. This point has no lift over $\mathbb Z_p$. Indeed, any such lift would factor through $U$ and correspond to a pair $(a,b)\in\mathbb Z_p^2$ satisfying
$$
a\equiv b\equiv 0\pmod p,
\qquad ab=p.
$$
The congruences imply $ab\in p^2\mathbb Z_p$, contradicting $ab=p$.

We now interpret this obstruction in terms of the moduli problem defining $\mathcal M$. Using the standard basis in each term of the lattice chain, identify the ambient modules with
$$
V_R:=Rv_1\oplus Rv_2
$$
for a $\mathbb Z_p$-algebra $R$. Write
$$
\alpha=\operatorname{diag}(p,1),
\qquad
\beta=\operatorname{diag}(1,p).
$$
Then $\mathcal M(R)$ consists of pairs $(W_0,W_1)$ of rank-one locally direct summands of $V_R$ satisfying
$$
\alpha(W_0)\subset W_1,
\qquad
\beta(W_1)\subset W_0.
$$
These conditions are expressed by the diagram
$$
\begin{array}{ccccc}
V_R & \xrightarrow{\alpha} & V_R & \xrightarrow{\beta} & V_R\\
\cup && \cup && \cup\\
W_0 & \longrightarrow & W_1 & \longrightarrow & W_0.
\end{array}
$$
Here periodicity identifies the final submodule with $W_0$, and the composite of the two ambient maps is $p\cdot\mathrm{id}$.

The affine chart $U$ above is obtained by writing
$$
W_0=R(v_1+xv_2),
\qquad
W_1=R(yv_1+v_2).
$$
The compatibility conditions are then equivalent to $xy=p$. In particular, the singular point corresponds to
$$
(W_0,W_1)=(\mathbb F_pv_1,\mathbb F_pv_2).
$$

For the smooth point $(\mathbb F_pv_1,\mathbb F_pv_1)$, the compatibility conditions take the form
$$
\begin{array}{ccccc}
V_{\mathbb F_p}
& \xrightarrow{\operatorname{diag}(0,1)}
& V_{\mathbb F_p}
& \xrightarrow{\operatorname{diag}(1,0)}
& V_{\mathbb F_p}\\
\cup && \cup && \cup\\
\mathbb F_pv_1
& \xrightarrow{0}
& \mathbb F_pv_1
& \xrightarrow{\mathrm{id}}
& \mathbb F_pv_1.
\end{array}
$$
The naive lift $(\mathbb Z_pv_1,\mathbb Z_pv_1)$ satisfies the required compatibility conditions:
$$
\begin{array}{ccccc}
V_{\mathbb Z_p}
& \xrightarrow{\alpha}
& V_{\mathbb Z_p}
& \xrightarrow{\beta}
& V_{\mathbb Z_p}\\
\cup && \cup && \cup\\
\mathbb Z_pv_1
& \xrightarrow{p}
& \mathbb Z_pv_1
& \xrightarrow{\mathrm{id}}
& \mathbb Z_pv_1.
\end{array}
$$
The smooth point $(\mathbb F_pv_2,\mathbb F_pv_2)$ similarly admits the naive lift $(\mathbb Z_pv_2,\mathbb Z_pv_2)$.

For the singular point $(\mathbb F_pv_1,\mathbb F_pv_2)$, however, the naive lift $(\mathbb Z_pv_1,\mathbb Z_pv_2)$ fails to satisfy compatibility, since
$$
\alpha(\mathbb Z_pv_1)
=p\mathbb Z_pv_1
\not\subset \mathbb Z_pv_2.
$$
Instead, set
$$
\mathcal O:=\mathbb Z_p[\pi],
\qquad \pi^2=p.
$$
This is a totally ramified quadratic extension of $\mathbb Z_p$ with residue field $\mathbb F_p$. Define
$$
\widetilde W_0
=\mathcal O(v_1+\pi v_2),
\qquad
\widetilde W_1
=\mathcal O(v_2+\pi v_1).
$$
Both are rank-one direct summands, and their reductions are $\mathbb F_pv_1$ and $\mathbb F_pv_2$, respectively. Moreover,
$$
\begin{aligned}
\alpha(v_1+\pi v_2)
&=pv_1+\pi v_2
=\pi(v_2+\pi v_1),\\
\beta(v_2+\pi v_1)
&=pv_2+\pi v_1
=\pi(v_1+\pi v_2).
\end{aligned}
$$
Thus $(\widetilde W_0,\widetilde W_1)$ defines an $\mathcal O$-point of $\mathcal M$ lifting the singular point $(\mathbb F_p v_1,\mathbb F_p v_2)$.

The three points considered above represent the three Iwahori orbits in the special fiber. The ramified extension allows us to perturb the naive lifts by terms of positive valuation so that they satisfy the compatibility conditions while retaining the prescribed reductions.
\end{ex}

In this paper, we give positive answers to the lifting problem for local models in a range of cases, including those associated with the general linear groups $\mathrm{GL}_n$ and the symplectic similitude groups $\mathrm{GSp}_{2g}$. At Iwahori level, we give explicit algorithms for lifting the standard orbit representatives in the standard minuscule local models for $\mathrm{GL}_n$ and the Siegel local models for $\mathrm{GSp}_{2g}$. By Lemma~\ref{orbit_one_point}, the same ramification bounds suffice to lift every point of the special fiber over a finite extension of $\mathbb F_p$. As explained above, the local model diagram then yields positive answers to the lifting problem for the corresponding integral models. The main result can be summarized as follows.

\begin{thm}\label{main_theorem}
Let $F/\mathbb Q_p$ be a finite extension with ring of integers $\mathcal O$ and residue field $k$. Let $G$ be a split connected reductive group over $F$, let $\mathcal P$ be a parahoric group scheme for $G$ over $\mathcal O$ in the sense of \cite{BT84}, and let $\{\mu\}$ be a geometric conjugacy class of cocharacters of $G$. Let
$$
\mathcal M=M^{\mathrm{PZ}}_{\mathcal P,\{\mu\}}
$$
be the associated generalized Pappas--Zhu local model over $\mathcal O$ in the sense of \cite[Definition~7.1]{PZ}.

There exists an integer $N=N(\mathcal M)\ge1$ with the following property. Let $\widetilde k/k$ be any finite extension, and let $\widetilde{\mathcal O}$ be any complete DVR extending $\mathcal O$ whose residue field is identified with $\widetilde k$ over $k$. If
$$
e(\widetilde{\mathcal O}/\mathcal O)\ge N,
$$
then the reduction map
$$
\mathcal M(\widetilde{\mathcal O})\longrightarrow\mathcal M(\widetilde k)
$$
is surjective.

Suppose now that $F=\mathbb Q_p$. For the standard minuscule local models for $\mathrm{GL}_n$ with $\mu=(1^r,0^{n-r})$ and $0<r<n$, put $m=\min\{r,n-r\}$ and write
$$
n+m-1=qm+u,\qquad 0\le u<m.
$$
The strand construction and the Grassmann necklace construction give, respectively, the bounds
$$
N=q^{m-u}(q+1)^u\qquad\text{and}\qquad N=n.
$$
For $r=0$ or $r=n$, one may take $N=1$.

For the Siegel local models for $\mathrm{GSp}_{2g}$ with $\mu=(1^g,0^g)$ and $g\ge1$, the strand construction and the Grassmann necklace construction give, respectively, the bounds
$$
N=2\cdot 3^{g-1}\qquad\text{and}\qquad N=2g.
$$
\end{thm}

In particular, all points of $\mathcal M(k)$ lift over the ring of integers of a single totally and tamely ramified extension of $F$. Indeed, for any $e\ge N$ prime to $p$, one may take $F(\pi^{1/e})$, where $\pi$ is a uniformizer of $F$.

We prove Theorem~\ref{main_theorem} using three methods.

\begin{enumerate}
    \item \emph{The strand method.} For the standard minuscule local models for $\mathrm{GL}_n$ and the Siegel local models for $\mathrm{GSp}_{2g}$, we encode the coordinate changes along the lattice chain by a collection of strands. An induction on the rank of a strand constructs the required lifts and gives the first ramification bound stated for each family. For each standard orbit representative, the construction uses only the combinatorics of its strands and linear algebra over the DVR and its fraction field.
    \item \emph{The Grassmann necklace method.} For the same two families, we use results on Grassmann necklaces to construct integer matrices with prescribed conditions on their maximal minors. A diagonal rescaling of the rows then produces the required lifts. This gives the bounds $N=n$ for $\mathrm{GL}_n$ and $N=2g$ for $\mathrm{GSp}_{2g}$.
    \item \emph{Lifting via curves in the special fiber.} For every split parahoric local model covered by Theorem~\ref{main_theorem}, we first reduce to Iwahori level by Lemma~\ref{parahoric_reduce_to_Iwahori}. For each orbit of the positive loop Iwahori group in the special fiber of the Iwahori local model, we construct a curve whose value at the origin is the standard representative of that orbit and whose generic point maps into the relative smooth locus. This gives a uniform ramification bound for the original parahoric local model, although the argument does not give an explicit value in terms of the group and the cocharacter.
\end{enumerate}

For the standard Iwahori local model for $\mathrm{GL}_n$ with $\mu=(1^r,0^{n-r})$ and $0<r<n$, we use the Grassmann necklace of a standard orbit representative to give a lower bound for the ramification index of any lift of that point. These pointwise bounds imply that any uniform ramification bound $N$ as in Theorem~\ref{main_theorem} satisfies $N\geq\max\{r,n-r\}+1$. Since $N=n$ suffices, it is optimal when $r=1$ or $r=n-1$. In \S\ref{ramification_lower_bounds}, we also combine the pointwise bounds with explicit lifts to determine the minimum ramification index in two examples for $\mathrm{GL}_4$. For the Siegel Iwahori local model for $\mathrm{GSp}_{2g}$, we exhibit in every genus a point whose minimum ramification index is exactly $g+1$. Thus every uniform ramification bound is at least $g+1$. When $g=1$, we have $\mathrm{GSp}_2=\mathrm{GL}_2$, so the rank-one case of Remark~\ref{rank_one_optimality} gives the optimal uniform bound $N=2$. When $g=2$, Remark~\ref{GSp4_optimality} gives the optimal uniform bound $N=3$. We conjecture that $N=g+1$ is the optimal uniform bound in every genus (Conjecture~\ref{Siegel_optimal_ramification}).

Throughout this paper, we denote by $\mathcal O$ a complete discrete valuation ring (DVR) extending $\mathbb Z_p$, with fraction field $K$, finite residue field $k$, and uniformizer $\pi$. When the local model is defined over $\mathbb Z_p$, as in $\S\S3$--$4$, we use $\mathcal O$ for the DVR over which a lift is constructed and write $e=v_\pi(p)$ for its ramification index over $\mathbb Z_p$. When $\mathcal O$ itself denotes the base ring of the local model, we write $\widetilde{\mathcal O}$ for the complete DVR over which a lift is constructed and use tildes for the corresponding notation. In this case, $e=v_{\widetilde\pi}(\pi)$ denotes the ramification index of $\widetilde{\mathcal O}$ over $\mathcal O$.

\subsection{Acknowledgements}
The lifting problem studied in this paper arose during discussions of the counting points formula in \cite{Deeper@HLS}. Since the comparison in that work involves taking norms to $\mathbb F_p$, we initially sought to relate points of the special fiber to points of the generic fiber by asking for lifts that preserve the residue field. We ultimately chose not to use this lifting result in our work on the counting points formula. We pursue the lifting problem here in its own right. The author is grateful to Thomas J.~Haines and Beno\^it Stroh for posing the question and for many valuable discussions during their joint work. Part of this work was done while the author held an Ann G.~Wylie Dissertation Fellowship (2025) at the University of Maryland. The author is grateful to the Graduate School for its support.

\subsection{Outline}

In \S\ref{reduction_lemmas}, we reduce the lifting problem for an integral model to the corresponding problem for its local model. We then show that it suffices to work at Iwahori level and to lift one representative of each orbit of the positive loop Iwahori group. These reductions preserve the ramification bound.

In \S\ref{strand_section}, we construct lifts for the standard minuscule local models for $\mathrm{GL}_n$ and the Siegel local models for $\mathrm{GSp}_{2g}$. For $\mathrm{GL}_n$, we describe the changes of coordinates along the lattice chain by strands and construct a lift by induction on the rank of each strand. For $\mathrm{GSp}_{2g}$, we adapt the construction to produce Lagrangian subspaces, treating self-dual strands and pairs of dual strands separately.

In \S\ref{grassmann_necklace_section}, we use Grassmann necklaces to give a second construction for the same two families. We construct integer matrices with prescribed Pl\"ucker coordinates and rescale their rows to obtain lifts with ramification bounds $N=n$ and $N=2g$, respectively. In \S\ref{ramification_lower_bounds}, we also use the Pl\"ucker coordinates of an arbitrary lift to derive pointwise lower bounds and determine the minimum ramification index in two $\mathrm{GL}_4$ examples.

Finally, in \S\ref{curves_special_fiber}, we prove the uniform lifting assertion of Theorem~\ref{main_theorem} for split parahoric local models satisfying its hypotheses. After reduction to Iwahori level, we construct a curve through each standard representative whose generic point lies in the relative smooth locus. We then show how to lift the value of the curve at the origin over every complete DVR extension of sufficiently large ramification index. Taking the maximum over the finitely many representatives gives the required uniform bound.

\subsection{AI usage} The author used a large language model (LLM) to improve the readability of the manuscript throughout and to help identify relevant literature. In particular, it was only after completing the strand method that the author became aware, through the LLM, of its connection with the construction of Achar and Bourque \cite{AB}. The LLM also generated many of the tables and diagrams in the paper, including those depicting strands as directed cycles with their initial indices circled. The author takes full responsibility for the content of the article.

\section{Reduction Lemmas}\label{reduction_lemmas}

In this section, we establish several reductions for the lifting problem. We begin by showing that lifts on a local model can be transferred to the corresponding integral model through the local model diagram.

\begin{lem}\label{reduce_to_local}
Let $\mathcal O$ be a complete DVR with finite residue field $k$, and consider a local model diagram of $\mathcal O$-schemes
$$
\mathcal A \xleftarrow{f} \widetilde{\mathcal A} \xrightarrow{g} \mathcal M.
$$
Assume that $f$ is a torsor under a smooth affine group scheme $\mathcal G$ over $\mathcal O$ whose special fiber is geometrically connected, and that $g$ is smooth.

Let $\mathcal O\subset\widetilde{\mathcal O}$ be any complete DVR extension whose residue field is identified with a finite extension $\widetilde k/k$. If the reduction map
$$
\mathcal M(\widetilde{\mathcal O}) \longrightarrow \mathcal M(\widetilde k)
$$
is surjective, then so is
$$
\mathcal A(\widetilde{\mathcal O}) \longrightarrow \mathcal A(\widetilde k).
$$
In particular, any uniform ramification bound for the lifting problem on $\mathcal M$ as in Theorem \ref{main_theorem} also applies to $\mathcal A$.
\end{lem}

\begin{proof}
Let $x\in\mathcal A(\widetilde k)$. Since $\widetilde k$ is finite and $\mathcal G_{\widetilde k}$ is smooth and connected, Lang's theorem gives $H^1(\widetilde k,\mathcal G_{\widetilde k})=1$. As $f$ is a $\mathcal G$-torsor, the map $\widetilde{\mathcal A}(\widetilde k)\to\mathcal A(\widetilde k)$ is therefore surjective. Choose $y\in\widetilde{\mathcal A}(\widetilde k)$ with $f(y)=x$.

Set $z=g(y)$. By hypothesis, there exists $\widetilde z\in\mathcal M(\widetilde{\mathcal O})$ reducing to $z$. We thus have a commutative diagram
$$
\xymatrix{
\Spec(\widetilde k) \ar[r]^{y} \ar@{^{(}->}[d] & \widetilde{\mathcal A} \ar[d]^{g} \\
\Spec(\widetilde{\mathcal O}) \ar[r]_{\widetilde z} & \mathcal M .
}
$$
Since $g$ is smooth and $\widetilde{\mathcal O}$ is henselian, this diagram admits a lift $\widetilde y\colon\Spec(\widetilde{\mathcal O})\to\widetilde{\mathcal A}$ by \cite[Tag~0H74]{StaPro}, applied in affine neighborhoods of $y$ and $z$. Thus $\widetilde y$ reduces to $y$ and satisfies $g(\widetilde y)=\widetilde z$. It follows that $f(\widetilde y)\in\mathcal A(\widetilde{\mathcal O})$ reduces to $f(y)=x$. This proves surjectivity over the prescribed $\widetilde{\mathcal O}$ and hence preserves the ramification bound.
\end{proof}

We next reduce the lifting problem at parahoric level to one rational point in each orbit of a positive loop Iwahori subgroup.

\begin{lem}\label{orbit_one_point}
Let $\mathcal M$ be a split generalized Pappas--Zhu local model over $\mathcal O$ satisfying the hypotheses of Theorem~\ref{main_theorem}, and let $k$ be the residue field of $\mathcal O$. Let $\mathscr I$ be the positive loop group of an Iwahori group scheme over $k[[t]]$, chosen so that $\mathscr I$ is contained in the positive loop parahoric group acting on $\mathcal M_k$. For each $\mathscr I$-orbit $C$ in $\mathcal M_k$, choose a point $x_C\in C(k)$.

Let $\widetilde{\mathcal O}$ be a complete DVR extending $\mathcal O$ whose residue field is identified with a finite extension $\widetilde k/k$. If each $x_C$, viewed as a $\widetilde k$-point, lifts to $\mathcal M(\widetilde{\mathcal O})$, then the reduction map
$$
\mathcal M(\widetilde{\mathcal O})\longrightarrow\mathcal M(\widetilde k)
$$
is surjective. In particular, any common ramification bound for the chosen representatives applies to all points of $\mathcal M(\widetilde k)$.
\end{lem}

\begin{proof}
Let $y\in\mathcal M(\widetilde k)$. Since the group is split, the $\mathscr I$-orbits in $\mathcal M_k$ are defined over $k$. Let $C$ be the orbit such that $y\in C(\widetilde k)$. By \cite[(3.32)]{dCHL18}, every $\widetilde k$-point of $C$ is a translate of its standard representative by an element of $\mathscr I(\widetilde k)$. Applying this to both $x_C$ and $y$, we obtain $u\in\mathscr I(\widetilde k)$ such that $y=u\cdot x_C$.

We now regard $u$ as an element of the positive loop parahoric group acting on $\mathcal M_k$, via the inclusion in the statement of the lemma. By \cite[proof of Lemma~10.2, after (10.1)]{PZ}, the global positive loop group action on the parahoric local model $\mathcal M$ factors through a smooth affine jet group over $\mathcal O$ of sufficiently high order. On the special fiber, the truncation of $u$ therefore has the same action on $x_C$ as $u$ itself. Since $\widetilde{\mathcal O}$ is henselian, this truncated element lifts to a $\widetilde{\mathcal O}$-point $\widetilde u$ of the jet group by \cite[Tag~0H74]{StaPro}.

By hypothesis, choose a lift $\widetilde x_C\in\mathcal M(\widetilde{\mathcal O})$ of $x_C$. The jet group acts on $\mathcal M$ over $\mathcal O$, so $\widetilde u\cdot\widetilde x_C$ reduces to $u\cdot x_C=y$. This gives a lift of $y$ over the prescribed $\widetilde{\mathcal O}$ and proves the assertion.
\end{proof}

Finally, the following lemma reduces the lifting problem for parahoric local models to the Iwahori case.

\begin{lem}\label{parahoric_reduce_to_Iwahori}
Under the hypotheses of Theorem \ref{main_theorem}, let $\mathcal I$ be an Iwahori group scheme such that $\mathcal I(\mathcal O)\subset\mathcal P(\mathcal O)$. Let $\mathcal M_{\mathcal I}$ and $\mathcal M_{\mathcal P}$ be the local models associated with the same group $G$ and cocharacter class $\{\mu\}$. If Theorem \ref{main_theorem} holds for $\mathcal M_{\mathcal I}$, then it holds for $\mathcal M_{\mathcal P}$ with the same ramification bound.
\end{lem}

\begin{proof}
There is a natural morphism
$$
f:\mathcal M_{\mathcal I}\longrightarrow\mathcal M_{\mathcal P},
$$
which is proper and induces an isomorphism on generic fibers; see \cite[proof of Proposition~6.3 and Definition~7.1]{PZ}. Since $\mathcal M_{\mathcal P}$ is flat over $\mathcal O$, its generic fiber is dense. The image of $f$ is closed and contains the generic fiber, so $f$ is surjective.

Let $\mathscr I$ denote the corresponding positive loop Iwahori group over $k$, and let $C$ be an $\mathscr I$-orbit in $\mathcal M_{\mathcal P,k}$. Choose a geometric point of $C$ and a geometric preimage under $f_k$. By \cite[Theorem~6.12]{HR}, the reduced geometric special fiber of $\mathcal M_{\mathcal I}$ is a union of Iwahori Schubert varieties. Let $D$ be the Iwahori orbit containing the chosen geometric preimage. Since $G$ is split, $D$ is defined over $k$ and contains a standard $k$-rational representative $y$ indexed by an element of the extended affine Weyl group; see \cite[\S3.2, \S3.10]{dCHL18}. The $\mathscr I$-equivariance of $f_k$ implies that $x:=f_k(y)$ belongs to $C(k)$.

Any lift of $y$ to $\mathcal M_{\mathcal I}(\widetilde{\mathcal O})$ maps under $f$ to a lift of $x$ over the same DVR $\widetilde{\mathcal O}$. Applying Lemma~\ref{orbit_one_point} proves the assertion. This argument also applies after any finite extension of $k$, and the ramification bound remains unchanged.
\end{proof}

\section{The Strand Method} \label{strand_section}

In this section, we use the strand method to establish the lifting property for the minuscule Iwahori local models for $\mathrm{GL}_n$ and $\mathrm{GSp}_{2g}$ considered in Theorem~\ref{main_theorem}. In each case, we obtain the first ramification bound stated in that theorem. The corresponding results for arbitrary parahoric level follow from Lemma~\ref{parahoric_reduce_to_Iwahori}.

\subsection{The case of $\mathrm{GL}_n$} \label{gl_n_strand_section}

We first consider the Iwahori local model for $\mathrm{GL}_n$ associated with the cocharacter $\mu=(1^r,0^{n-r})$, where $0\le r\le n$.

Recall the moduli description of the local model $\mathcal M$ (\cite[Definition 2]{Deg@HainesNgo}, \cite[\S2.1]{PRS} and \cite[Proposition~7.2 and the following paragraph]{PZ}). Let
$$
\Lambda:=\mathbb Z_pv_1\oplus\cdots\oplus\mathbb Z_pv_n,
$$
where $v_1,\ldots,v_n$ is a chosen basis. For $0\le i\le n$, let $\Lambda_i$ be a copy of $\Lambda$, equipped with the corresponding basis. We identify $\Lambda_n$ with $\Lambda_0$ using these bases. For $0\le i<n$, define $\alpha_i:\Lambda_i\to\Lambda_{i+1}$ by
$$
\alpha_i(v_j)=
\begin{cases}
p v_j,& j=i+1,\\
v_j,& j\ne i+1.
\end{cases}
$$

We use the convention that the submodules $W_i$ have rank $r$. In \cite[\S2.1]{PRS}, the quotients have rank $r$ for the same cocharacter. The two descriptions are identified by duality, as in \cite[Lemma~4.8]{Go}.

\begin{dfn}\label{local_model_gln_def}
The local model $\mathcal M$ is the scheme over $\Spec(\mathbb Z_p)$ whose $R$-points, for a $\mathbb Z_p$-algebra $R$, are tuples $(W_0,\ldots,W_n)$, where each $W_i\subset\Lambda_i\otimes_{\mathbb Z_p}R$ is a locally direct summand of rank $r$, satisfying
$$
(\alpha_i\otimes 1)(W_i)\subset W_{i+1}\qquad(0\le i<n),
$$
with $W_n:=W_0$ under the identification $\Lambda_n\otimes_{\mathbb Z_p}R=\Lambda_0\otimes_{\mathbb Z_p}R$. Equivalently, these submodules fit into a commutative diagram
\begin{equation*}
\xymatrix@C=4.5em{
  \Lambda_0\otimes_{\mathbb{Z}_p}R \ar[r]^{\alpha_0\otimes 1}
  & \Lambda_1\otimes_{\mathbb{Z}_p}R \ar[r]
  & \cdots \ar[r]^{\alpha_{n-1}\otimes 1}
  & \Lambda_n\otimes_{\mathbb{Z}_p}R \\
  W_0 \ar[u] \ar[r]
  & W_1 \ar[u] \ar[r]
  & \cdots \ar[r]
  & W_n=W_0 \ar[u]
}
\end{equation*}
in which the vertical arrows are inclusions of locally direct summands of rank $r$ and the bottom horizontal arrows are induced by the maps $\alpha_i\otimes 1$.
\end{dfn}

Since $\alpha_{n-1}\circ\cdots\circ\alpha_0=p\,\mathrm{id}_{\Lambda_0}$, the composite along the bottom row is multiplication by $p$ on $W_0$.

By Lemma~\ref{orbit_one_point}, it suffices to construct a lift of a single representative in each Iwahori orbit. We choose the standard representatives coming from the extended affine Weyl group; see \cite[\S3.2, \S3.10]{dCHL18}. In the case of $\mathrm{GL}_n$, these representatives are tuples $(W_0,\ldots,W_n)$ in which each $W_i$ is a direct sum of $r$ coordinate lines. Define
$$
S_i:=\{j\in\{1,\ldots,n\}\mid \mathbb F_pv_j\subset W_i\}.
$$
Then
$$
W_i=\bigoplus_{j\in S_i}\mathbb F_pv_j,\qquad |S_i|=r,\qquad S_n=S_0.
$$
The compatibility conditions in Definition~\ref{local_model_gln_def} give
$$
S_i\setminus\{i+1\}\subset S_{i+1}.
$$
Since $|S_i| = |S_{i+1}| = r$, it follows that
$$
S_{i+1}=
\begin{cases}
S_i,& i+1\notin S_i,\\
(S_i\setminus\{i+1\})\cup\{a_i\},& i+1\in S_i,
\end{cases}
$$
where, in the second case, $a_i$ is uniquely determined and does not belong to $S_i\setminus\{i+1\}$. We allow $a_i=i+1$, in which case $S_{i+1}=S_i$. Thus the only possible nontrivial change is to remove $i+1$ and insert a new index. This observation is fundamental to our lifting construction.

With the indexing $I_a:=S_{a-1}$ for $1\le a\le n$, the sequence $(I_1,\ldots,I_n)$ is a \emph{Grassmann necklace} in the sense of \cite[Definition 16.1]{Po}. For convenience, we also refer to the sequence $(S_0,\ldots,S_n)$ as a Grassmann necklace. Feigin, Lanini, and P\"utz use the same necklaces to parametrize the torus-fixed points of the corresponding complex quiver Grassmannian \cite[\S3]{FLP}. In \S\ref{gln_necklace}, we use this necklace to construct an integer matrix from which we obtain a lift.

We now describe the cycles determined by these replacements. Whenever $j\in S_{j-1}$, draw an arrow $j\to a_{j-1}$. If $S_j=S_{j-1}$ and $j\in S_{j-1}$, this gives a self-loop $j\to j$. Every index occurring in the sequence has exactly one outgoing and one incoming arrow. Indeed, an index can be removed only at its own transition; if it is removed, periodicity forces it to be inserted exactly once during the same period. An index that occurs but is never removed belongs to every $S_i$ and gives a self-loop. Consequently, these arrows form a disjoint union of directed cycles.

The following two examples illustrate this construction.

\begin{ex}\label{one_loop_example}
Let $n=4$ and
$$
S_0=S_4=\{1,2\},\qquad S_1=\{2,3\},\qquad S_2=\{3,4\},\qquad S_3=\{2,4\}.
$$
The successive replacements are $1\to3$, $2\to4$, $3\to2$, and $4\to1$. Starting from either $1$ or $2$ and following these arrows, we obtain the same cycle, up to cyclic rotation:
$$
\begin{tikzpicture}[baseline=(current bounding box.center)]
\foreach \a in {90,0,-90,-180}{
  \draw[strand arrow] ({\a-20}:1.05) arc[start angle={\a-20},end angle={\a-70},radius=1.05];
}
\node[strand vertex] at (90:1.05) {$1$};
\node[strand vertex] at (0:1.05) {$3$};
\node[strand vertex] at (-90:1.05) {$2$};
\node[strand vertex] at (180:1.05) {$4$};
\end{tikzpicture}
$$
Following the replacements from $1$ through one period takes us to $2$; a second period is needed to return to $1$.
\end{ex}

\begin{ex}\label{two_loops_example}
Let $n=4$ and
$$
S_0=S_4=\{1,2\},\qquad S_1=\{2,3\},\qquad S_2=\{3,4\},\qquad S_3=\{1,4\}.
$$
The successive replacements are $1\to3$, $2\to4$, $3\to1$, and $4\to2$. Starting from $1$ and $2$, respectively, we obtain two distinct cycles:
$$
\begin{tikzpicture}[baseline=(current bounding box.center)]
\foreach \a in {90,-90}{
  \draw[strand arrow] ({\a-20}:1.05) arc[start angle={\a-20},end angle={\a-160},radius=1.05];
}
\node[strand vertex] at (90:1.05) {$1$};
\node[strand vertex] at (-90:1.05) {$3$};
\end{tikzpicture}
\qquad
\begin{tikzpicture}[baseline=(current bounding box.center)]
\foreach \a in {90,-90}{
  \draw[strand arrow] ({\a-20}:1.05) arc[start angle={\a-20},end angle={\a-160},radius=1.05];
}
\node[strand vertex] at (90:1.05) {$2$};
\node[strand vertex] at (-90:1.05) {$4$};
\end{tikzpicture}
$$
Thus, unlike Example~\ref{one_loop_example}, this example has two loops.
\end{ex}

In each cycle, we now mark the indices belonging to $S_0$. Starting from a marked index and tracing successive coordinate replacements, we eventually return to the starting index, possibly after several periods of the sequence $(S_i)$. Choosing another marked index on the same cycle gives the same cycle, up to cyclic rotation. The following definition formalizes this structure.

\begin{dfn}\label{strand_defnition}
A \emph{strand} $\mathcal S$ on $\{1,\ldots,n\}$ is a directed cycle whose vertices have pairwise distinct labels in $\{1,\ldots,n\}$, together with a nonempty subset $I(\mathcal S)$ of its vertex labels, called the \emph{initial indices}. If the cycle has at least two vertices, we require that, for every arrow $a\to b$,
$$
b\in I(\mathcal S)\quad\Longleftrightarrow\quad b<a.
$$
We also allow a single vertex $a$ with a self-loop $a\to a$; in this case, we require $I(\mathcal S)=\{a\}$. Cycles are considered up to cyclic rotation. The \emph{rank} of $\mathcal S$ is $|I(\mathcal S)|$. We draw a strand as an oriented circle with its initial indices circled.
\end{dfn}

\begin{rmk}\label{strand_terminology}
The terminology is motivated by tracking a coordinate label through successive replacements along the periodic lattice chain. Postnikov also uses the term \emph{strand} for the individual directed curves in his alternating strand diagrams \cite[Definition 14.1]{Po}. Here, a strand refers to a cycle of coordinate labels together with its distinguished initial indices.
\end{rmk}

The cyclic sequence $(S_0,\ldots,S_n)$ can be encoded by a collection of strands.

\begin{lem}\label{strand_sequence_same}
The construction above gives a bijection between cyclic sequences $(S_0,\ldots,S_n)$ satisfying
$$
S_i\subset\{1,\ldots,n\},\qquad |S_i|=r,\qquad S_n=S_0,\qquad S_{i-1}\setminus\{i\}\subset S_i\quad(1\le i\le n),
$$
and collections of strands with pairwise disjoint sets of vertex labels and total rank $r$. For each strand, its initial indices are precisely its vertex labels that belong to $S_0$. Labels not occurring in any strand belong to none of the sets $S_i$.
\end{lem}

\begin{proof}
Starting with $(S_0,\ldots,S_n)$, the preceding construction gives disjoint directed cycles. Consider an arrow $a\to b$ with $a\ne b$. The index $b$ is inserted at the transition $S_{a-1}\to S_a$ and removed at the transition $S_{b-1}\to S_b$. Thus, if $a<b$, it is absent from $S_0$, whereas if $b<a$, it is present in $S_0$. This proves the required condition on initial indices. Every nontrivial directed cycle has at least one descent, so its set of initial indices is nonempty. A self-loop corresponds to an index present in every $S_i$, and hence also satisfies the definition. Since the cycles partition all labels occurring in the sequence, the sum of their ranks is $|S_0|=r$.

Conversely, suppose that a collection of strands with pairwise disjoint vertex labels and total rank $r$ is given. Let $U$ be the union of their vertex labels, and let $\sigma:U\to U$ send each label to the next label on its strand. In particular, $\sigma(b)=b$ for a singleton strand. For $0\le i<n$, define $S_i$ as follows. Given $b\in U$, write $a=\sigma^{-1}(b)$. If $a=b$, include $b$ in every $S_i$. If $a<b$, include $b$ in $S_i$ exactly when $a\le i<b$. If $b<a$, include $b$ in $S_i$ exactly when $i<b$ or $a\le i$. No label outside $U$ is included. Finally, set $S_n=S_0$.

By the defining condition on a strand, $S_0$ is precisely the union of the initial indices. At the transition $S_{j-1}\to S_j$, for $j\in U$, the index $j$ is present and $\sigma(j)$ is absent unless $\sigma(j)=j$. The only change is therefore
$$
S_j=(S_{j-1}\setminus\{j\})\cup\{\sigma(j)\}.
$$
If $j\notin U$, then $S_j=S_{j-1}$. Consequently, all sets have cardinality $r$ and satisfy the compatibility conditions. 

The two constructions above are inverse to each other.
\end{proof}

Strands are depicted as directed loops with their initial indices circled. The following two examples show the strands corresponding to the cyclic sequences in Examples~\ref{one_loop_example} and~\ref{two_loops_example}.

\begin{ex}\label{one_strand_example}
Let $n=4$ and
$$
S_0=S_4=\{1,2\},\qquad S_1=\{2,3\},\qquad S_2=\{3,4\},\qquad S_3=\{2,4\}.
$$
The successive replacements are $1\to3$, $2\to4$, $3\to2$, and $4\to1$. They give a single strand of rank $2$, whose initial indices are $1$ and $2$:
$$
\begin{tikzpicture}[baseline=(current bounding box.center)]
\foreach \a in {90,0,-90,-180}{
  \draw[strand arrow] ({\a-20}:1.05) arc[start angle={\a-20},end angle={\a-70},radius=1.05];
}
\node[initial index] at (90:1.05) {$1$};
\node[strand vertex] at (0:1.05) {$3$};
\node[initial index] at (-90:1.05) {$2$};
\node[strand vertex] at (180:1.05) {$4$};
\end{tikzpicture}
$$
Starting from either initial index gives the same cycle, up to cyclic rotation.
\end{ex}

\begin{ex}\label{two_strands_example}
Let $n=4$ and
$$
S_0=S_4=\{1,2\},\qquad S_1=\{2,3\},\qquad S_2=\{3,4\},\qquad S_3=\{1,4\}.
$$
The successive replacements are $1\to3$, $2\to4$, $3\to1$, and $4\to2$. They give two strands of rank $1$, with initial indices $1$ and $2$, respectively:
$$
\begin{tikzpicture}[baseline=(current bounding box.center)]
\foreach \a in {90,-90}{
  \draw[strand arrow] ({\a-20}:1.05) arc[start angle={\a-20},end angle={\a-160},radius=1.05];
}
\node[initial index] at (90:1.05) {$1$};
\node[strand vertex] at (-90:1.05) {$3$};
\end{tikzpicture}
\qquad
\begin{tikzpicture}[baseline=(current bounding box.center)]
\foreach \a in {90,-90}{
  \draw[strand arrow] ({\a-20}:1.05) arc[start angle={\a-20},end angle={\a-160},radius=1.05];
}
\node[initial index] at (90:1.05) {$2$};
\node[strand vertex] at (-90:1.05) {$4$};
\end{tikzpicture}
$$
Thus, unlike Example~\ref{one_strand_example}, this example has two strands.
\end{ex}

Before proving the main result of this subsection, we reformulate the lifting problem in terms of a single subspace over the fraction field. Recall that $\mathcal O$ denotes a complete discrete valuation ring extending $\mathbb Z_p$, with ramification index $e$ over $\mathbb Z_p$, fraction field $K$, finite residue field $k$, and a uniformizer $\pi$. The transition maps $\alpha_i\otimes1$ in Definition~\ref{local_model_gln_def} are injective over $\mathcal O$ and become isomorphisms over $K$. Using their compositions, we identify each $\Lambda_i\otimes_{\mathbb Z_p}\mathcal O$ with its image in $\Lambda_n\otimes_{\mathbb Z_p}\mathcal O$. Under these identifications, the transition maps become inclusions, and we can intersect a single $K$-subspace of $\Lambda_n\otimes_{\mathbb Z_p}K$ with all these lattices.

\begin{lem}\label{GLn_subspace_version_lifting}
Let $x=(W_0,\ldots,W_{n})\in\mathcal M(k)$, where $W_n=W_0$ under the periodicity identification. Constructing a lift of $x$ to $\mathcal O$ is equivalent to finding an $r$-dimensional $K$-subspace
$$
W\subset\Lambda_n\otimes_{\mathbb Z_p}K
$$
such that, for every $0\leq i\leq n$, the intersection
$$
W\cap(\Lambda_i\otimes_{\mathbb Z_p}\mathcal O),
$$
transported back to the original copy of $\Lambda_i\otimes_{\mathbb Z_p}\mathcal O$, reduces to $W_i$ in $\Lambda_i\otimes_{\mathbb Z_p}k$.
\end{lem}

\begin{proof}
Let $W\subset\Lambda_n\otimes_{\mathbb Z_p}K$ be an $r$-dimensional $K$-subspace. For each $i$, the intersection 
$$W\cap(\Lambda_i\otimes_{\mathbb Z_p}\mathcal O)$$ is finitely generated, since it is a submodule of a finite free module over the Noetherian ring $\mathcal O$. It spans $W$ over $K$, since clearing denominators in a $K$-basis of $W$ gives a nonzero $\mathcal O$-multiple of each basis vector in the intersection. Moreover, the natural map
$$
\frac{\Lambda_i\otimes_{\mathbb Z_p}\mathcal O}{W\cap(\Lambda_i\otimes_{\mathbb Z_p}\mathcal O)}\longrightarrow\frac{\Lambda_n\otimes_{\mathbb Z_p}K}{W}
$$
is injective. The quotient on the left is therefore a finitely generated torsion-free $\mathcal O$-module, and hence is free \cite[Tag~0AUW]{StaPro}. It follows that the intersection is a direct summand of $\Lambda_i\otimes_{\mathbb Z_p}\mathcal O$ of rank $r$.

Compatibility follows from the inclusions of the lattices. For periodicity, the composition of all transition maps is multiplication by $p$, and
$$
W\cap p(\Lambda_n\otimes_{\mathbb Z_p}\mathcal O)=p\bigl(W\cap(\Lambda_n\otimes_{\mathbb Z_p}\mathcal O)\bigr).
$$
Thus, after transporting the intersections back to the original copies, the submodules at indices $0$ and $n$ agree. The intersections therefore define an $\mathcal O$-point of $\mathcal M$, which lifts $x$ if their reductions are the prescribed subspaces $W_i$.

Conversely, suppose that a lift of $x$ is given. Under the above identifications, its submodules form a nested family of rank $r$, so their $K$-spans coincide with a single $r$-dimensional subspace $W$. Each submodule equals the intersection of $W$ with the corresponding lattice: any element of this intersection has a nonzero $\mathcal O$-multiple in the submodule, and the quotient by the submodule is torsion-free because the submodule is a direct summand. This recovers the given lift and proves the equivalence.
\end{proof}

\begin{rmk}
The local model $\mathcal M$ is projective over $\mathbb Z_p$, since it is a closed subscheme of a product of classical Grassmannians. By the valuative criterion of properness \cite[Tag~0BX5]{StaPro}, every $K$-point of $\mathcal M$ extends uniquely to an $\mathcal O$-point. The intersection construction above explicitly describes this extension. The lifting problem is therefore to choose $W$ so that the resulting extension has the prescribed reduction.
\end{rmk}

Now we are ready to prove the main result of this subsection. By Lemma~\ref{strand_sequence_same}, a compatible sequence of coordinate subspaces decomposes into strands with pairwise disjoint sets of coordinates. Since the standard lattices respect this coordinate decomposition, taking intersections commutes with taking direct sums of subspaces supported on different strands. It therefore suffices to construct a subspace for each strand and then take their direct sum.

We keep the ambient coordinates $1,\ldots,n$, the basis $v_1,\ldots,v_n$, and all steps $0,\ldots,n$ throughout the construction. A strand may use only some of these coordinates. The subspace constructed for it will have zero coefficients at all coordinates outside that strand. Removing vertices from a strand in the induction does not change the ambient space or the lattice chain $(\Lambda_i)$. An explicit example of the algorithm introduced in Theorem \ref{GLn_strand_reduction} is given in Example \ref{strand_n6_r3_example}.

\begin{thm}\label{GLn_strand_reduction}
Let $\mathcal S$ be a strand of rank $r$ whose vertex labels belong to $\{1,\ldots,n\}$, and let $(S_0,\ldots,S_n)$ be its associated coordinate sequence by Lemma \ref{strand_sequence_same}. There exists an integer $N>0$ such that, for every $\mathcal O$ with ramification index $e\geq N$, one can construct an $r$-dimensional subspace $W\subset\Lambda_n\otimes_{\mathbb Z_p}K$, supported on the coordinates of $\mathcal S$, whose lattice intersections recover this sequence.

For a singleton strand, one may take $N=1$. Otherwise, writing
$$
n+r-1=qr+u,\qquad 0\leq u<r,
$$
the construction gives a threshold satisfying
$$
N\leq q^{r-u}(q+1)^u.
$$
\end{thm}

\begin{proof}
We construct $N$ and $W$ by induction on $r$, for all strands with labels in the fixed set $\{1,\ldots,n\}$. We prove the stronger statement that, for every integer $M\geq1$, if $e\geq MN$, then $W$ is supported on the coordinates of the strand and each intersection has an $\mathcal O$-basis congruent modulo $\pi^M$ to the prescribed coordinate basis. Taking $M=1$ gives the required lift.

Throughout the construction, $v_1,\ldots,v_n$ denote the fixed basis of $\Lambda_n\otimes_{\mathbb Z_p}K$. Under the embedding of $\Lambda_i\otimes_{\mathbb Z_p}\mathcal O$ into this space, its original $j$-th standard basis vector maps to $v_j$ if $j\leq i$ and to $pv_j$ if $j>i$. Thus, identifying each lattice with its image as before, we have
$$
\Lambda_i\otimes_{\mathbb Z_p}\mathcal O=\bigoplus_{j\leq i}\mathcal Ov_j\oplus\bigoplus_{j>i}\mathcal O pv_j.
$$
When checking an intersection at step $i$, we express its vectors in the $\mathcal O$-basis
$$
v_1,\ldots,v_i,pv_{i+1},\ldots,pv_n.
$$
Reduction is taken in this lattice modulo $\pi$, followed by the identification with the original copy of $\Lambda_i\otimes_{\mathbb Z_p}k$. In particular, for $j>i$, the vector $pv_j$ represents the $j$-th standard basis vector in that copy: its class in this lattice modulo $\pi$ is nonzero, even though its image in $\Lambda_n\otimes_{\mathbb Z_p}k$ is zero.

\smallskip\noindent\emph{Rank one.}
A singleton strand with label $b_0$ is lifted by $W=Kv_{b_0}$, with $N=1$. Its intersection is $\mathcal O pv_{b_0}$ for $i<b_0$ and $\mathcal Ov_{b_0}$ for $i\geq b_0$, so the stronger statement holds.

For a nontrivial strand of rank one, write its original vertex labels in increasing order as
$$
b_0<b_1<\cdots<b_{s-1},
$$
where $s$ is the number of vertices of this strand. There is exactly one descending edge, so this is also their cyclic order, with $b_0$ as the only initial index:
$$
\begin{tikzpicture}[baseline=(current bounding box.center)]
\foreach \a in {90,-30,-150}{
  \draw[strand arrow] ({\a-20}:1.05) arc[start angle={\a-20},end angle={\a-100},radius=1.05];
}
\node[initial index] at (90:1.05) {$b_0$};
\node[strand vertex] at (-30:1.05) {$\cdots$};
\node[strand vertex] at (-150:1.05) {$b_{s-1}$};
\end{tikzpicture}
$$
The dots stand for $b_1,\ldots,b_{s-2}$, with no intermediate vertices when $s=2$. Take $N=s$ and
$$
w=\sum_{j=0}^{s-1}\pi^{jM}v_{b_j},\qquad W=Kw.
$$
This vector has zero coefficients at every coordinate outside the strand.

Let $0\leq i<b_{s-1}$, and let $b_k$ be the smallest label of the strand greater than $i$. Then $S_i=\{b_k\}$. Since $b_j\leq i$ for $j<k$ and $b_j>i$ for $j\geq k$, we can write
$$
p\pi^{-kM}w
=\sum_{j=0}^{k-1}\bigl(p\pi^{(j-k)M}\bigr)v_{b_j}
+pv_{b_k}
+\sum_{j=k+1}^{s-1}\pi^{(j-k)M}(pv_{b_j}).
$$
For $j<k$, the coefficient $p\pi^{(j-k)M}$ belongs to $\pi^M\mathcal O$, because
$$
e+(j-k)M\geq(s-k)M\geq M.
$$
For $j>k$, the coefficient $\pi^{(j-k)M}$ also belongs to $\pi^M\mathcal O$. Consequently,
$$
p\pi^{-kM}w\equiv pv_{b_k}\pmod{\pi^M(\Lambda_i\otimes_{\mathbb Z_p}\mathcal O)}.
$$
The coefficient of the lattice basis vector $pv_{b_k}$ is exactly $1$. Hence this vector spans a rank-one direct summand with generic fiber $W$, and
$$
W\cap(\Lambda_i\otimes_{\mathbb Z_p}\mathcal O)=\mathcal O\cdot p\pi^{-kM}w.
$$

For $b_{s-1}\leq i\leq n$, all vertices of the strand have been passed, and $S_i=\{b_0\}$. The vectors $v_{b_0},\ldots,v_{b_{s-1}}$ now belong to the displayed basis of the $i$-th lattice, so
$$
w\equiv v_{b_0}\pmod{\pi^M(\Lambda_i\otimes_{\mathbb Z_p}\mathcal O)},\qquad
W\cap(\Lambda_i\otimes_{\mathbb Z_p}\mathcal O)=\mathcal Ow.
$$
This verifies the stronger statement at every step, including steps whose labels do not occur in the strand.

\smallskip\noindent\emph{Higher rank: shortening the strand.}
Suppose $r>1$. Let $b_0$ be the smallest label in $\mathcal S$, so it is an initial index. Let $a$ be its predecessor, and denote the successive labels after $b_0$ around the strand by $b_1,b_2,\ldots$. Stop at the first $b_m$ that is either an initial index or greater than $a$. We will remove $b_0,\ldots,b_{m-1}$ from the strand and retain $b_m$.

The stopping point occurs before we reach $a$. Indeed, there is another initial index, so if the first such index encountered is $a$ itself, its predecessor is greater than $a$ and would already have triggered the stopping rule. Every removed vertex other than $b_0$ is non-initial, so its incoming edge is ascending. Therefore
$$
b_0<b_1<\cdots<b_{m-1}<a.
$$
The stopping rule gives exactly two cases:
$$
\begin{array}{ll}
\text{(A)}&b_m>a,\quad b_m\text{ is not an initial index};\\
\text{(B)}&b_0<b_m<b_{m-1}<a,\quad b_m\text{ is an initial index}.
\end{array}
$$
In case (A), the incoming edge of $b_m$ is ascending because $b_{m-1}<a<b_m$. In case (B), it is descending because $b_m$ is initial. In particular, these cases are mutually exclusive under the stopping rule.

Delete the vertices $b_0,\ldots,b_{m-1}$ from the cycle and join $a$ directly to $b_m$, denoting the resulting directed cycle by $\mathcal S'$. The deleted vertices form a consecutive segment, and the distinct vertices $a$ and $b_m$ are both retained. Hence $\mathcal S'$ is still a directed cycle with pairwise distinct labels and at least two vertices.

Take the initial indices of $\mathcal S'$ to be the initial indices of $\mathcal S$ other than $b_0$. We verify that this choice satisfies Definition~\ref{strand_defnition}. For every retained vertex other than $b_m$, the incoming edge is unchanged, so it is an initial index if and only if its incoming edge is descending. In case (A), $b_m$ is not an initial index and the new edge $a\to b_m$ is ascending; in case (B), $b_m$ is an initial index and the new edge is descending. Thus the required condition holds at every vertex of $\mathcal S'$. Since the deleted vertices contain exactly one initial index, namely $b_0$, and $r>1$, the chosen set of initial indices is nonempty and has cardinality $r-1$. Therefore $\mathcal S'$ is a strand of rank $r-1$.

The following two examples illustrate this deletion, with initial indices circled in every strand as before. In case (A), taking $b_0=1$, $a=3$, $b_1=2$, and $b_2=4$ gives
$$
\begin{tikzpicture}[baseline=(current bounding box.center)]
\foreach \a in {90,0,-90,-180}{
  \draw[strand arrow] ({\a-20}:1.05) arc[start angle={\a-20},end angle={\a-70},radius=1.05];
}
\node[initial index] at (90:1.05) {$1$};
\node[strand vertex] at (0:1.05) {$2$};
\node[strand vertex] at (-90:1.05) {$4$};
\node[initial index] at (180:1.05) {$3$};
\end{tikzpicture}
\qquad\xrightarrow{\text{delete }1,2}\qquad
\begin{tikzpicture}[baseline=(current bounding box.center)]
\foreach \a in {90,-90}{
  \draw[strand arrow] ({\a-20}:1.05) arc[start angle={\a-20},end angle={\a-160},radius=1.05];
}
\node[initial index] at (90:1.05) {$3$};
\node[strand vertex] at (-90:1.05) {$4$};
\end{tikzpicture}
$$
In case (B), taking $b_0=1$, $a=4$, $b_1=3$, and $b_2=2$ gives
$$
\begin{tikzpicture}[baseline=(current bounding box.center)]
\foreach \a in {90,0,-90,-180}{
  \draw[strand arrow] ({\a-20}:1.05) arc[start angle={\a-20},end angle={\a-70},radius=1.05];
}
\node[initial index] at (90:1.05) {$1$};
\node[strand vertex] at (0:1.05) {$3$};
\node[initial index] at (-90:1.05) {$2$};
\node[strand vertex] at (180:1.05) {$4$};
\end{tikzpicture}
\qquad\xrightarrow{\text{delete }1,3}\qquad
\begin{tikzpicture}[baseline=(current bounding box.center)]
\foreach \a in {90,-90}{
  \draw[strand arrow] ({\a-20}:1.05) arc[start angle={\a-20},end angle={\a-160},radius=1.05];
}
\node[initial index] at (90:1.05) {$2$};
\node[strand vertex] at (-90:1.05) {$4$};
\end{tikzpicture}
$$

Let $S_i'$ be the coordinate sets associated with $\mathcal S'$ in the same lattice chain $(\Lambda_i)$. At steps corresponding to labels removed from the strand, the set remains unchanged. Tracing the replacements along the deleted segment shows that $S_i'\subset S_i$ and that these sets differ by exactly one coordinate. We will identify and supply this coordinate when checking the intersections.

\smallskip\noindent\emph{Constructing the subspace.}
Let $N'$ be the threshold constructed by induction for $\mathcal S'$, and set
$$
N=(m+1)N'.
$$
Apply the stronger induction hypothesis to $\mathcal S'$ with precision $(m+1)M$. This is possible because
$$
e\geq MN=(m+1)MN'.
$$
It gives an $(r-1)$-dimensional subspace
$$
W'\subset\Lambda_n\otimes_{\mathbb Z_p}K
$$
supported on the coordinates of $\mathcal S'$. In particular, its coefficients at $b_0,\ldots,b_{m-1}$ are zero.

For every $0\leq i\leq n$, the induction hypothesis gives an $\mathcal O$-basis of
$$
W'\cap(\Lambda_i\otimes_{\mathbb Z_p}\mathcal O)
$$
with one basis vector for each $j\in S_i'$. The vector corresponding to $j$ differs from
$$
\begin{cases}
v_j,&j\leq i,\\
pv_j,&j>i
\end{cases}
$$
by an element of $\pi^{(m+1)M}(\Lambda_i\otimes_{\mathbb Z_p}\mathcal O)$.

Set
$$
w=\sum_{j=0}^{m-1}\pi^{jM}v_{b_j}+
\begin{cases}
p\pi^{-M}v_{b_m},&b_m>a,\\
\pi^{-M}v_{b_m},&b_m<a,
\end{cases}
\qquad W=W'+Kw.
$$
The coefficient of $v_{b_0}$ in $w$ is $1$, whereas it is zero in every vector of $W'$, so $\dim_K W=r$. Both $W'$ and $w$ are supported on the coordinates of $\mathcal S$.

The shortened sequence contains $b_m$ at step $a$. We can therefore choose a basis vector $w'\in W'\cap(\Lambda_a\otimes_{\mathbb Z_p}\mathcal O)$ such that
$$
w'\equiv
\begin{cases}
pv_{b_m},&b_m>a,\\
v_{b_m},&b_m<a
\end{cases}
\pmod{\pi^{(m+1)M}(\Lambda_a\otimes_{\mathbb Z_p}\mathcal O)}.
$$
By the definition of $w$, we have 
$$
w-\pi^{-M}w'-\sum_{j=0}^{m-1}\pi^{jM}v_{b_j}
\in\pi^{mM}(\Lambda_a\otimes_{\mathbb Z_p}\mathcal O).
$$
This difference has zero coefficients at $b_0,\ldots,b_{m-1}$: the vector $w'$ is supported on $\mathcal S'$, and $b_m$ is a retained coordinate, so neither $w'$ nor $v_{b_m}$ has a component at any of these deleted coordinates.

In the intersection checks below, we will compare the two vectors
$$
p\pi^{-kM}(w-\pi^{-M}w')
\qquad\text{and}\qquad
p\pi^{-kM}\sum_{j=0}^{m-1}\pi^{jM}v_{b_j}.
$$
The second vector is exactly the part of the first supported on the deleted coordinates. Their difference belongs to $\pi^M(\Lambda_i\otimes_{\mathbb Z_p}\mathcal O)$ for every $0\leq i\leq n$ and $0\leq k<m$, as follows:
$$
\begin{aligned}
&p\pi^{-kM}\left(w-\pi^{-M}w'-\sum_{j=0}^{m-1}\pi^{jM}v_{b_j}\right)\\
&\qquad\in\pi^{(m-k)M}p(\Lambda_a\otimes_{\mathbb Z_p}\mathcal O)\\
&\qquad\subset\pi^{(m-k)M}(\Lambda_0\otimes_{\mathbb Z_p}\mathcal O)
\subset\pi^M(\Lambda_i\otimes_{\mathbb Z_p}\mathcal O).
\end{aligned}
$$
Here we use $p(\Lambda_a\otimes_{\mathbb Z_p}\mathcal O)\subset\Lambda_0\otimes_{\mathbb Z_p}\mathcal O$, the inclusions of the lattice chain, and $m-k\geq1$. Thus the factor $p$ ensures that the difference has the required precision in every lattice, not just in the $a$-th lattice.

We also have $e\geq(m+1)M$, since $e\geq M(m+1)N'$ and $N'\geq1$.

\smallskip\noindent\emph{Checking the intersections.}
We divide the steps into the three consecutive ranges
$$
0\leq i<b_{m-1},\qquad b_{m-1}\leq i<a,\qquad a\leq i\leq n.
$$
These ranges exhaust all steps because $b_{m-1}<a$. The same argument applies to both cases (A) and (B) in each range.

\smallskip\noindent\emph{(i) $0\leq i<b_{m-1}$.}
Let $b_k$ be the smallest deleted label greater than $i$. Then $S_i=S_i'\cup\{b_k\}$. We use
$$
p\pi^{-kM}(w-\pi^{-M}w').
$$
To check its reduction, first expand its part supported on the deleted coordinates:
$$
p\pi^{-kM}\sum_{j=0}^{m-1}\pi^{jM}v_{b_j}
=\sum_{j=0}^{k-1}\bigl(p\pi^{(j-k)M}\bigr)v_{b_j}
+pv_{b_k}
+\sum_{j=k+1}^{m-1}\pi^{(j-k)M}(pv_{b_j}).
$$
Here $b_j\leq i$ for $j<k$ and $b_j>i$ for $j\geq k$, so the displayed vectors are members of the basis of the $i$-th lattice. Since $e\geq(m+1)M$ and $k<m$, all coefficients except the one multiplying $pv_{b_k}$ belong to $\pi^M\mathcal O$.

We have already proved that replacing the sum $\sum_{j=0}^{m-1}\pi^{jM}v_{b_j}$ by $w-\pi^{-M}w'$ in this expression changes the vector by an element of $\pi^M(\Lambda_i\otimes_{\mathbb Z_p}\mathcal O)$. Therefore
$$
p\pi^{-kM}(w-\pi^{-M}w')
\equiv pv_{b_k}\pmod{\pi^M(\Lambda_i\otimes_{\mathbb Z_p}\mathcal O)}.
$$
Its coefficient of $pv_{b_k}$ is exactly $1$, because $w'$ has zero coefficients at the deleted coordinates.

\smallskip\noindent\emph{(ii) $b_{m-1}\leq i<a$.}
All deleted vertices have been passed, and $S_i=S_i'\cup\{b_m\}$. We use
$$
\pi^M w=\sum_{j=0}^{m-1}\pi^{(j+1)M}v_{b_j}+
\begin{cases}
pv_{b_m},&b_m>a,\\
v_{b_m},&b_m<a.
\end{cases}
$$
Each $v_{b_j}$, for $j<m$, is a basis vector of the $i$-th lattice. In case (A), we have $i<a<b_m$, so the basis vector indexed by $b_m$ is $pv_{b_m}$. In case (B), we have $b_m<b_{m-1}\leq i$, so it is $v_{b_m}$. Thus the coefficient at the required basis vector is $1$, and all other coefficients belong to $\pi^M\mathcal O$.

\smallskip\noindent\emph{(iii) $a\leq i\leq n$.}
Here $S_i=S_i'\cup\{b_0\}$. We use $w-\pi^{-M}w'$. We know that
$$
w-\pi^{-M}w'-\sum_{j=0}^{m-1}\pi^{jM}v_{b_j}
\in\pi^{mM}(\Lambda_a\otimes_{\mathbb Z_p}\mathcal O)
\subset\pi^M(\Lambda_i\otimes_{\mathbb Z_p}\mathcal O).
$$
All deleted vertices have been passed, so $v_{b_0},\ldots,v_{b_{m-1}}$ are basis vectors of the $i$-th lattice. Consequently,
$$
w-\pi^{-M}w'\equiv v_{b_0}\pmod{\pi^M(\Lambda_i\otimes_{\mathbb Z_p}\mathcal O)}.
$$
Its coefficient of $v_{b_0}$ is exactly $1$.

For each $i$, adjoin the indicated vector to the basis of $W'\cap(\Lambda_i\otimes_{\mathbb Z_p}\mathcal O)$ supplied by induction. The reductions modulo $\pi^M$ of these $r$ vectors are precisely the distinct lattice basis vectors indexed by $S_i$. Hence their coefficient matrix restricted to these indices is congruent modulo $\pi^M$ to a permutation matrix. Its determinant is therefore congruent to $\pm1$ modulo $\pi^M$, and hence is a unit in $\mathcal O$. This matrix is therefore invertible over $\mathcal O$. Consequently, projection onto the coordinates indexed by $S_i$ restricts to an isomorphism from their $\mathcal O$-span onto $\mathcal O^r$. Their span is thus a rank-$r$ direct summand of $\Lambda_i\otimes_{\mathbb Z_p}\mathcal O$, with complement given by the kernel of this projection.

These vectors span $W$ over $K$: the old basis spans $W'$, and the added vector is a nonzero scalar multiple of $w$ modulo $W'$. By the saturation argument in Lemma~\ref{GLn_subspace_version_lifting}, their $\mathcal O$-span is therefore exactly
$$
W\cap(\Lambda_i\otimes_{\mathbb Z_p}\mathcal O).
$$
This proves the stronger statement for all $0\leq i\leq n$ and completes the induction.

\smallskip\noindent\emph{The bound.}
For a nontrivial strand, let $m_1,\ldots,m_{r-1}$ be the successive numbers of vertices removed, and let $n_0$ be the number of vertices in the final rank-one strand. Each step lowers the rank by one and multiplies the threshold by $m_j+1$, while the final rank-one threshold is $n_0$. Since each shortened strand retains at least two vertices, we obtain
$$
N=n_0\prod_{j=1}^{r-1}(m_j+1),\qquad
n_0+\sum_{j=1}^{r-1}m_j\leq n,\qquad n_0\geq2,\quad m_j\geq1.
$$
The quantity $n_0+\sum_{j=1}^{r-1}m_j$ is the number of vertices of the original strand, hence is at most $n$. The $r$ factors $n_0,m_1+1,\ldots,m_{r-1}+1$ therefore have sum at most $n+r-1$. Increasing some factors if necessary makes their sum equal to $n+r-1$ without decreasing the product. For this fixed sum, the product is largest when the factors differ by at most $1$: replacing two factors $a,b$ with $b\geq a+2$ by $a+1,b-1$ increases the product. Writing $n+r-1=qr+u$ with $0\leq u<r$, the maximizing factors are $r-u$ copies of $q$ and $u$ copies of $q+1$. Hence
$$
N\leq q^{r-u}(q+1)^u.
$$
\end{proof}


\begin{rmk}\label{rank_one_optimality}
For a rank-one strand with $s$ vertices, the bound $e\ge s$ is optimal. Indeed, suppose that the corresponding rank-one lattice chain lifts over $\mathcal O$. Choose a generator of the lifted line at each step, using the same generator at the beginning and at the end of the period under the periodic identification. If the successive maps on these lines are given by multiplication by $a_1,\ldots,a_n$, then $a_1\cdots a_n=p$. At each of the $s$ steps indexed by a vertex of the strand, the map on the corresponding line vanishes after reduction, so $v_\pi(a_i)\ge1$ at each such step. Hence $e=v_\pi(p)\ge s$, and the rank-one construction above attains this bound. In particular, the uniform bound $N=n$ proved later in \S\ref{gln_necklace} is optimal for the Iwahori local model with $\mu=(1,0^{n-1})$, as one sees by taking the rank-one strand $1\to2\to\cdots\to n\to1$ with the unique initial index $1$. For the strand with $s=n$, the lower bound $e\ge n$ is also visible in the classical semistable chart $x_1\cdots x_n=p$ at the worst point \cite[\S6.1]{PRS}, since all $n$ coordinates of a lift of the origin have positive valuation.

\end{rmk}

We now apply the construction to all strands of a coordinate point. In the following corollary, $r$ denotes the dimension of the subspaces parametrized by the local model. Together with Lemma \ref{parahoric_reduce_to_Iwahori}, this gives the strand bound stated in Theorem~\ref{main_theorem}.

\begin{cor}\label{GLn_strand_uniform_bound}
For the standard Iwahori local model $\mathcal M$ for $\mathrm{GL}_n$ and $\mu=(1^r,0^{n-r})$, with $0<r<n$, put
$$
m=\min\{r,n-r\},\qquad n+m-1=qm+u,\qquad 0\leq u<m.
$$
If $e\geq q^{m-u}(q+1)^u$, the reduction map $\mathcal M(\mathcal O)\to\mathcal M(k)$ is surjective. For $r=0$ or $r=n$, one may take $e\geq1$.
\end{cor}

\begin{proof}
First suppose $r\leq n-r$, so $m=r$, and consider a coordinate point. For each nontrivial strand, the proof of Theorem~\ref{GLn_strand_reduction} expresses its threshold as a product with one factor for each initial index; the sum of these factors is the number of vertices of the strand plus its rank minus one. For a singleton strand, use the single factor $1$, so the same statement holds. Multiplying the thresholds of all strands therefore gives a product of exactly $r$ positive integers. Their sum is the total number of vertices plus $r$ minus the number of strands, hence is at most $n+r-1$. The balancing argument at the end of Theorem~\ref{GLn_strand_reduction} bounds this product by $q^{r-u}(q+1)^u$. Since every threshold is at least $1$, their product is at least each individual threshold.

Thus the assumed bound on $e$ allows us to construct all strands over the same $\mathcal O$. Their coordinate sets are disjoint, so taking the direct sum of the constructed subspaces recovers the entire coordinate sequence. Lemma~\ref{GLn_subspace_version_lifting} then gives a lift of the coordinate point.

This proves the required bound for all coordinate points. Lemma~\ref{orbit_one_point} gives the same bound for all points of $\mathcal M(k)$. If $r=0$ or $r=n$, the zero or full subspaces already give a lift.

For $r>n-r$, we use the isomorphism between the standard Iwahori local models of ranks $r$ and $n-r$ given by \cite[Lemma~4.8]{Go}. This isomorphism is defined over $\mathbb Z_p$ and commutes with base change, so the lifting result for rank $n-r$ gives the desired result for rank $r$ over the same $\mathcal O$.

\end{proof}

G\"ortz proved that the standard Iwahori local model for $\mathrm{GL}_n$ is flat over $\mathbb Z_p$ \cite[Theorem~4.19]{Go}. The explicit lifts constructed above show how every closed point of the special fiber arises as a specialization of a point of the generic fiber.

\begin{cor}\label{GLn_top_flat}
The scheme $\mathcal M$ is topologically flat over $\mathbb Z_p$; that is, its generic fiber is dense in $\mathcal M$.
\end{cor}

\begin{proof}
Let $x$ be a closed point of the special fiber of $\mathcal M$. Its residue field $\kappa(x)$ is finite, so Corollary~\ref{GLn_strand_uniform_bound} gives a lift of $x$ to a complete DVR $\mathcal O$ extending $\mathbb Z_p$ with residue field $\kappa(x)$. The resulting morphism $\operatorname{Spec}(\mathcal O)\to\mathcal M$ sends the generic point to the generic fiber of $\mathcal M$ and the closed point to $x$. Thus $x$ lies in the closure of the generic fiber. Since the special fiber is of finite type over $\mathbb F_p$, its closed points are dense. The closure of the generic fiber therefore contains the entire special fiber, and hence equals $\mathcal M$.
\end{proof}

\begin{rmk}
Achar and Bourque give a lattice-theoretic description of the global Schubert varieties attached to dominant coweights of $\mathrm{GL}_n$ over $\mathbb C$ \cite[Theorem~1.1]{AB}. By Iwahori stability, they reduce the proof to the coordinate lattice chains indexed by permissible alcoves \cite[Lemma~3.3 and (3.4)]{AB}. For a fundamental coweight, they construct an explicit one-parameter family for each such chain. The family is defined on a Zariski-open neighborhood of $0$ in $\mathbb A^1_{\mathbb C}$, specializes to the prescribed chain at $0$, and lies in the generic part away from $0$ \cite[proof of Theorem~4.11]{AB}. Their formulas track the coordinate changes through one period and use the cycles of the resulting permutation to choose powers of the parameter. The density result for general dominant coweights is then obtained using convolution spaces in \cite[\S6]{AB}.

The strand method shares the idea of recovering prescribed coordinate subspaces by adding correction terms of different orders. In the proof above, the construction is organized by induction on the rank of each strand, and the required $\pi$-adic precision is tracked at every step. This gives lifts with prescribed reduction over any given complete DVR $\mathcal O$ extending $\mathbb Z_p$ once its ramification index satisfies the stated bound, without enlarging its residue field.
\end{rmk}

We conclude this subsection with an explicit example illustrating the construction in Theorem~\ref{GLn_strand_reduction}.

\begin{ex}\label{strand_n6_r3_example}
Let $n=6$, and consider the rank-$3$ strand
$$
1\longrightarrow3\longrightarrow2\longrightarrow4\longrightarrow6\longrightarrow5\longrightarrow1,
$$
whose initial indices are $1,2,5$.

\smallskip\noindent\emph{Shortening the strand.}
The smallest label is $1$, and its predecessor is $a=5$. Starting from $1$, we pass through $3$ and stop at $2$, since $2$ is an initial index. Thus $b_0=1$, $b_1=3$, $b_2=2$, and $m=2$. This is case (B). We delete $1,3$ and replace $5\to1\to3\to2$ by $5\to2$. The resulting strand has initial indices $2,5$ and rank $2$.

In this shorter strand, the smallest label is $2$, again with predecessor $a=5$. We pass through $4$ and stop at $6$, since $6>5$. Thus $b_0=2$, $b_1=4$, $b_2=6$, and $m=2$. This is case (A). We delete $2,4$ and replace $5\to2\to4\to6$ by $5\to6$. The remaining strand has initial index $5$ and rank $1$. The two reductions are pictured below, with initial indices circled:
$$
\begin{tikzpicture}[baseline=(current bounding box.center)]
\foreach \a in {90,30,-30,-90,-150,-210}{
  \draw[strand arrow] ({\a-18}:1.05) arc[start angle={\a-18},end angle={\a-42},radius=1.05];
}
\node[initial index] at (90:1.05) {$1$};
\node[strand vertex] at (30:1.05) {$3$};
\node[initial index] at (-30:1.05) {$2$};
\node[strand vertex] at (-90:1.05) {$4$};
\node[strand vertex] at (-150:1.05) {$6$};
\node[initial index] at (150:1.05) {$5$};
\end{tikzpicture}
\quad\xrightarrow{\text{delete }1,3}\quad
\begin{tikzpicture}[baseline=(current bounding box.center)]
\foreach \a in {90,0,-90,-180}{
  \draw[strand arrow] ({\a-20}:1.05) arc[start angle={\a-20},end angle={\a-70},radius=1.05];
}
\node[initial index] at (90:1.05) {$2$};
\node[strand vertex] at (0:1.05) {$4$};
\node[strand vertex] at (-90:1.05) {$6$};
\node[initial index] at (180:1.05) {$5$};
\end{tikzpicture}
\quad\xrightarrow{\text{delete }2,4}\quad
\begin{tikzpicture}[baseline=(current bounding box.center)]
\foreach \a in {90,-90}{
  \draw[strand arrow] ({\a-20}:1.05) arc[start angle={\a-20},end angle={\a-160},radius=1.05];
}
\node[initial index] at (90:1.05) {$5$};
\node[strand vertex] at (-90:1.05) {$6$};
\end{tikzpicture}
$$
Writing $S_i,S_i',S_i''$ for the coordinate sets of these three strands, respectively, we obtain
$$
\begin{array}{c|c|c|c}
i&S_i&S_i'&S_i''\\ \hline
0&\{1,2,5\}&\{2,5\}&\{5\}\\
1&\{2,3,5\}&\{2,5\}&\{5\}\\
2&\{3,4,5\}&\{4,5\}&\{5\}\\
3&\{2,4,5\}&\{4,5\}&\{5\}\\
4&\{2,5,6\}&\{5,6\}&\{5\}\\
5&\{1,2,6\}&\{2,6\}&\{6\}\\
6&\{1,2,5\}&\{2,5\}&\{5\}
\end{array}
$$
At a step whose label has been deleted, the corresponding shorter sequence stays unchanged.

\smallskip\noindent\emph{Precisions and the ramification bound.}
We require precision $M=1$ for the original strand. Each reduction deletes two vertices, so the required precision is multiplied by $m+1=3$. The rank-$2$ construction therefore uses precision $3$, and the rank-$1$ construction uses precision $9$. The final strand has two vertices, so its threshold is $2$. The successive thresholds, read backwards, are
$$
2,\qquad 3\cdot2=6,\qquad 3\cdot6=18.
$$
We work throughout over a complete DVR $\mathcal O$ extending $\mathbb Z_p$, with uniformizer $\pi$, fraction field $K$, and $e=v_\pi(p)\ge18$. As before, the embedded lattices are
$$
\Lambda_i\otimes_{\mathbb Z_p}\mathcal O
=\bigoplus_{j\le i}\mathcal Ov_j\oplus\bigoplus_{j>i}\mathcal O pv_j.
$$

\smallskip\noindent\emph{Constructing the subspace.}
We now reverse the two reductions. For the rank-$1$ strand $5\to6\to5$, at precision $9$, take
$$
w_1=v_5+\pi^9v_6,\qquad W''=Kw_1.
$$
Its lattice intersections have the following generators:
$$
\begin{array}{c|c|c}
i&\text{generator}&\text{congruent modulo }\pi^9\text{ in the }i\text{-th lattice to}\\ \hline
0\le i<5&pw_1&pv_5\\
i=5&p\pi^{-9}w_1&pv_6\\
i=6&w_1&v_5
\end{array}
$$
For example, at step $5$ we have
$$
p\pi^{-9}w_1=(p\pi^{-9})v_5+pv_6,
$$
and $v_\pi(p\pi^{-9})=e-9\ge9$.

To restore $2,4$, apply case (A) with precision $3$. The algorithm gives
$$
w_2=v_2+\pi^3v_4+p\pi^{-3}v_6,\qquad W'=Kw_1+Kw_2.
$$
For the next step, we need a vector of $W'\cap(\Lambda_5\otimes_{\mathbb Z_p}\mathcal O)$ congruent to $v_2$ modulo $\pi^3$. Using the rank-$1$ generator at step $5$, we obtain
$$
\begin{aligned}
u_2&=w_2-\pi^{-3}(p\pi^{-9}w_1)\\
&=v_2+\pi^3v_4-p\pi^{-12}v_5.
\end{aligned}
$$
This belongs to the fifth lattice and has the required congruence, because $e-12\ge6\ge3$.

Finally, restore $1,3$ by case (B), with precision $1$. The algorithm gives
$$
w_3=v_1+\pi v_3+\pi^{-1}v_2.
$$
Thus the required subspace is
$$
\boxed{
\begin{aligned}
W={}&K(v_5+\pi^9v_6)\\
&+K(v_2+\pi^3v_4+p\pi^{-3}v_6)\\
&+K(v_1+\pi v_3+\pi^{-1}v_2).
\end{aligned}
}
$$
These three vectors are linearly independent, as follows by successively comparing the coefficients at $v_1,v_2,v_5$. The negative powers of $\pi$ are allowed because this construction takes place over $K$.

\smallskip\noindent\emph{Checking all lattice intersections.}
The vector $u_2$ just constructed is the vector denoted by $w'$ in the last induction step. Consequently, the corrected vector for that step is
$$
\begin{aligned}
u_3&=w_3-\pi^{-1}u_2\\
&=v_1+\pi v_3-\pi^2v_4+p\pi^{-13}v_5.
\end{aligned}
$$
The following table gives a basis of each intersection. In the last column, congruences are taken modulo $\pi$ in the lattice $\Lambda_i\otimes_{\mathbb Z_p}\mathcal O$, using its basis $v_1,\ldots,v_i,pv_{i+1},\ldots,pv_6$.
$$
\begin{array}{c|c|c}
i&\mathcal O\text{-basis of }W\cap(\Lambda_i\otimes_{\mathbb Z_p}\mathcal O)&\text{corresponding lattice basis vectors}\\ \hline
0&pu_3,\ pu_2,\ pw_1&pv_1,\ pv_2,\ pv_5\\
1&pu_2,\ p\pi^{-1}u_3,\ pw_1&pv_2,\ pv_3,\ pv_5\\
2&p\pi^{-1}u_3,\ p\pi^{-3}u_2,\ pw_1&pv_3,\ pv_4,\ pv_5\\
3&\pi w_3,\ p\pi^{-3}u_2,\ pw_1&v_2,\ pv_4,\ pv_5\\
4&\pi w_3,\ pw_1,\ \pi^3w_2&v_2,\ pv_5,\ pv_6\\
5&u_3,\ u_2,\ p\pi^{-9}w_1&v_1,\ v_2,\ pv_6\\
6&u_3,\ u_2,\ w_1&v_1,\ v_2,\ v_5
\end{array}
$$
For completeness, consider step $2$, where the lattice basis is $v_1,v_2,pv_3,pv_4,pv_5,pv_6$. The three displayed vectors expand as
$$
\begin{aligned}
p\pi^{-1}u_3&=(p\pi^{-1})v_1+pv_3-\pi(pv_4)+(p\pi^{-14})(pv_5),\\
p\pi^{-3}u_2&=(p\pi^{-3})v_2+pv_4-(p\pi^{-15})(pv_5),\\
pw_1&=pv_5+\pi^9(pv_6).
\end{aligned}
$$
All coefficients other than the indicated leading coefficients belong to $\pi\mathcal O$, since $e\ge18$. Hence these vectors reduce to the coordinates $3,4,5$, exactly as prescribed by $S_2$.

The other rows are checked similarly. In each row, the minor corresponding to $S_i$ is in fact $1$, so the three vectors span a rank-$3$ direct summand. They lie in $W$ and are linearly independent over $K$, hence their generic span is $W$. By saturation, their $\mathcal O$-span is the entire intersection with the lattice. Transporting the reductions back to the original lattice copies gives precisely the sequence $(S_0,\ldots,S_6)$.
\end{ex}

\subsection{The case of $\mathrm{GSp}_{2g}$}

In this subsection, we treat $\mathrm{GSp}_{2g}$ with $\mu=(1^g,0^g)$. The corresponding local model is a closed subscheme of the local model for $\mathrm{GL}_{2g}$ with $r=g$ discussed in \S\ref{gl_n_strand_section}. The additional self-duality condition imposes symmetries on the associated strands, which must be preserved by the lifting construction.

We recall the moduli description of the local model $\mathcal M$ (\cite[Definition 7]{Deg@HainesNgo}, \cite[\S2.2]{PRS} and \cite[Proposition~7.3 and the following paragraph]{PZ}). For each $0\le i\le2g$, define a perfect pairing
$$
\langle\, ,\,\rangle:\Lambda_i\times\Lambda_{2g-i}\longrightarrow\mathbb Z_p
$$
by
$$
\langle x,y\rangle=\sum_{j=1}^{g}\bigl(x_jy_{2g+1-j}-x_{2g+1-j}y_j\bigr),
$$
where $x_j$ and $y_j$ are the coordinates in the respective standard bases.

\begin{dfn}\label{local_model_GSp_def}
The Iwahori local model $\mathcal M$ for $\mathrm{GSp}_{2g}$ and $\mu=(1^g,0^g)$ is the closed subscheme of the $\mathrm{GL}_{2g}$ local model whose $R$-points, for each $\mathbb Z_p$-algebra $R$, are the families $(W_0,\ldots,W_{2g})$ satisfying Definition~\ref{local_model_gln_def} with $n=2g$ and $r=g$, together with the self-duality conditions
$$
W_{2g-i}=W_i^\perp\qquad(0\le i\le2g).
$$
Here the orthogonal complement is taken with respect to the base change of the above pairing to $R$, namely
$$
W_i^\perp
=\bigl\{y\in\Lambda_{2g-i}\otimes_{\mathbb Z_p}R:\langle x,y\rangle=0\text{ for every }x\in W_i\bigr\}.
$$
\end{dfn}

As in \S\ref{gl_n_strand_section}, Lemma~\ref{orbit_one_point} reduces the lifting problem to constructing a lift of a single representative in each Iwahori orbit. We choose the standard representatives coming from the extended affine Weyl group; see \cite[\S3.2, \S3.10]{dCHL18}. For $\mathrm{GSp}_{2g}$, these representatives are tuples $(W_0,\ldots,W_{2g})$ in which each $W_i$ is a direct sum of $g$ coordinate lines, subject to the self-duality conditions in Definition~\ref{local_model_GSp_def}. As in \S\ref{gl_n_strand_section}, let $S_i$ denote the set of coordinate indices occurring in $W_i$.

Applying the construction in \S\ref{gl_n_strand_section}, we obtain a collection of strands with pairwise disjoint sets of vertex labels. We now describe the additional symmetries imposed by self-duality.

\begin{dfn}\label{dual_operations}
For an index $j\in\{1,\ldots,2g\}$, define its dual by
$$
j^*=2g+1-j.
$$
For a subset $A\subset\{1,\ldots,2g\}$, put
$$
A^*=\{j^*:j\in A\}.
$$
Let $\mathcal S$ be a nontrivial strand, meaning that it has at least two vertices. Its dual $\mathcal S^*$ is obtained by replacing every vertex label $j$ by $j^*$ and every arrow $a\to b$ by $a^*\to b^*$. We declare $j^*$ to be an initial index of $\mathcal S^*$ if and only if $j$ is a non-initial index of $\mathcal S$.
\end{dfn}

The dual $\mathcal S^*$ is again a strand. Indeed, for every arrow $a\to b$ in $\mathcal S$, we have
$$
\begin{aligned}
b^*\in I(\mathcal S^*)
&\Longleftrightarrow b\notin I(\mathcal S)\\
&\Longleftrightarrow a<b\\
&\Longleftrightarrow b^*<a^*.
\end{aligned}
$$
Thus the initial indices of $\mathcal S^*$ are exactly the vertices whose incoming edges are descending. Since a nontrivial directed cycle has both an ascending edge and a descending edge, this set of initial indices is nonempty. Moreover,
$$
(\mathcal S^*)^*=\mathcal S.
$$
If $\mathcal S$ has $n$ vertices and rank $r$, then $\mathcal S^*$ has $n$ vertices and rank $n-r$.

\begin{dfn}\label{self_dual_strand_definition}
A nontrivial strand $\mathcal S$ is called \emph{self-dual} if $\mathcal S^*=\mathcal S$, where equality is understood up to cyclic rotation, including the initial indices.
\end{dfn}

A self-dual strand has an even number of vertices, say $2r$, and rank $r$. Indeed, its vertices occur in pairs $j,j^*$, and exactly one vertex in each pair is an initial index.

The self-duality condition $W_{2g-i}=W_i^\perp$ translates into
\begin{equation}\label{GSp_coordinate_duality}
S_{2g-i}=\{1,\ldots,2g\}\setminus S_i^*
\qquad(0\le i\le2g).
\end{equation}
In particular, since $S_{2g}=S_0$, we have
$$
j^*\in S_0\quad\Longleftrightarrow\quad j\notin S_0.
$$

The following examples illustrate self-dual strands and pairs of distinct dual strands when $g = 2$. We use a variation of Example~\ref{one_strand_example} and revisit Example~\ref{two_strands_example}.

\begin{ex}\label{GSp_self_dual_strand_example}
Let $g=2$, so that $j^*=5-j$, and consider
$$
S_0=S_4=\{1,2\},\qquad S_1=\{2,3\},\qquad S_2=\{1,3\},\qquad S_3=\{1,4\}.
$$
These sets satisfy the compatibility conditions and
$$
S_{4-i}=\{1,2,3,4\}\setminus S_i^*\qquad(0\le i\le4),
$$
so they define a coordinate point of the $\mathrm{GSp}_4$ local model. The successive replacements are $1\to3$, $2\to1$, $3\to4$, and $4\to2$. They give a single strand $\mathcal S$ of rank $2$, whose initial indices are $1,2$:
$$
\begin{tikzpicture}[baseline=(current bounding box.center)]
\foreach \a in {90,0,-90,-180}{
  \draw[strand arrow] ({\a-20}:1.05) arc[start angle={\a-20},end angle={\a-70},radius=1.05];
}
\node[initial index] at (90:1.05) {$1$};
\node[strand vertex] at (0:1.05) {$3$};
\node[strand vertex] at (-90:1.05) {$4$};
\node[initial index] at (180:1.05) {$2$};
\end{tikzpicture}
$$
Replacing every label by its dual gives
$$
4\longrightarrow2\longrightarrow1\longrightarrow3\longrightarrow4,
$$
which is a cyclic rotation of the original cycle. The initial indices of the dual strand are the duals of the original non-initial indices $3,4$, namely $3^*=2$ and $4^*=1$. Thus the initial indices also agree, and $\mathcal S^*=\mathcal S$. This is a self-dual strand.
\end{ex}

\begin{ex}\label{GSp_dual_strands_example}
Again let $g=2$, and consider the coordinate sequence from Example~\ref{two_strands_example}:
$$
S_0=S_4=\{1,2\},\qquad S_1=\{2,3\},\qquad S_2=\{3,4\},\qquad S_3=\{1,4\}.
$$
These sets also satisfy
$$
S_{4-i}=\{1,2,3,4\}\setminus S_i^*\qquad(0\le i\le4),
$$
and hence define a coordinate point of the $\mathrm{GSp}_4$ local model. The successive replacements are $1\to3$, $2\to4$, $3\to1$, and $4\to2$. They give the following two rank-$1$ strands, denoted by $\mathcal S_1$ and $\mathcal S_2$, respectively:
$$
\begin{tikzpicture}[baseline=(current bounding box.center)]
\foreach \a in {90,-90}{
  \draw[strand arrow] ({\a-20}:1.05) arc[start angle={\a-20},end angle={\a-160},radius=1.05];
}
\node[initial index] at (90:1.05) {$1$};
\node[strand vertex] at (-90:1.05) {$3$};
\end{tikzpicture}
\qquad
\begin{tikzpicture}[baseline=(current bounding box.center)]
\foreach \a in {90,-90}{
  \draw[strand arrow] ({\a-20}:1.05) arc[start angle={\a-20},end angle={\a-160},radius=1.05];
}
\node[initial index] at (90:1.05) {$2$};
\node[strand vertex] at (-90:1.05) {$4$};
\end{tikzpicture}
$$
The dual of the cycle $1\to3\to1$ is $4\to2\to4$, which is a cyclic rotation of the second cycle. Since the only non-initial index of $\mathcal S_1$ is $3$, the initial index of its dual is $3^*=2$. Therefore
$$
\mathcal S_1^*=\mathcal S_2,\qquad \mathcal S_2^*=\mathcal S_1.
$$
Neither strand is self-dual; instead, they form a pair of distinct dual strands with disjoint vertex sets.
\end{ex}

The following lemma shows that these are the only possibilities for nontrivial strands obtained from the periodic sequence $(S_0,\ldots,S_{2g})$ in the case of $\mathrm{GSp}_{2g}$.

\begin{lem}\label{classify_strands}
The nontrivial strands associated with each of the $\mathbb F_p$-points of $\mathcal M$ given by direct sums of coordinate lines are partitioned into self-dual strands and pairs $\mathcal S,\mathcal S^*$ of distinct dual strands. In the latter case, $\mathcal S$ and $\mathcal S^*$ have disjoint sets of vertex labels.
\end{lem}

\begin{proof}
Suppose that $a\to b$ is an arrow in a nontrivial strand. Then $a\ne b$, and the corresponding replacement is
$$
S_a=(S_{a-1}\setminus\{a\})\cup\{b\}.
$$
Applying \eqref{GSp_coordinate_duality} gives
$$
S_{2g-a+1}=(S_{2g-a}\setminus\{a^*\})\cup\{b^*\}.
$$
Since $a^*=2g-a+1$, this is precisely
$$
S_{a^*}=(S_{a^*-1}\setminus\{a^*\})\cup\{b^*\}.
$$
Thus $a^*\to b^*$ is also a replacement arrow.

It follows that replacing every label in a nontrivial strand $\mathcal S$ by its dual produces another cycle in the strand decomposition. Its initial indices are exactly those prescribed in Definition~\ref{dual_operations}, because $j^*\in S_0$ if and only if $j\notin S_0$. Hence this cycle is $\mathcal S^*$.

The strands in the decomposition have pairwise disjoint sets of vertex labels. Therefore either $\mathcal S^*=\mathcal S$, or $\mathcal S^*$ is a distinct strand disjoint from $\mathcal S$. Since applying duality twice recovers $\mathcal S$, the nontrivial strands are partitioned as claimed.
\end{proof}

\begin{rmk}
Singleton strands are treated separately. If $j$ forms a singleton strand, then $j\in S_i$ for every $i$. Equation~\eqref{GSp_coordinate_duality} implies that $j^*\notin S_i$ for every $i$, so $j^*$ does not occur in any strand under our convention. On the coordinate pair $j,j^*$, the required lift is simply the coordinate line $Kv_j$.
\end{rmk}

The following lemma is the symplectic analogue of Lemma~\ref{GLn_subspace_version_lifting}.

\begin{lem}\label{GSp_subspace_version_lifting}
Let $x=(W_0,\ldots,W_{2g})\in\mathcal M(k)$. Constructing a lift of $x$ to $\mathcal O$ is equivalent to finding a Lagrangian $K$-subspace
$$
W\subset\Lambda_{2g}\otimes_{\mathbb Z_p}K
$$
with respect to the standard alternating form, such that, for every $0\le i\le2g$, the intersection
$$
W\cap(\Lambda_i\otimes_{\mathbb Z_p}\mathcal O),
$$
transported back to the original copy of $\Lambda_i\otimes_{\mathbb Z_p}\mathcal O$, reduces to $W_i$ in $\Lambda_i\otimes_{\mathbb Z_p}k$.
\end{lem}

\begin{proof}
By Lemma~\ref{GLn_subspace_version_lifting}, it remains to verify the self-duality conditions. Under the lattice embeddings used there, the perfect pairing between $\Lambda_i\otimes_{\mathbb Z_p}\mathcal O$ and $\Lambda_{2g-i}\otimes_{\mathbb Z_p}\mathcal O$ is $p^{-1}$ times the standard alternating form on $\Lambda_{2g}\otimes_{\mathbb Z_p}K$. This nonzero scalar does not affect orthogonality.

Since $W\cap(\Lambda_i\otimes_{\mathbb Z_p}\mathcal O)$ spans $W$ over $K$, we have
$$
\bigl(W\cap(\Lambda_i\otimes_{\mathbb Z_p}\mathcal O)\bigr)^\perp
=
W^\perp\cap(\Lambda_{2g-i}\otimes_{\mathbb Z_p}\mathcal O),
$$
where the orthogonal complement on the left is taken inside $\Lambda_{2g-i}\otimes_{\mathbb Z_p}\mathcal O$ using the perfect lattice pairing. If $W$ is Lagrangian, then $W^\perp=W$, so this equality gives precisely the required self-duality conditions for the intersections. They therefore define an $\mathcal O$-point of $\mathcal M$ with the prescribed reduction.

Conversely, a lift of $x$ determines a $g$-dimensional $K$-subspace $W$ by Lemma~\ref{GLn_subspace_version_lifting}. Tensoring its self-duality conditions with $K$ gives $W=W^\perp$, so $W$ is Lagrangian.
\end{proof}

The following theorem is the symplectic analogue of Theorem~\ref{GLn_strand_reduction} and Corollary~\ref{GLn_strand_uniform_bound}.

\begin{thm}\label{GSp_strand_reduction}
Let $\mathcal S$ be a self-dual strand of rank $r$. For every $\mathcal O$ with
$$
e\ge2\cdot3^{r-1},
$$
one can construct an $r$-dimensional subspace
$$
W\subset\Lambda_{2g}\otimes_{\mathbb Z_p}K
$$
which is Lagrangian in the coordinate subspace spanned by the vertices of $\mathcal S$ and whose lattice intersections recover the coordinate sequence associated with $\mathcal S$.

For a pair $\mathcal S,\mathcal S^*$ of distinct dual strands with disjoint vertex sets, each containing $s$ vertices, one can similarly construct an $s$-dimensional Lagrangian subspace in their combined coordinate subspace whenever
$$
e\ge2^{s-1}.
$$
Consequently, the reduction map
$$
\mathcal M(\mathcal O)\longrightarrow\mathcal M(k)
$$
is surjective whenever $e\ge2\cdot3^{g-1}$.
\end{thm}

\begin{proof}

\smallskip\noindent\emph{A pair of distinct dual strands.}
Let $V_1$ and $V_2$ be the coordinate subspaces spanned by the vertices of $\mathcal S$ and $\mathcal S^*$, respectively. Each is isotropic, and the alternating form gives a perfect pairing between them. Suppose that $\mathcal S$ has rank $r$, so that $\mathcal S^*$ has rank $s-r$.

Let $N$ be the threshold supplied by Theorem~\ref{GLn_strand_reduction} for $\mathcal S$, and assume $e\ge N$. By that theorem, we can construct an $r$-dimensional subspace $W'\subset V_1$ whose lattice intersections recover the coordinate sequence associated with $\mathcal S$. Define
$$
W''=\{y\in V_2:\langle u,y\rangle=0\text{ for every }u\in W'\},
\qquad
W=W'\oplus W''.
$$
Then $\dim_K W''=s-r$, and $W$ is Lagrangian in $V_1\oplus V_2$.

We check the prescribed reductions on $\mathcal S^*$. The intersection of $W''$ with the $i$-th lattice is the annihilator, in the paired lattice on $V_2$, of the intersection of $W'$ with the $(2g-i)$-th lattice. Indeed, the latter intersection spans $W'$ over $K$, so annihilating it is equivalent to annihilating $W'$. Since the lattice pairing is perfect and the intersection of $W'$ is a direct summand, taking this annihilator commutes with reduction to $k$. Recall from the proof of Lemma~\ref{strand_sequence_same} that an arrow $a\to j$ inserts $j$ at step $a$ and removes it at step $j$. If $a<j$, then $j$ occurs at step $2g-i$ precisely when $a\leq 2g-i<j$, or equivalently $j^*\leq i<a^*$. These are exactly the steps at which $j^*$ is absent from the dual strand, since its incoming arrow is $a^*\to j^*$. The case $a>j$ follows by interchanging the two strands. Thus the annihilator in the lattice on $V_2$ reduces at each step $i$ to the coordinate subspace prescribed by $\mathcal S^*$.

For self-dual strands, we prove a stronger statement, as in the proof of Theorem~\ref{GLn_strand_reduction}: for every integer $M\ge1$, if $e\ge MN$, each lattice intersection admits a basis congruent modulo $\pi^M$ to the prescribed coordinate basis. Taking $M=1$ gives the desired lift. Congruences at step $i$ are taken in the basis
$$
v_1,\ldots,v_i,pv_{i+1},\ldots,pv_{2g}
$$
of $\Lambda_i\otimes_{\mathbb Z_p}\mathcal O$.

\smallskip\noindent\emph{A self-dual strand: rank one.}
We now proceed by induction on the rank $r$ of a self-dual strand. Write $(S_i)$ for its associated coordinate sequence.

If $r=1$, the strand has two vertices $c<c^*$, with $c$ as its only initial index. Take $N=2$ and
$$
w=v_c+\pi^M v_{c^*},\qquad W=Kw.
$$
Every line in the symplectic plane spanned by $v_c,v_{c^*}$ is Lagrangian. The lattice intersections are generated by the following vectors, with the indicated congruences modulo $\pi^M$:
$$
\begin{array}{c|c|c}
\text{range}&\text{generator}&\text{congruent to}\\ \hline
0\le i<c&pw&pv_c\\
c\le i<c^*&p\pi^{-M}w&pv_{c^*}\\
c^*\le i\le2g&w&v_c
\end{array}
$$
In the middle range,
$$
p\pi^{-M}w=(p\pi^{-M})v_c+pv_{c^*},
$$
and $e-M\ge M$. The other congruences follow directly from the formula for $w$. Each generator has coefficient $1$ at the indicated lattice basis vector, so it generates the entire intersection, as in the rank-one case of Theorem~\ref{GLn_strand_reduction}.

\smallskip\noindent\emph{Higher rank: shortening the strand.}
Suppose $r>1$, and let $c$ be the smallest vertex label of $\mathcal S$. Then $c^*$ is its largest vertex label. Write
$$
a\longrightarrow c\longrightarrow b.
$$
Self-duality gives the corresponding arrows
$$
a^*\longrightarrow c^*\longrightarrow b^*.
$$
The operation $*$ preserves the arrows of $\mathcal S$, so it acts on its directed cycle by a rotation. Since it has order two and no fixed vertex, this rotation is through $r$ vertices. Thus $c$ and $c^*$ are not adjacent when $r>1$, and $a,b$ are distinct retained vertices.

Delete $c,c^*$ and replace the two displayed paths by
$$
a\longrightarrow b,\qquad a^*\longrightarrow b^*.
$$
The resulting directed cycle is denoted by $\mathcal S'$. Its arrows are again preserved by $*$, and its initial indices are determined by its descending incoming edges. It is therefore a self-dual strand of rank $r-1$.

Write $(S_i')$ for its coordinate sequence. Only the incoming edges of $b$ and $b^*$ have changed. Originally, $b$ is non-initial and $b^*$ is initial. If $a<b$, these two statuses remain unchanged. If $a>b$, then $b$ becomes initial and $b^*$ becomes non-initial. Consequently,
$$
S_0'=
\begin{cases}
S_0\setminus\{c\},&a<b,\\
(S_0\setminus\{c,b^*\})\cup\{b\},&a>b.
\end{cases}
$$

For example, consider the self-dual strand in Example~\ref{GSp_self_dual_strand_example}. Here
$$
c=1,\qquad c^*=4,\qquad a=2,\qquad b=3.
$$
Thus $a<b$. Deleting $1,4$ replaces $2\to1\to3$ by $2\to3$ and $3\to4\to2$ by $3\to2$, giving the following reduction:
$$
\begin{tikzpicture}[baseline=(current bounding box.center)]
\foreach \a in {90,0,-90,-180}{
  \draw[strand arrow] ({\a-20}:1.05) arc[start angle={\a-20},end angle={\a-70},radius=1.05];
}
\node[initial index] at (90:1.05) {$1$};
\node[strand vertex] at (0:1.05) {$3$};
\node[strand vertex] at (-90:1.05) {$4$};
\node[initial index] at (180:1.05) {$2$};
\end{tikzpicture}
\qquad\xrightarrow{\text{delete }1,4}\qquad
\begin{tikzpicture}[baseline=(current bounding box.center)]
\foreach \a in {90,-90}{
  \draw[strand arrow] ({\a-20}:1.05) arc[start angle={\a-20},end angle={\a-160},radius=1.05];
}
\node[initial index] at (90:1.05) {$2$};
\node[strand vertex] at (-90:1.05) {$3$};
\end{tikzpicture}
$$
The original initial indices are $1,2$. In the shortened strand, $2=b^*$ remains initial and $3=b$ remains non-initial, so
$$
S_0'=\{2\}=S_0\setminus\{1\}.
$$
The resulting strand is self-dual of rank $1$, and its coordinate sequence is
$$
(S_0',S_1',S_2',S_3',S_4')
=
(\{2\},\{2\},\{3\},\{2\},\{2\}).
$$

For an example with $a>b$, consider the rank-$2$ self-dual strand with initial indices $1,3$ shown below. Here
$$
c=1,\qquad c^*=4,\qquad a=3,\qquad b=2.
$$
Deleting $1,4$ replaces $3\to1\to2$ by $3\to2$ and $2\to4\to3$ by $2\to3$:
$$
\begin{tikzpicture}[baseline=(current bounding box.center)]
\foreach \a in {90,0,-90,-180}{
  \draw[strand arrow] ({\a-20}:1.05) arc[start angle={\a-20},end angle={\a-70},radius=1.05];
}
\node[initial index] at (90:1.05) {$1$};
\node[strand vertex] at (0:1.05) {$2$};
\node[strand vertex] at (-90:1.05) {$4$};
\node[initial index] at (180:1.05) {$3$};
\end{tikzpicture}
\qquad\xrightarrow{\text{delete }1,4}\qquad
\begin{tikzpicture}[baseline=(current bounding box.center)]
\foreach \a in {90,-90}{
  \draw[strand arrow] ({\a-20}:1.05) arc[start angle={\a-20},end angle={\a-160},radius=1.05];
}
\node[initial index] at (90:1.05) {$2$};
\node[strand vertex] at (-90:1.05) {$3$};
\end{tikzpicture}
$$
The incoming edge of $b=2$ changes from the ascending edge $1\to2$ to the descending edge $3\to2$, so $2$ becomes initial. Conversely, the incoming edge of $b^*=3$ changes from the descending edge $4\to3$ to the ascending edge $2\to3$, so $3$ becomes non-initial. Thus
$$
S_0'=(S_0\setminus\{c,b^*\})\cup\{b\}=\{2\}.
$$
The shortened strand is again self-dual of rank $1$, but its initial index $2$ was non-initial in the original strand.

Let $N'$ be the threshold supplied by induction for $\mathcal S'$, and set
$$
N=3N'.
$$
Apply the stronger induction hypothesis with precision $3M$. This is possible because
$$
e\ge MN=3MN'.
$$
We obtain an $(r-1)$-dimensional subspace $W'$, supported on the vertices of $\mathcal S'$, which is Lagrangian in their coordinate subspace.

At each step $i$, choose a basis $(u_j)_{j\in S_i'}$ of
$$
W'\cap(\Lambda_i\otimes_{\mathbb Z_p}\mathcal O)
$$
such that $u_j$ has coefficient $1$ at the lattice basis vector indexed by $j$, coefficient $0$ at those indexed by $S_i'\setminus\{j\}$, and coefficients in $\pi^{3M}\mathcal O$ at all remaining indices. Write the basis vectors supplied by induction as columns in increasing order of their indices in $S_i'$. The submatrix formed by the rows indexed by $S_i'$ is congruent to the identity modulo $\pi^{3M}$, so multiplying the basis matrix on the right by the inverse of this submatrix gives the required basis.

Since $e\ge 3MN'$ and $N'\ge 1$, we have $v_\pi(p\pi^{-M})=e-M\ge 2M$. Thus $p\pi^{-M}\in\pi^{2M}\mathcal O$.

Put
$$
\varepsilon=\langle v_b,v_{b^*}\rangle\in\{1,-1\}.
$$

\smallskip\noindent\emph{Case (A): $a<b$. Constructing the subspace.}
Define
$$
\phi(u)=u-p\pi^{-M}\langle v_b,u\rangle v_{c^*}
\qquad(u\in W'),
$$
and set
$$
w=v_c+p\pi^{-M}v_b,\qquad W=\phi(W')+Kw.
$$
The correction in $\phi$ ensures that $w$ is orthogonal to the modified old subspace. Indeed, since $\langle v_c,v_{c^*}\rangle=1$,
$$
\begin{aligned}
\langle\phi(u),\phi(u')\rangle&=\langle u,u'\rangle=0,\\
\langle w,\phi(u)\rangle
&=p\pi^{-M}\langle v_b,u\rangle-p\pi^{-M}\langle v_b,u\rangle=0.
\end{aligned}
$$
Projection onto the retained coordinates identifies $\phi(W')$ with $W'$. Moreover, every vector in $\phi(W')$ has zero $v_c$-coefficient, whereas that coefficient in $w$ is $1$. Thus $\dim_K W=r$, and $W$ is Lagrangian.

\smallskip\noindent\emph{Case (A): checking the intersections.}
The shortened strand has arrows $a\to b$ and $a^*\to b^*$, with $a<b$ and $b^*<a^*$. Therefore
$$
\begin{aligned}
b\in S_i'&\Longleftrightarrow a\le i<b,\\
b^*\in S_i'&\Longleftrightarrow i<b^*\text{ or }i\ge a^*.
\end{aligned}
$$
We first describe the effect of $\phi$ on the basis of the old intersection.

Let $\beta$ be the coefficient of $u\in W'\cap(\Lambda_i\otimes_{\mathbb Z_p}\mathcal O)$ at the lattice basis vector indexed by $b^*$. If $i<b^*$ or $i\ge c^*$, the added coefficient at the lattice basis vector indexed by $c^*$ is
$$
-\varepsilon p\pi^{-M}\beta\in\pi^{2M}\mathcal O.
$$
Thus the vectors $\phi(u_j)$ retain their prescribed reductions in these ranges.

If $b^*\le i<a^*$, then $b^*\notin S_i'$, so $\beta\in\pi^{3M}\mathcal O$ for every chosen basis vector. The added coefficient at $c^*$ is now
$$
-\varepsilon\pi^{-M}\beta\in\pi^{2M}\mathcal O,
$$
and again the prescribed reductions are unchanged.

Finally, suppose $a^*\le i<c^*$. Here $b^*\in S_i'$ and $b^*\le i$. For the basis vector $u_{b^*}$, replace $\phi(u_{b^*})$ by
$$
-\varepsilon\pi^M\phi(u_{b^*})
=pv_{c^*}-\varepsilon\pi^M u_{b^*}.
$$
This vector is congruent to $pv_{c^*}$ modulo $\pi^M$ in the $i$-th lattice. Every other chosen basis vector has zero coefficient at $b^*$, so $\phi$ leaves it unchanged.

We have therefore constructed $r-1$ vectors in the intersection of $\phi(W')$ with the $i$-th lattice whose reductions form the coordinate basis indexed by
$$
P_i=
\begin{cases}
(S_i'\setminus\{b^*\})\cup\{c^*\},&a^*\le i<c^*,\\
S_i',&\text{otherwise}.
\end{cases}
$$

We next supply the remaining coordinate. Since $b\in S_a'$ and $b>a$, choose a basis vector
$$
w'=pv_b+z\in W'\cap(\Lambda_a\otimes_{\mathbb Z_p}\mathcal O),
\qquad
z\in\pi^{3M}(\Lambda_a\otimes_{\mathbb Z_p}\mathcal O).
$$
Set
$$
\begin{aligned}
\widetilde w
&=w-\pi^{-M}\phi(w')\\
&=v_c-\pi^{-M}z
+p\pi^{-2M}\langle v_b,z\rangle v_{c^*}.
\end{aligned}
$$
For every $i\ge a$, the second term belongs to $\pi^{2M}(\Lambda_i\otimes_{\mathbb Z_p}\mathcal O)$. Also, the coefficients of $z$ in the basis $v_1,\ldots,v_{2g}$ belong to $\pi^{3M}\mathcal O$, so
$$
\langle v_b,z\rangle\in\pi^{3M}\mathcal O.
$$
Since $pv_{c^*}$ belongs to every lattice, the last term belongs to $\pi^M(\Lambda_i\otimes_{\mathbb Z_p}\mathcal O)$. Hence
$$
\widetilde w\equiv v_c
\pmod{\pi^M(\Lambda_i\otimes_{\mathbb Z_p}\mathcal O)}
\qquad(i\ge a).
$$
The additional vectors at all steps are as follows:
$$
\begin{array}{c|c|c}
\text{range}&\text{additional vector}&\text{congruent to modulo }\pi^M\\ \hline
0\le i<c&pw&pv_c\\
c\le i<a&\pi^M w&pv_b\\
a\le i\le2g&\widetilde w&v_c
\end{array}
$$
For the first two rows, the congruences follow from
$$
pw=pv_c+p\pi^{-M}(pv_b),
\qquad
\pi^M w=\pi^M v_c+pv_b.
$$
Tracing the replacements at $c,a,a^*,c^*$ gives
$$
S_i=
\begin{cases}
P_i\sqcup\{b\},&c\le i<a,\\
P_i\sqcup\{c\},&\text{otherwise}.
\end{cases}
$$
Indeed, the original strand contains $c$ before step $c$ and from step $a$ onward, while its coordinate $b$ appears at step $c$ rather than step $a$. On the dual side, it contains $c^*$ instead of $b^*$ throughout $a^*\le i<c^*$. Thus the added vector supplies exactly the missing coordinate.

\smallskip\noindent\emph{Case (B): $a>b$. Constructing the subspace.}
In this case, modify the old subspace in the $v_c$-direction and adjoin a vector with $v_{c^*}$-coefficient $1$. Define
$$
\phi(u)=u-\pi^{-M}\langle u,v_{b^*}\rangle v_c
\qquad(u\in W'),
$$
and set
$$
w=v_{c^*}+\pi^{-M}v_{b^*},
\qquad
W=\phi(W')+Kw.
$$
As in case (A), $\phi$ preserves the pairing on $W'$. Moreover,
$$
\langle w,\phi(u)\rangle
=\pi^{-M}\bigl(\langle v_{b^*},u\rangle+\langle u,v_{b^*}\rangle\bigr)=0.
$$
Projection onto the retained coordinates identifies $\phi(W')$ with $W'$, and the $v_{c^*}$-coefficient shows that $w\notin\phi(W')$. Thus $W$ is again an $r$-dimensional Lagrangian subspace.

\smallskip\noindent\emph{Case (B): checking the intersections.}
The shortened strand now satisfies
$$
\begin{aligned}
b\in S_i'&\Longleftrightarrow i<b\text{ or }i\ge a,\\
b^*\in S_i'&\Longleftrightarrow a^*\le i<b^*.
\end{aligned}
$$
Let $\beta$ be the coefficient of $u\in W'\cap(\Lambda_i\otimes_{\mathbb Z_p}\mathcal O)$ at the lattice basis vector indexed by $b$.
For $c\le i<b$, its added coefficient at $v_c$ under $\phi$ is
$$
-\varepsilon p\pi^{-M}\beta\in\pi^{2M}\mathcal O.
$$
For $b\le i<a$, we have $b\notin S_i'$, so $\beta\in\pi^{3M}\mathcal O$, and the added coefficient is
$$
-\varepsilon\pi^{-M}\beta\in\pi^{2M}\mathcal O.
$$
Thus the vectors $\phi(u_j)$ retain the prescribed reductions throughout $c\le i<a$.

If $i<c$ or $i\ge a$, then $b\in S_i'$. Replace $\phi(u_b)$ by
$$
-\varepsilon\pi^M\phi(u_b)=
\begin{cases}
pv_c-\varepsilon\pi^M u_b,&i<c,\\
v_c-\varepsilon\pi^M u_b,&i\ge a.
\end{cases}
$$
This vector reduces to the lattice basis vector indexed by $c$. Every other chosen basis vector has zero coefficient at $b$, so it is unchanged by $\phi$.

The resulting $r-1$ vectors therefore have coordinate reductions indexed by
$$
P_i=
\begin{cases}
(S_i'\setminus\{b\})\cup\{c\},&i<c\text{ or }i\ge a,\\
S_i',&c\le i<a.
\end{cases}
$$

To supply the remaining coordinate, use $b^*\in S_{a^*}'$ and $b^*>a^*$ to choose
$$
w'=pv_{b^*}+z
\in W'\cap(\Lambda_{a^*}\otimes_{\mathbb Z_p}\mathcal O),
\qquad
z\in\pi^{3M}(\Lambda_{a^*}\otimes_{\mathbb Z_p}\mathcal O).
$$
Set
$$
\begin{aligned}
\widetilde w
&=pw-\pi^{-M}\phi(w')\\
&=pv_{c^*}-\pi^{-M}z
+\pi^{-2M}\langle z,v_{b^*}\rangle v_c.
\end{aligned}
$$
For $a^*\le i<c^*$, the second term belongs to $\pi^{2M}(\Lambda_i\otimes_{\mathbb Z_p}\mathcal O)$. Furthermore,
$$
\langle z,v_{b^*}\rangle\in\pi^{3M}\mathcal O,
$$
and $v_c$ is a basis vector of the $i$-th lattice because $c<a^*\le i$. Thus the last term belongs to $\pi^M(\Lambda_i\otimes_{\mathbb Z_p}\mathcal O)$, and
$$
\widetilde w\equiv pv_{c^*}
\pmod{\pi^M(\Lambda_i\otimes_{\mathbb Z_p}\mathcal O)}
\qquad(a^*\le i<c^*).
$$
The additional vectors are
$$
\begin{array}{c|c|c}
\text{range}&\text{additional vector}&\text{congruent to modulo }\pi^M\\ \hline
0\le i<a^*&p\pi^M w&pv_{b^*}\\
a^*\le i<c^*&\widetilde w&pv_{c^*}\\
c^*\le i\le2g&\pi^M w&v_{b^*}
\end{array}
$$
The first and last rows follow directly from
$$
p\pi^M w=\pi^M(pv_{c^*})+pv_{b^*},
\qquad
\pi^M w=\pi^M v_{c^*}+v_{b^*}.
$$
Comparing the original and shortened replacements gives
$$
S_i=
\begin{cases}
P_i\sqcup\{c^*\},&a^*\le i<c^*,\\
P_i\sqcup\{b^*\},&\text{otherwise}.
\end{cases}
$$
Here the replacement of $b$ by $c$ in $P_i$ accounts for the original coordinate $c$. On the dual side, the original strand contains $b^*$ before step $b^*$ and from step $c^*$ onward, whereas the shortened strand contains it only on $a^*\le i<b^*$. The additional vector restores precisely this difference.

\smallskip\noindent\emph{Completing the intersection checks.}
In either case, at every step $i$ we have constructed $r$ vectors in
$$
W\cap(\Lambda_i\otimes_{\mathbb Z_p}\mathcal O)
$$
whose reductions modulo $\pi^M$ are the distinct lattice basis vectors indexed by $S_i$. Their corresponding minor is a unit, so they span a rank-$r$ direct summand of the lattice. They also span $W$ over $K$: the first $r-1$ vectors span $\phi(W')$, and the additional vector is a nonzero scalar multiple of $w$ modulo $\phi(W')$. By the saturation argument in Lemma~\ref{GLn_subspace_version_lifting}, their $\mathcal O$-span is therefore the entire intersection. This proves the stronger statement and completes the induction.

\smallskip\noindent\emph{The bound.}
For a self-dual strand, each reduction lowers the rank by one and multiplies the threshold by $3$. Since the rank-one threshold is $2$, a strand of rank $r$ has threshold
$$
N=2\cdot3^{r-1}.
$$

For a pair of distinct dual strands, only one application of the $\mathrm{GL}_n$ construction is required. If the chosen strand has $s$ vertices and rank $r$, the bound calculation in Theorem~\ref{GLn_strand_reduction} gives
$$
N=s_0\prod_{\nu=1}^{r-1}(m_\nu+1),
\qquad
s_0+\sum_{\nu=1}^{r-1}m_\nu=s,
$$
where $s_0$ is the number of vertices in the final rank-one strand and $m_\nu$ are the successive numbers of removed vertices. Using
$$
s_0\le2^{s_0-1},
\qquad
m_\nu+1\le2^{m_\nu},
$$
we obtain
$$
N\le2^{s-1}.
$$
Taking the annihilator to construct the dual strand does not increase this threshold.

Finally, the coordinate subspaces belonging to different self-dual strands, distinct dual pairs, and singleton coordinate pairs are mutually orthogonal. We may therefore take the direct sum of their constructed subspaces. Singleton strands are lifted by their coordinate lines. Since $r\le g$ for every self-dual strand and $s\le g$ for every distinct dual pair, the bound
$$
N=2\cdot3^{g-1}
$$
suffices for all of them. Lemma~\ref{GSp_subspace_version_lifting} gives the required lifts of the chosen representatives, and Lemma~\ref{orbit_one_point} gives the same bound for every point of $\mathcal M(k)$.
\end{proof}

G\"ortz proved that the Siegel local model is flat over $\mathbb Z_p$ \cite[Theorem~2.1]{GoSp}. Applying the argument of Corollary~\ref{GLn_top_flat} to the lifts constructed in Theorem~\ref{GSp_strand_reduction} gives the following corollary.

\begin{cor}\label{GSp_top_flat}
The scheme $\mathcal M$ is topologically flat over $\mathbb Z_p$; that is, its generic fiber is dense in $\mathcal M$.
\end{cor}

We conclude this subsection with an example in $\mathrm{GSp}_6$ illustrating both cases of the inductive step for a self-dual strand in the proof of Theorem~\ref{GSp_strand_reduction}. The first shortening uses case~(B), and the second uses case~(A).

\begin{ex}\label{gsp6_self_dual_strand_example}
Consider the strand $1\to2\to4\to6\to5\to3\to1$. Its initial indices are $1,3,5$, the targets of its three descending arrows. Since $j^*=7-j$, applying $*$ to each vertex moves it three places around the cycle. Thus the strand is self-dual of rank $3$.

\smallskip\noindent\emph{Shortening the strand.}
At $c=1$ the path is $3\to1\to2$, so $a=3>b=2$ and we are in case (B). Deleting $1,6$ replaces $3\to1\to2$ by $3\to2$ and $4\to6\to5$ by $4\to5$. The new initial indices are $2,3$. At $c=2$ the path is now $3\to2\to4$, so $a=3<b=4$ and we are in case (A). Deleting $2,5$ leaves the rank-one strand $3\to4\to3$, with initial index $3$.
$$
\begin{tikzpicture}[baseline=(current bounding box.center)]
\foreach \a in {90,30,-30,-90,-150,-210}{
  \draw[strand arrow] ({\a-18}:1.05) arc[start angle={\a-18},end angle={\a-42},radius=1.05];
}
\foreach \a/\j/\sty in {90/1/initial index,30/2/strand vertex,-30/4/strand vertex,-90/6/strand vertex,-150/5/initial index,150/3/initial index}{
  \node[\sty] at (\a:1.05) {$\j$};
}
\end{tikzpicture}
\quad\xrightarrow{\text{delete }1,6}\quad
\begin{tikzpicture}[baseline=(current bounding box.center)]
\foreach \a in {90,0,-90,-180}{
  \draw[strand arrow] ({\a-20}:1.05) arc[start angle={\a-20},end angle={\a-70},radius=1.05];
}
\foreach \a/\j/\sty in {90/2/initial index,0/4/strand vertex,-90/5/strand vertex,180/3/initial index}{
  \node[\sty] at (\a:1.05) {$\j$};
}
\end{tikzpicture}
\quad\xrightarrow{\text{delete }2,5}\quad
\begin{tikzpicture}[baseline=(current bounding box.center)]
\foreach \a in {90,-90}{
  \draw[strand arrow] ({\a-20}:1.05) arc[start angle={\a-20},end angle={\a-160},radius=1.05];
}
\node[initial index] at (90:1.05) {$3$};
\node[strand vertex] at (-90:1.05) {$4$};
\end{tikzpicture}
$$

\smallskip\noindent\emph{Constructing the Lagrangian subspace.}
To obtain precision $1$ for the original strand, the induction uses precision $3$ in rank $2$ and precision $9$ in rank $1$. The rank-one step requires $e=v_\pi(p)\ge 2\cdot9=18$. Assume this bound and start with the line spanned by
$$
u=v_3+\pi^9v_4.
$$
First restore $2,5$ by case (A), with $b=4$ and $M=3$. Since $\langle v_4,u\rangle=-1$, the algorithm modifies $u$ and adjoins a second vector, giving
$$
u'=u-p\pi^{-3}\langle v_4,u\rangle v_5=v_3+\pi^9v_4+p\pi^{-3}v_5,
\qquad w'=v_2+p\pi^{-3}v_4.
$$
Next restore $1,6$ by case (B), with $b=2$, $b^*=5$, and $M=1$. The correction sends $t$ to $t-\pi^{-1}\langle t,v_5\rangle v_1$. Since $\langle u',v_5\rangle=0$ and $\langle w',v_5\rangle=1$, the resulting subspace is
$$
W=Ku'+K(w'-\pi^{-1}v_1)+K(v_6+\pi^{-1}v_5).
$$
For the lattice calculations, multiply the second generator by $-\pi$ and the third by $\pi$, calling the results $x$ and $z$, respectively. Subtracting $p\pi^{-3}z$ from $u'$ gives $y$. Thus $W$ has the basis
$$
\begin{aligned}
x&=v_1-\pi v_2-p\pi^{-2}v_4,\\
y&=v_3+\pi^9v_4-p\pi^{-2}v_6,\\
z&=v_5+\pi v_6.
\end{aligned}
$$
The coefficients at $v_1,v_3,v_5$ form the identity matrix. Moreover, $\langle x,y\rangle=-p\pi^{-2}+p\pi^{-2}=0$, $\langle x,z\rangle=\pi-\pi=0$, and $\langle y,z\rangle=0$. Hence $W$ is Lagrangian.

\smallskip\noindent\emph{Checking the lattice intersections.}
The middle column gives a basis of $W\cap(\Lambda_i\otimes_{\mathbb Z_p}\mathcal O)$. The last column lists, in the same order, the labels of the lattice basis vectors to which it reduces.
$$
\begin{array}{c|l|c}
i&\mathcal O\text{-basis of the intersection}&\text{labels after reduction}\\ \hline
0&px,\ py,\ pz&1,3,5\\
1&-p\pi^{-1}x,\ py,\ pz&2,3,5\\
2&py,\ -\pi^2x,\ pz&3,4,5\\
3&x+p\pi^{-11}y,\ p\pi^{-9}y,\ pz&1,4,5\\
4&x,\ pz,\ -\pi^2y&1,5,6\\
5&x,\ y+p\pi^{-3}z,\ p\pi^{-1}z&1,3,6\\
6&x,\ y,\ z&1,3,5
\end{array}
$$
For instance, at step $3$ we add $p\pi^{-11}y$ to $x$ to cancel its $v_4$-coefficient. In the basis of the third lattice the three vectors become
$$
\begin{aligned}
x+p\pi^{-11}y&=v_1-\pi v_2+p\pi^{-11}v_3-(p\pi^{-13})(pv_6),\\
p\pi^{-9}y&=p\pi^{-9}v_3+pv_4-(p\pi^{-11})(pv_6),\\
pz&=pv_5+\pi(pv_6).
\end{aligned}
$$
Since $e\ge18$, these reduce to the basis vectors indexed by $1,4,5$. The other rows follow by expanding in the corresponding lattice basis. In every row the indicated reductions are linearly independent, so the three vectors span a direct summand with generic fiber $W$. By Lemma~\ref{GLn_subspace_version_lifting}, this summand is the whole intersection. Reading the last column recovers the original strand.
\end{ex}

\section{The Grassmann Necklace Method}\label{grassmann_necklace_section}

In this section, we revisit the minuscule local models for $\mathrm{GL}_n$ and $\mathrm{GSp}_{2g}$ using a different construction based on combinatorial results on Grassmann necklaces. This method yields alternative ramification bounds, which are often sharper than those obtained by the strand method. As in \S\ref{strand_section}, we treat the $\mathrm{GL}_n$ and $\mathrm{GSp}_{2g}$ cases separately.

\subsection{The case of $\mathrm{GL}_n$} \label{gln_necklace}

In this subsection, we use the same notation as in \S\ref{gl_n_strand_section}. We first state the matrix construction needed for the lifting argument. Its proof will be given later, after introducing the relevant combinatorics of positroids.

For an $n\times r$ matrix $A$ and an $r$-element subset $J\subset\{1,\ldots,n\}$, let $A[J,:]$ denote the square matrix obtained by taking the rows indexed by $J$ in the usual increasing order, and write
$$
\Delta_J(A)=\det A[J,:].
$$
Following \cite[\S16]{Po}, with indices shifted by one to agree with our notation $S_i=I_{i+1}$, we define the cyclic orders as follows. Let $<_0$ be the usual order on $\{1,\ldots,n\}$. For $1\le i<n$, define $<_i$ by
$$
i+1<_i\cdots<_i n<_i1<_i\cdots<_i i.
$$
We also set $<_n=<_0$. Given two $r$-element subsets $I$ and $J$, write their elements in this order as
$$
I=\{a_1<_i\cdots<_i a_r\},
\qquad
J=\{b_1<_i\cdots<_i b_r\}.
$$
We write $I\le_i J$ if $a_t\le_i b_t$ for every $1\le t\le r$. This cyclic order is used only to compare subsets; the rows used to define $\Delta_J(A)$ are always arranged in the usual increasing order.

\begin{prop}\label{GLn_nice_matrix}
Let $(S_0,\ldots,S_n)$ be a Grassmann necklace as in $\S$\ref{gl_n_strand_section}, with $|S_i|=r$ and $S_n=S_0$. There exists an $n\times r$ matrix $A$ with integer entries such that
$$
\Delta_{S_i}(A)=1
\qquad(0\le i\le n),
$$
and, for every $r$-element subset $J\subset\{1,\ldots,n\}$,
$$
\Delta_J(A)=0
\qquad\text{if }S_i\not\le_i J\text{ for some }0\le i\le n.
$$
\end{prop}

Using the matrix from Proposition~\ref{GLn_nice_matrix}, we obtain a second proof of the lifting result for minuscule $\mathrm{GL}_n$, with the uniform ramification bound $N=n$. As before, $\mathcal O$ denotes a complete DVR extending $\mathbb Z_p$, with fraction field $K$, finite residue field $k$, uniformizer $\pi$, and ramification index $e=v_\pi(p)$.

\begin{thm}\label{postroid_GLn_construction}
Let $0<r<n$ and assume that $e\ge n$. For every Grassmann necklace $(S_0,\ldots,S_n)$ as above, the point $x=(W_0,\ldots,W_n)\in\mathcal M(k)$ defined by
$$
W_i=\bigoplus_{j\in S_i}kv_j\subset\Lambda_i\otimes_{\mathbb Z_p}k
\qquad(0\le i\le n)
$$
admits a lift to $\mathcal M(\mathcal O)$. Consequently, by Lemma~\ref{orbit_one_point}, the reduction map
$$
\mathcal M(\mathcal O)\longrightarrow\mathcal M(k)
$$
is surjective.
\end{thm}

\begin{proof}
Choose a matrix $A$ as in Proposition~\ref{GLn_nice_matrix}, and set
$$
D=\operatorname{diag}(1,\pi,\ldots,\pi^{n-1}).
$$
Using the basis $v_1,\ldots,v_n$, regard the columns of $DA$ as vectors in $\Lambda_n\otimes_{\mathbb Z_p}K$, and let $W$ be the $K$-subspace they span. Since $\Delta_{S_0}(A)=1$, the columns of $A$ are linearly independent over $K$. As $D$ is invertible over $K$, the columns of $DA$ are also linearly independent, so $\dim_K W=r$. By Lemma~\ref{GLn_subspace_version_lifting}, it remains to show that for each $0\le i\le n$, the intersection $W\cap(\Lambda_i\otimes_{\mathbb Z_p}\mathcal O)$ reduces to $W_i$.

Recall that, under the embeddings used in that lemma,
$$
\Lambda_i\otimes_{\mathbb Z_p}\mathcal O
=
\bigoplus_{j\le i}\mathcal Ov_j
\oplus
\bigoplus_{j>i}\mathcal O pv_j.
$$
Thus the basis of the $i$-th lattice is
$$
v_1,\ldots,v_i,pv_{i+1},\ldots,pv_n.
$$
Since $p$ is nonzero in $K$, the columns of $pDA$ also span $W$ over $K$. Written in this lattice basis, these columns form the matrix
$$
A_i
=
\operatorname{diag}
\bigl(p,p\pi,\ldots,p\pi^{i-1},\pi^i,\ldots,\pi^{n-1}\bigr)A,
$$
where the first block is empty when $i=0$ and the second block is empty when $i=n$.

We compare the valuations of the maximal minors of $A_i$. Along the cyclic order $<_i$
$$
i+1,\ldots,n,1,\ldots,i,
$$
the valuations of the entries of its diagonal factor are
$$
i,i+1,\ldots,n-1,e,e+1,\ldots,e+i-1.
$$
These integers are strictly increasing since $e\geq n$. Within either block, consecutive values differ by $1$, while the difference between the last value of the first block and the first value of the second block is
$$
e-(n-1)\ge1.
$$
At $i=0$ and $i=n$, only one block occurs.

Suppose that $J\ne S_i$ and $\Delta_J(A)\ne0$. Proposition~\ref{GLn_nice_matrix} gives $S_i\le_i J$. After arranging both sets in the cyclic order $<_i$, each index of $J$ therefore has a diagonal coefficient whose valuation is at least that of the corresponding index of $S_i$. Since the two sets are different, at least one of these inequalities is strict. The sum of the diagonal valuations indexed by $J$ is consequently at least one greater than the sum indexed by $S_i$.

More explicitly, for every nonzero minor,
$$
v_\pi\bigl(\Delta_J(A_i)\bigr)
=
v_\pi\bigl(\Delta_J(A)\bigr)
+
\sum_{j\in J}(j-1)
+
e\bigl|J\cap\{1,\ldots,i\}\bigr|.
$$
The integer $\Delta_J(A)$ has nonnegative valuation, whereas $\Delta_{S_i}(A)=1$. The comparison above therefore gives
$$
\frac{\Delta_J(A_i)}{\Delta_{S_i}(A_i)}
\in\pi\mathcal O
\qquad\text{for every }J\ne S_i.
$$
This also holds when $\Delta_J(A)=0$, since the numerator is then zero.

We now use these divisibilities to construct a basis of the intersection. Write
$$
S_i=\{s_1<\cdots<s_r\}
$$
in the usual increasing order, and define
$$
B_i=A_i\bigl(A_i[S_i,:]\bigr)^{-1}.
$$
The inverse exists because $\Delta_{S_i}(A_i)\ne0$. By construction,
$$
B_i[S_i,:]=I_r.
$$
For each $j\notin S_i$ and each $1\le t\le r$, let $J=(S_i\setminus\{s_t\})\cup\{j\}$. The rows of $B_i$ indexed by $S_i\setminus\{s_t\}$ are precisely the rows of $I_r$ other than its $t$-th row. Thus, in the expansion of $\Delta_J(B_i)$ along the row indexed by $j$, only the entry in column $t$ can contribute, giving $\Delta_J(B_i)=\pm(B_i)_{j,t}$. On the other hand, taking determinants in $B_i[J,:]=A_i[J,:]\bigl(A_i[S_i,:]\bigr)^{-1}$ gives
$$
\Delta_J(B_i)=\frac{\Delta_J(A_i)}{\Delta_{S_i}(A_i)}\in\pi\mathcal O.
$$
Thus every entry of $B_i$ outside the rows indexed by $S_i$ lies in $\pi\mathcal O$.

Interpret the columns of $B_i$ as vectors in the basis $v_1,\ldots,v_i,pv_{i+1},\ldots,pv_n$ of the $i$-th lattice. They span $W$ over $K$ and generate a rank-$r$ direct summand of the lattice, since their rows indexed by $S_i$ form the identity matrix. They also generate the entire intersection
$$
W\cap(\Lambda_i\otimes_{\mathbb Z_p}\mathcal O).
$$
Indeed, the coordinate column of any vector of $W$ in this lattice basis has the form $B_i c$ for a unique $c\in K^r$. Its entries in rows $s_1,\ldots,s_r$ are precisely the entries of $c$. If the vector belongs to the lattice, these entries lie in $\mathcal O$, so $c\in\mathcal O^r$. Conversely, $c\in\mathcal O^r$ gives a vector in the lattice because $B_i$ has integral entries.

The reduction of the $t$-th column is therefore the lattice basis vector indexed by $s_t$. After transporting back to the original copy of $\Lambda_i\otimes_{\mathbb Z_p}\mathcal O$, the intersection reduces to
$$
\bigoplus_{j\in S_i}kv_j=W_i.
$$
This holds for every $0\le i\le n$. Lemma~\ref{GLn_subspace_version_lifting} consequently gives the desired lift of $x$.

Finally, every Iwahori orbit contains a representative of the form considered above. Lemma~\ref{orbit_one_point} therefore gives the surjectivity of the reduction map with the same bound $e\ge n$.
\end{proof}

At Iwahori level, the uniform bound $N=n$ is optimal for $r=1$ by Remark~\ref{rank_one_optimality}, and hence also for $r=n-1$ by the rank duality in \cite[Lemma~4.8]{Go}.

\begin{proof}[Proof of Proposition~\ref{GLn_nice_matrix}]
Write $[n]=\{1,\ldots,n\}$ and put $I_a=S_{a-1}$ for $1\le a\le n$. Thus $(I_1,\ldots,I_n)$ is the Grassmann necklace in the indexing convention of \cite{MS,Oh,Po}. We use the cyclic orders $<_i$ defined above, so the order associated with $S_i$ starts at $i+1$.

\smallskip\noindent\emph{The positroid associated with the necklace.}
Let $\mathcal B$ be the collection of $r$-element subsets given by
$$
\mathcal B=\{J\subset[n]: |J|=r \text{ and } S_i\le_i J \text{ for every }0\le i \le n\}.
$$

Following \cite[\S2.3]{Po}, a \emph{matroid} of rank $r$ on $[n]$ is a nonempty collection $\mathcal B$ of $r$-element subsets of $[n]$, called its \emph{bases}, satisfying the following exchange axiom. For every $I,J\in\mathcal B$ and every $i\in I$, there exists $j\in J$ such that
$$
(I\setminus\{i\})\cup\{j\}\in\mathcal B.
$$

In our convention, a real $n\times r$ matrix $A$ of rank $r$ represents a rank-$r$ matroid on $[n]$ if its bases are precisely the $r$-element subsets $J\subset[n]$ for which the rows of $A$ indexed by $J$ are linearly independent. Equivalently, $J$ is a basis if and only if $\Delta_J(A)\ne0$, where the rows in the minor are taken in increasing order. A matroid admitting such a representation with $\Delta_J(A)\ge0$ for every $r$-element subset $J\subset[n]$ is called a \emph{positroid} \cite[Definition~3]{Oh}. Postnikov calls such a matroid \emph{totally nonnegative} \cite[Definition~3.2]{Po}.

By \cite[Theorem~8]{Oh}, in the formulation of \cite[Theorem~2.1]{MS}, the collection $\mathcal B$ defined above is the set of bases of the positroid associated with $(I_1,\ldots,I_n)$. We will construct an integer matrix $A$ representing this positroid such that $\Delta_{I_a}(A)=1$ for every $1\le a\le n$.

\smallskip\noindent\emph{Counting matchings.} We use the conventions of \cite[\S3.1]{MS}. Let $G$ be a finite bipartite graph embedded in a disk, with boundary vertices labeled $1,\ldots,n$ in clockwise order. Each boundary vertex is joined by a single edge to an internal vertex. The internal vertices are colored black or white, and adjacent internal vertices have opposite colors. A \emph{matching} $M$ is a set of edges covering each internal vertex exactly once. To determine its \emph{boundary} $\partial M\subset[n]$, consider the unique edge at each boundary vertex $i$. If the internal neighbor of $i$ is white, then $i\in\partial M$ precisely when this edge belongs to $M$. If the neighbor is black, then $i\in\partial M$ precisely when this edge does not belong to $M$.

We say that $G$ \emph{represents} the positroid with bases $\mathcal B$ if the sets that occur as boundaries of matchings of $G$ are precisely the members of $\mathcal B$. By \cite[Theorem~3.1]{MS}, every positroid admits such a representation. For our construction, we choose a \emph{reduced} representation. A face of $G$ is a connected component of the complement of $G$ in the disk. Following \cite[\S3.1]{MS}, a graph $G$ representing $\mathcal B$ is called \emph{reduced} if each connected component of $G$ contains at least one boundary vertex, every internal vertex of degree one is adjacent to a boundary vertex, and $G$ has the fewest faces among all graphs representing $\mathcal B$. By \cite[Theorem~7.12(3)]{Lam}, choose a reduced planar bipartite graph $G$ whose boundary measurement map parametrizes the positroid cell associated with $\mathcal B$. Such a graph can be constructed recursively from the bounded affine permutation determined by the given Grassmann necklace, as explained in \cite[Theorem~6.2 and the proof of Theorem~7.12]{Lam}. By the conventions of \cite[\S4.1]{Lam}, every boundary vertex of $G$ has degree one and is adjacent to an internal vertex, and $G$ admits at least one almost perfect matching. These are precisely the matchings of \cite[\S3.1]{MS}, with the same boundary sets. Moreover, the trip conditions in \cite[\S7.1]{Lam} give the strand conditions in \cite[Theorem~4.1]{MS}, so $G$ is reduced in the sense of \cite{MS}.

For each $r$-element subset $J\subset[n]$, set
$$
q_J=\#\{M : M\text{ is a matching of }G\text{ with }\partial M=J\}.
$$
Since $G$ represents the positroid with bases $\mathcal B$, we have
$$
q_J>0\quad\Longleftrightarrow\quad J\in\mathcal B.
$$
For the necklace terms, reducedness gives the stronger conclusion that $q_{I_a}=1$ for every $a$. To see this, consider the face incident to the boundary arc from $a-1$ to $a$ in clockwise order, with indices taken modulo $n$. In the terminology of \cite[\S4.2]{MS}, the \emph{target label} of a face records the terminal vertices of the oriented graph strands that have the face on their left. By \cite[Proposition~4.3]{MS}, the target label of this particular face is $I_a$. Proposition~5.13 of \cite{MS} gives a unique matching for the source label of each boundary face, and the corresponding statement for target labels follows by the symmetry described in \cite[\S5.6]{MS}. Thus exactly one matching has boundary $I_a$. Recalling that $I_a=S_{a-1}$ for $1\le a\le n$ and that $S_n=S_0$, we obtain
$$
q_{S_i}=1\qquad(0\le i\le n).
$$

\smallskip\noindent\emph{Recovering the integer matrix.} Give every edge of $G$ weight $1$. The matching partition function for $J$ sums, over all matchings with boundary $J$, the product of the weights of the edges in the matching. With our choice of weights, each matching contributes $1$, so the value of the partition function is $q_J$. By \cite[Theorem~3.3]{MS}, the tuple $(q_J)_{|J|=r}$ lies in the affine cone over the Pl\"ucker embedding of $\operatorname{Gr}(r,n)$. Since $q_{S_0}=1$, this tuple is nonzero. The matrix description of the cone in \cite[\S2.2]{MS} therefore gives a complex $n\times r$ matrix $Q$ satisfying
$$
\Delta_J(Q)=q_J\qquad\text{for every $r$-element subset $J\subset[n]$}.
$$
Here we have transposed the matrix in \cite{MS}, so that $\Delta_J(Q)$ is the determinant formed by the rows indexed by $J$, taken in increasing order.

Write $S_0=\{s_1<\cdots<s_r\}$, and let $Q[S_0,:]$ be the square matrix formed by these rows. Its determinant is $q_{S_0}=1$. Set
$$
A=Q\bigl(Q[S_0,:]\bigr)^{-1}.
$$
The rows of $A$ indexed by $s_1,\ldots,s_r$ now form the identity matrix. Since the right-hand factor has determinant $1$, this multiplication preserves all maximal minors. Hence
$$
\Delta_J(A)=\Delta_J(Q)=q_J\qquad\text{for every $r$-element subset $J\subset[n]$}.
$$

It remains to see why the entries of $A$ are integers. The rows indexed by $S_0$ already have integer entries. For $j\notin S_0$ and $1\le t\le r$, replace the $t$-th row of the identity matrix $A[S_0,:]$ by the $j$-th row of $A$. Expanding the determinant along that row gives $A_{j,t}$. On the other hand, reordering the rows by increasing index identifies the same determinant, up to sign, with the maximal minor indexed by $(S_0\setminus\{s_t\})\cup\{j\}$. Thus
$$
A_{j,t}=\pm q_{(S_0\setminus\{s_t\})\cup\{j\}}\in\mathbb Z.
$$
We have therefore constructed an integer matrix $A$ whose maximal minors are the matching counts $q_J$. In particular, $\Delta_{S_i}(A)=1$ for every $0\le i\le n$, and $\Delta_J(A)=0$ whenever $S_i\not\le_i J$ for some $i$, as required.
\end{proof}

The following example illustrates how to construct the integer matrix in Proposition~\ref{GLn_nice_matrix} by counting matchings.

\begin{ex}
Consider the necklace from Example~\ref{two_strands_example}, given by
$$
S_0=S_4=\{1,2\},\qquad S_1=\{2,3\},\qquad S_2=\{3,4\},\qquad S_3=\{1,4\}.
$$
For $0\le i<4$, the set $S_i$ consists of the first two indices in the cyclic order $<_i$. Thus $S_i\le_i J$ for every two-element subset $J\subset[4]$, and $\mathcal B$ consists of all six such subsets.

Draw a square inside a disk and join each vertex of the square to the boundary vertex at the same angle. Color the internal vertices adjacent to $1$ and $3$ white, and those adjacent to $2$ and $4$ black.
$$
\begin{tikzpicture}[baseline=(current bounding box.center)]
\draw (0,0) circle (1.25);
\foreach \j/\ang in {1/90,2/0,3/-90,4/180}{
  \coordinate (u\j) at (\ang:0.68);
  \draw (u\j) -- (\ang:1.25);
  \fill (\ang:1.25) circle (1.5pt);
  \node at (\ang:1.47) {$\j$};
}
\draw (u1) -- (u2) -- (u3) -- (u4) -- cycle;
\foreach \j in {1,3}{\draw[fill=white] (u\j) circle (2.5pt);}
\foreach \j in {2,4}{\fill (u\j) circle (2.5pt);}
\end{tikzpicture}
$$

Write $q_{ab}$ for the number of matchings with boundary $\{a,b\}$. A matching with boundary $\{2,4\}$ uses none of the four boundary edges. It must therefore cover the four internal vertices by two opposite edges of the square, which can be done in exactly two ways. A matching with boundary $\{1,3\}$ uses all four boundary edges and is therefore unique.

For an example with cyclically adjacent labels, consider the boundary $\{1,2\}$. At the white neighbors of $1$ and $3$, the matching uses the boundary edge at $1$ and omits the one at $3$. At the black neighbors of $2$ and $4$, the rule is reversed, so the matching omits the boundary edge at $2$ and uses the one at $4$. The two remaining internal vertices, adjacent to $2$ and $3$, must then be matched by the edge of the square joining them. The same argument applies to the other three cyclically adjacent pairs. Hence
$$
q_{12}=q_{23}=q_{34}=q_{14}=1,\qquad q_{13}=1,\qquad q_{24}=2.
$$

Since $S_0=\{1,2\}$, we take the first two rows of $A$ to be $(1,0)$ and $(0,1)$. With these rows fixed, a row $(x,y)$ in position $j>2$ gives $\Delta_{\{1,j\}}(A)=y$ and $\Delta_{\{2,j\}}(A)=-x$. Thus the matching counts determine the last two rows, giving
$$
A=
\begin{pmatrix}
1&0\\
0&1\\
-q_{23}&q_{13}\\
-q_{24}&q_{14}
\end{pmatrix}
=
\begin{pmatrix}
1&0\\
0&1\\
-1&1\\
-2&1
\end{pmatrix}.
$$
The only minor not used to write down $A$ is $\Delta_{\{3,4\}}(A)=(-1)\cdot1-1\cdot(-2)=1=q_{34}$. Thus all six maximal minors agree with the matching counts, and each of the four necklace minors is equal to $1$.
\end{ex}

\subsubsection{Lower bounds for the ramification index}\label{ramification_lower_bounds}

The Grassmann necklace construction gives a uniform upper bound for the ramification index needed to lift a point. We now fix a Grassmann necklace $(S_0,\ldots,S_n)$ and ask how small the ramification index can be for the point it represents. In the proof of Theorem~\ref{postroid_GLn_construction}, we verified the prescribed reduction at each step $i$ by comparing the valuation of the Pl\"ucker coordinate indexed by $S_i$ with those of the other nonzero Pl\"ucker coordinates in the basis of the $i$-th lattice. We now use the prescribed reduction to derive inequalities that these valuations must satisfy for any lift.

Write $[i]=\{1,\ldots,i\}$, with $[0]=\varnothing$. As before, we normalize the valuation $v_\pi$ on $K$ by $v_\pi(\pi)=1$, so that $v_\pi(p)=e$. Let $W\subset\Lambda_n\otimes_{\mathbb Z_p}K$ be an $r$-dimensional subspace giving a lift of the prescribed point as in Lemma~\ref{GLn_subspace_version_lifting}. Choose a basis of $W$ and write its vectors as the columns of a matrix in the ambient basis $v_1,\ldots,v_n$. For each $r$-element subset $B\subset[n]$, put
$$
z_B=v_\pi(\Delta_B(W)),
$$
with $z_B=+\infty$ if the minor vanishes. Changing the chosen basis of $W$ adds the same constant to every finite $z_B$ and leaves infinite values unchanged. Since $z_B$ and $z_{S_i}$ occur on opposite sides of the inequality below, its validity is independent of the chosen basis.

\begin{prop}\label{necklace_minor_lower_bound}
For every $0\le i\le n$, the minor $\Delta_{S_i}(W)$ is nonzero. Moreover, for every $r$-element subset $B\subset[n]$, we have
$$
z_B+e|B\cap[i]|
\ge
z_{S_i}+e|S_i\cap[i]|+|S_i\setminus B|.
$$
\end{prop}

\begin{proof}
Fix $i$ and choose an $\mathcal O$-basis of $W\cap(\Lambda_i\otimes_{\mathbb Z_p}\mathcal O)$. Write these basis vectors as the columns of a matrix in the lattice basis
$$
v_1,\ldots,v_i,\;pv_{i+1},\ldots,pv_n.
$$
Since the intersection reduces to the coordinate subspace indexed by $S_i$, the submatrix formed by the rows in $S_i$ is invertible over $\mathcal O$. In particular, $\Delta_{S_i}(W)\ne0$. Multiplying the matrix on the right by the inverse of this submatrix, we may assume that its $S_i$ rows form the identity matrix. Every entry in a row outside $S_i$ then belongs to $\pi\mathcal O$.

Put $d=|S_i\setminus B|$. Since $B$ and $S_i$ have the same cardinality, exactly $d$ rows of the $B$ submatrix lie outside $S_i$. We may factor $\pi$ out of each of these rows, so the $B$ minor belongs to $\pi^d\mathcal O$. The $S_i$ minor is $1$. Thus, in the lattice basis, the valuation of the $B$ minor exceeds that of the $S_i$ minor by at least $d$.

It remains to express this comparison in the ambient basis. Passing from the ambient basis to the lattice basis divides row $j$ by $p$ for each $j>i$. Hence the difference between the valuations of the two minors in the lattice basis is
$$
\begin{aligned}
\bigl(z_B-e|B\setminus[i]|\bigr)-\bigl(z_{S_i}-e|S_i\setminus[i]|\bigr)
&=z_B-z_{S_i}+e\bigl(|B\cap[i]|-|S_i\cap[i]|\bigr).
\end{aligned}
$$
The change of basis within $W$ contributes the same amount to both valuations. The assertion follows from the lower bound $d=|S_i\setminus B|$.
\end{proof}

To obtain a lower bound depending only on the necklace, we apply Proposition~\ref{necklace_minor_lower_bound} at step $i$ with $B$ equal to another set in the necklace. The minors indexed by these two sets are both nonzero, so their valuations are finite. By choosing the comparisons cyclically, we can eliminate these valuations from the resulting inequalities.

\begin{cor}\label{necklace_cycle_lower_bound}
Choose $\ell\ge 2$ steps $i_1,\ldots,i_\ell$ in $\{0,\ldots,n-1\}$, in any order, and put $i_{\ell+1}=i_1$. Suppose that $S_{i_j}\ne S_{i_{j+1}}$ for every $1\le j\le\ell$. Then the denominator below is positive, and the ramification index of any lift satisfies
$$
e\ge
\left\lceil
\frac{\displaystyle\sum_{j=1}^{\ell}|S_{i_j}\setminus S_{i_{j+1}}|}
{\displaystyle\sum_{j=1}^{\ell}\bigl(|S_{i_{j+1}}\cap[i_j]|-|S_{i_j}\cap[i_j]|\bigr)}
\right\rceil.
$$
\end{cor}

\begin{proof}
For any lift, Proposition~\ref{necklace_minor_lower_bound} applied at step $i_j$ with $B=S_{i_{j+1}}$ gives
$$
z_{S_{i_{j+1}}}-z_{S_{i_j}}+e\bigl(|S_{i_{j+1}}\cap[i_j]|-|S_{i_j}\cap[i_j]|\bigr)\ge |S_{i_j}\setminus S_{i_{j+1}}|.
$$
Since $i_{\ell+1}=i_1$, the valuation terms cancel when we sum over $j$. We therefore obtain
$$
e\sum_{j=1}^{\ell}\bigl(|S_{i_{j+1}}\cap[i_j]|-|S_{i_j}\cap[i_j]|\bigr)
\ge \sum_{j=1}^{\ell}|S_{i_j}\setminus S_{i_{j+1}}|>0,
$$
where the strict inequality follows because consecutive sets are distinct and have the same cardinality. By Theorem~\ref{postroid_GLn_construction}, a lift exists for sufficiently large ramification index. Applying the displayed inequality to one such lift shows that the coefficient of $e$ is positive. This coefficient depends only on the necklace and the chosen steps. Dividing by it and using the integrality of $e$ gives the stated bound for every lift.
\end{proof}

For a single nontrivial strand, the corollary gives a lower bound in terms of just its number of vertices $s$ and its rank $r$. Follow the changes of the coordinate sets through one period, omitting the steps at which the set stays the same. There are $s$ replacements, and each contributes $1$ to the numerator. For a replacement $a\to b$, compare $S_{a-1}$ with $S_a$ at step $a-1$. The contribution to the denominator is
$$
|S_a\cap[a-1]|-|S_{a-1}\cap[a-1]|
=
\begin{cases}
1,&b<a,\\
0,&b>a.
\end{cases}
$$
Thus the denominator counts the descending edges. Their endpoints are precisely the initial indices of the strand, so there are $r$ of them. Reversing the comparisons gives a second bound. Indeed, comparing $S_a$ with $S_{a-1}$ at step $a$ gives a contribution of $1$ exactly when $b>a$, so the denominator now counts the $s-r$ ascending edges. At the end of the period we use $S_n=S_0$; intersecting two sets of the same cardinality with $[n]$ or with $[0]$ gives the same difference. We conclude that
$$
e\ge\max\left\{\left\lceil\frac{s}{r}\right\rceil,\left\lceil\frac{s}{s-r}\right\rceil\right\}
=\left\lceil\frac{s}{\min\{r,s-r\}}\right\rceil.
$$
For $r=1$, this recovers the optimal bound $e\ge s$. In higher rank, comparing nonconsecutive steps can improve the bound, as the following example shows.

\begin{ex}\label{optimal_ramification_gl4}
Return to Examples~\ref{one_strand_example} and~\ref{two_strands_example}, both with $n=4$ and $r=2$. Write $ab$ for $\{a,b\}$.

In Example~\ref{one_strand_example}, the necklace is
$$
(S_0,S_1,S_2,S_3)=(12,23,34,24).
$$
The strand has four vertices and rank two, so counting its ascending and descending edges gives $e\ge2$. To obtain the optimal bound, compare $12$ with $23$ at step $0$, then $23$ with $24$ at step $1$, and finally $24$ with $12$ at step $3$. Proposition~\ref{necklace_minor_lower_bound} gives
$$
z_{23}\ge z_{12}+1,\qquad
z_{24}\ge z_{23}+1,\qquad
z_{12}+e\ge z_{24}+1.
$$
Adding these inequalities gives $e\ge3$.

This bound is attained. For any $\mathcal O$ with $e\ge3$, take $W$ to be the $K$-subspace spanned by the columns of
$$
\begin{pmatrix}
1&0\\
0&1\\
\pi&\pi\\
\pi^2&0
\end{pmatrix}.
$$
In the order $12,13,14,23,24,34$, the valuations $z_B$ of the six maximal minors of this matrix are $0,1,+\infty,1,2,3$, respectively. For every $e\ge 3$, the quantity $z_B+e|B\cap[i]|$ has a unique minimum at each step $i=0,1,2,3$, attained at $12,23,34,24$, respectively. By the lattice calculation in the proof of Theorem~\ref{postroid_GLn_construction}, the four intersections therefore reduce to the prescribed coordinate subspaces. The minimum ramification index for this point is therefore $3$.

In Example~\ref{two_strands_example}, the necklace is
$$
(S_0,S_1,S_2,S_3)=(12,23,34,14).
$$
Comparing $12$ with $23$ at step $0$ and $23$ with $12$ at step $1$ gives
$$
z_{23}\ge z_{12}+1,\qquad z_{12}+e\ge z_{23}+1.
$$
Hence $e\ge2$. The two strands are $1\to3\to1$ and $2\to4\to2$. For every $e\ge2$, the direct sum of their rank-one lifts is
$$
W=K(v_1+\pi v_3)\oplus K(v_2+\pi v_4).
$$
Thus the minimum ramification index for this point is $2$. By the argument of Lemma~\ref{orbit_one_point}, applied in both directions, these minimum ramification indices are the same for every $k$-point in the respective orbits.
\end{ex}

\begin{rmk}
For the standard Iwahori local model for $\mathrm{GL}_n$ with $0<r<n$, any uniform ramification bound $N$ as in Theorem~\ref{main_theorem} satisfies
$$
N\ge \max\{r,n-r\}+1.
$$
Indeed, put $s=n-r+1$ and consider the necklace with $S_i=\{i+1\}\cup\{s+1,\ldots,n\}$ for $0\le i<s$ and $S_i=S_0$ for $s\le i\le n$. Apply Corollary~\ref{necklace_cycle_lower_bound} to the steps $0,1,\ldots,s-1$ in this order. Each comparison contributes $1$ to the numerator. The denominator receives its only nonzero contribution in the final comparison from $S_{s-1}$ to $S_0$, since $1\in[s-1]$ and $s\notin[s-1]$. Hence every lift of this point has $e\ge s=n-r+1$. This bound is attained for the given point: whenever $e\ge s$, the direct sum of the line spanned by $v_1+\pi v_2+\cdots+\pi^{s-1}v_s$ and the coordinate lines $Kv_{s+1},\ldots,Kv_n$ gives a lift by the rank-one construction in Theorem~\ref{GLn_strand_reduction}. The duality between the rank-$r$ and rank-$(n-r)$ local models gives $N\ge r+1$ as well.
\end{rmk}

\subsection{The case of $\mathrm{GSp}_{2g}$}

In this subsection, we extend the construction of \S\ref{gln_necklace} to the Siegel Iwahori local model $\mathcal M$ for $\mathrm{GSp}_{2g}$ and $\mu=(1^g,0^g)$. We again construct an integer matrix from the Grassmann necklace. The additional requirement is that its columns span a Lagrangian subspace with respect to the alternating form in Definition~\ref{local_model_GSp_def}.

The Grassmann necklaces arising from the standard representatives in the Siegel local model satisfy the duality relation \eqref{GSp_coordinate_duality}. The following proposition gives the matrix construction for such necklaces. We prove the proposition after Theorem~\ref{postroid_GSp_2g_construction}.

\begin{prop}\label{GSp_2g_nice_matrix}
Let $(S_0,\ldots,S_{2g})$ be a Grassmann necklace satisfying the duality relation \eqref{GSp_coordinate_duality}. There exists a $2g\times g$ integer matrix $A$ whose columns are pairwise orthogonal with respect to the standard alternating form and such that
$$
\Delta_{S_i}(A)\in\{1,-1\}\qquad(0\le i\le 2g).
$$
Moreover, for every $g$-element subset $J\subset[2g]$, we have $\Delta_J(A)=0$ whenever $S_i\not\le_i J$ for some $0\le i \le2g$.
\end{prop}

We now apply the construction from \S\ref{gln_necklace} with $n=2g$. The additional point in the Siegel case is to check that the resulting subspace is Lagrangian.

\begin{thm}\label{postroid_GSp_2g_construction}
Let $g\ge1$, and let $x=(W_0,\ldots,W_{2g})\in\mathcal M(k)$ be the point associated with a Grassmann necklace as in Proposition~\ref{GSp_2g_nice_matrix}, so that
$$
W_i=\bigoplus_{j\in S_i}kv_j\subset\Lambda_i\otimes_{\mathbb Z_p}k\qquad(0\le i\le 2g).
$$
For every complete DVR $\mathcal O$ as before with residue field $k$ and ramification index $e\ge 2g$, the point $x$ admits a lift to $\mathcal M(\mathcal O)$. Consequently, for every such $\mathcal O$, the reduction map
$$
\mathcal M(\mathcal O)\longrightarrow\mathcal M(k)
$$
is surjective.
\end{thm}

\begin{proof}
Choose a matrix $A$ as in Proposition~\ref{GSp_2g_nice_matrix}, and set
$$
D=\operatorname{diag}(1,\pi,\ldots,\pi^{2g-1}).
$$
In the basis $v_1,\ldots,v_{2g}$, let $W\subset\Lambda_{2g}\otimes_{\mathbb Z_p}K$ be the $K$-subspace spanned by the columns of $DA$. Since $\Delta_{S_0}(A)=\pm1$ and $D$ is invertible over $K$, the subspace $W$ has dimension $g$.

Under the standard alternating form, $v_j$ pairs nontrivially only with $v_{j^*}$. The corresponding diagonal entries of $D$ have product $\pi^{j-1}\pi^{j^*-1}=\pi^{2g-1}$ for every $j$. Hence
$$
\langle Du,Dv\rangle=\pi^{2g-1}\langle u,v\rangle
$$
for all $u,v\in\Lambda_{2g}\otimes_{\mathbb Z_p}K$. The columns of $A$ are pairwise orthogonal, so the columns of $DA$ are pairwise orthogonal as well. Thus $W$ is isotropic of dimension $g$, and hence Lagrangian.

We may now apply the lattice calculation in the proof of Theorem~\ref{postroid_GLn_construction} with $n=2g$. That calculation uses only that $A$ has entries in $\mathcal O$, that each $\Delta_{S_i}(A)$ is a unit, and that $\Delta_J(A)=0$ whenever $S_i\not\le_i J$. These properties follow from Proposition~\ref{GSp_2g_nice_matrix}. Since $e\ge 2g$, the intersection
$$
W\cap(\Lambda_i\otimes_{\mathbb Z_p}\mathcal O)
$$
reduces to $W_i$ in the original copy of $\Lambda_i\otimes_{\mathbb Z_p}k$ for every $0\le i\le 2g$. Lemma~\ref{GSp_subspace_version_lifting} therefore gives a lift of $x$. Since each Iwahori orbit contains a representative of this form, Lemma~\ref{orbit_one_point} gives surjectivity over the same $\mathcal O$.
\end{proof}

\begin{proof}[Proof of Proposition~\ref{GSp_2g_nice_matrix}]
As in \S\ref{gln_necklace}, write $I_a=S_{a-1}$ for $1\le a\le 2g$, with the indices of the necklace read modulo $2g$. In this notation, \eqref{GSp_coordinate_duality} gives
$$
I_{a^*+1}=S_{2g-(a-1)}=[2g]\setminus\{j^*:j\in I_a\}.
$$
This is precisely the symmetry condition in \cite[Theorem~3.1(iv)]{KS}. By the implication from (iv) to (i) in that theorem and the bridge construction in its proof, we may choose a reduced planar bipartite graph $G$ representing the positroid of this necklace such that reflection across a diameter sends boundary vertex $j$ to $j^*$ and interchanges the colors of the internal vertices.

Give every edge of $G$ weight $1$, and let $q_J$ be the number of matchings with boundary $J$. Apply the construction in the proof of Proposition~\ref{GLn_nice_matrix} to this graph. It gives a $2g\times g$ integer matrix $B$ such that
$$
\Delta_J(B)=q_J\qquad\text{for every $g$-element subset $J\subset[2g]$}.
$$
In particular, $\Delta_{S_i}(B)=1$ for every $i$, and $\Delta_J(B)=0$ whenever $S_i\not\le_i J$ for some $i$.

The symmetry of $G$ gives one further property of these minors. If a matching uses the boundary edge at $j$, its reflection uses the boundary edge at $j^*$. Since the internal neighbors of $j$ and $j^*$ have opposite colors, the matching boundary convention implies that $j$ belongs to the original boundary if and only if $j^*$ is absent from the reflected boundary. Reflection is therefore a bijection from matchings with boundary $J$ to matchings with boundary $[2g]\setminus\{j^*:j\in J\}$, as observed in \cite[\S3]{KS}. The two matching counts are equal, so
$$
\Delta_J(B)=\Delta_{[2g]\setminus\{j^*:j\in J\}}(B)\qquad\text{for every $g$-element subset $J\subset[2g]$}.
$$

By \cite[Theorem~5.16]{Kar}, these equalities imply that the columns of $B$ span a Lagrangian subspace for the alternating form used in \cite[\S2.2.2]{Kar}. In coordinates, this means that any two columns $u,v$ of $B$ satisfy
$$
\sum_{j=1}^g(-1)^{j+1}\bigl(u_jv_{j^*}-u_{j^*}v_j\bigr)=0.
$$

To pass to the alternating form in Definition~\ref{local_model_GSp_def}, multiply row $j^*$ of $B$ by $(-1)^{j+1}$ for each $1\le j\le g$, and denote the resulting matrix by $A$. Indeed, for the columns $\widetilde u,\widetilde v$ of $A$ corresponding to $u,v$, we have
$$
\langle\widetilde u,\widetilde v\rangle
=\sum_{j=1}^g\bigl(\widetilde u_j\widetilde v_{j^*}-\widetilde u_{j^*}\widetilde v_j\bigr)
=\sum_{j=1}^g(-1)^{j+1}\bigl(u_jv_{j^*}-u_{j^*}v_j\bigr)
=0.
$$
Thus the columns of $A$ are pairwise orthogonal for the required form. Each row multiplication changes a maximal minor by at most a sign, so $\Delta_{S_i}(A)=\pm1$ for every $i$, and all the required minors still vanish.
\end{proof}

The following example illustrates the construction in Proposition~\ref{GSp_2g_nice_matrix} for $\mathrm{GSp}_4$. We count matchings of a symmetric graph and then change the sign of one row to obtain the required integer matrix. In Remark~\ref{GSp4_optimality}, we use this matrix to construct a lift attaining the minimum ramification index for the point in this example.

\begin{ex}\label{GSp4_necklace_matrix_example}
Return to the self-dual strand of Example~\ref{GSp_self_dual_strand_example}. Write $ab$ for $\{a,b\}$. Its necklace is
$$
(S_0,S_1,S_2,S_3,S_4)=(12,23,13,14,12).
$$
At steps $0,1,3$, the elements of $S_i$ are the first two indices in the cyclic order $<_i$. At step $2$, the order is $3<_2 4<_2 1<_2 2$, and $S_2=13$ consists of the first and third indices. Thus $34$ is the only pair excluded by the necklace inequalities.

Consider the following reduced graph, with all edge weights equal to $1$. Reflection across the dashed diameter exchanges $1$ with $4$, $2$ with $3$, and the two internal vertices.
$$
\begin{tikzpicture}[baseline=(current bounding box.center)]
\draw (0,0) circle (1.25);
\draw[dashed,gray] (-1.25,0) -- (1.25,0);
\coordinate (upper) at (0,0.48);
\coordinate (lower) at (0,-0.48);
\foreach \j/\ang/\vertex in {1/135/upper,2/45/upper,3/-45/lower,4/-135/lower}{
  \coordinate (p\j) at (\ang:1.25);
  \draw (\vertex) -- (p\j);
  \node at (\ang:1.48) {$\j$};
}
\draw (upper) -- (lower);
\fill (upper) circle (3pt);
\draw[fill=white] (lower) circle (3pt);
\foreach \j in {1,2}{\draw[fill=white] (p\j) circle (2pt);}
\foreach \j in {3,4}{\fill (p\j) circle (2pt);}
\end{tikzpicture}
$$

The matching that uses the internal edge uses no boundary edges. Its boundary is $12$, since the internal neighbor of $1$ and $2$ is black. Every other matching uses one of the two upper boundary edges and one of the two lower boundary edges. Its boundary consists of the unused upper label and the used lower label. Thus each of $13,14,23,24$ occurs exactly once, and
$$
q_{12}=q_{13}=q_{14}=q_{23}=q_{24}=1,\qquad q_{34}=0.
$$
In particular, reflection exchanges the matchings with boundaries $14$ and $23$.

Since $S_0=12$, take the first two rows of $B$ to be the identity matrix. For $j=3,4$, the minor $\Delta_{1j}(B)$ is the second entry of row $j$, and $\Delta_{2j}(B)$ is the negative of its first entry. The matching counts therefore give
$$
B=\begin{pmatrix}
1&0\\
0&1\\
-q_{23}&q_{13}\\
-q_{24}&q_{14}
\end{pmatrix}
=\begin{pmatrix}
1&0\\
0&1\\
-1&1\\
-1&1
\end{pmatrix}.
$$
The reflection identity $q_{14}=q_{23}$ gives $\Delta_{14}(B)-\Delta_{23}(B)=0$. To pass to the alternating form of Definition~\ref{local_model_GSp_def}, we change the sign of row $3=2^*$ as in the proof of Proposition~\ref{GSp_2g_nice_matrix}. This gives
$$
A=\begin{pmatrix}
1&0\\
0&1\\
1&-1\\
-1&1
\end{pmatrix}.
$$
The pairing of its two columns is $\Delta_{14}(A)+\Delta_{23}(A)=1-1=0$. The necklace minors, in order from $S_0$ to $S_3$, are $1,-1,-1,1$. The only vanishing minor of size two is $\Delta_{34}(A)$.
\end{ex}

The vanishing of $\Delta_{34}(A)$ in the preceding example allows us to sharpen the ramification bound for this point. We use the same matrix to construct a lift and then consider the remaining strands to obtain the optimal uniform bound in genus two.

\begin{rmk}\label{GSp4_optimality}
The minimum ramification index needed to lift the point in the preceding example is $3$. Moreover, $N=3$ is the optimal uniform bound for the Siegel Iwahori local model for $\mathrm{GSp}_4$.

We first determine the minimum for the point in the example. Its necklace is $(12,23,13,14)$. Every lift of this point also gives a lift in the $\mathrm{GL}_4$ local model, so Proposition~\ref{necklace_minor_lower_bound} applies. At steps $0,2,1$, compare $12$ with $13$, $13$ with $23$, and $23$ with $12$, respectively. This gives
$$
z_{13}\geq z_{12}+1,\qquad z_{23}\geq z_{13}+1,\qquad z_{12}+e\geq z_{23}+1.
$$
Adding the three inequalities gives $e\geq3$.

To attain this bound, take the matrix $A$ computed in the example and set $D=\operatorname{diag}(1,\pi,\pi^2,\pi^3)$ as in the proof of Theorem~\ref{postroid_GSp_2g_construction}. At step $i$, the weight contributed by the diagonal factors to the minor indexed by $J$ is
$$
\sum_{j\in J}(j-1)+e|J\cap[i]|.
$$
Here $\Delta_{34}(A)=0$, and the other five maximal minors are all equal to $\pm1$. For instance, at step $2$ the weights of $12,13,14,23,24$ are $2e+1,e+2,e+3,e+3,e+4$, respectively. Thus, among the five pairs indexing nonzero minors, the weight at step $2$ is uniquely minimized at $S_2=13$ for every $e\geq3$. Comparing the same five pairs at all four steps gives the unique minima
$$
1,\quad 3,\quad e+2,\quad e+3,
$$
attained at $12,23,13,14$, respectively. The columns of $DA$ therefore span a Lagrangian subspace whose lattice intersections have the prescribed reductions. This proves that the minimum for this point is $3$.

It remains to show that $e\geq3$ suffices for every standard orbit representative. By Theorem~\ref{GSp_strand_reduction}, $e\geq2$ already suffices for a self-dual strand of rank one or a pair of distinct dual strands in genus two, since each strand in such a pair has at most two vertices. Singleton strands lift by their coordinate lines. We therefore need only consider self-dual strands with four vertices. Duality acts on such a cycle by rotation through two vertices, so a cycle starting at $1$ has $1^*=4$ as its third vertex. The two possibilities are
$$
1\to3\to4\to2\to1,\qquad 1\to2\to4\to3\to1.
$$
By the definition of a strand, the initial indices are precisely the targets of the descending arrows. They are therefore $1,2$ for the first cycle and $1,3$ for the second. The first cycle gives the strand of the preceding example, while the second gives the necklace $(13,23,34,14)$. Choose a matrix $A$ for this necklace as in Proposition~\ref{GSp_2g_nice_matrix}. Since $S_0=13$, the necklace inequality at step $0$ gives $\Delta_{12}(A)=0$. This time take
$$
D=\operatorname{diag}(1,\pi,\pi,\pi^2).
$$
The diagonal entries at each pair of dual indices have product $\pi^2$, so $D$ preserves the Lagrangian condition. Among the five pairs $13,14,23,24,34$, the diagonal weights at steps $0,1,2,3$ have unique minima
$$
1,\quad 2,\quad 3,\quad e+2,
$$
attained at $13,23,34,14$, respectively, whenever $e\geq3$. Since $A$ has integer entries and each necklace minor is a unit, the lattice calculation in the proof of Theorem~\ref{postroid_GLn_construction} shows that the intersections of the $K$-span of the columns of $DA$ with the standard lattices have the prescribed reductions. This gives a lift of the second representative. By Lemma~\ref{orbit_one_point}, every $k$-point therefore lifts over the prescribed DVR whenever $e\geq3$. The lower bound for the first representative proves optimality.
\end{rmk}

The second cycle in Remark~\ref{GSp4_optimality} belongs to a family of self-dual strands that gives a lower bound in every genus. For $g\ge1$, consider the strand given by the cycle
$$
1\to\cdots\to g\to 1^*\to\cdots\to g^*\to 1.
$$
Replacing each label by its dual rotates the cycle by $g$ places, so the strand is self-dual. Put $T=\{g+1,\ldots,2g-1\}$, with $T=\varnothing$ when $g=1$. The targets of the descending arrows are $1$ and the elements of $T$, so $S_0=T\cup\{1\}$. During the first $g$ steps, the coordinates in $T$ remain unchanged, while the remaining coordinate follows the path from $1$ through $g$ to $1^*=2g$. Hence
$$
S_i=T\cup\{i+1\}\quad(0\le i<g),\qquad S_g=T\cup\{2g\}.
$$

Every lift of this point also gives a lift in the $\mathrm{GL}_{2g}$ local model, so we may apply Corollary~\ref{necklace_cycle_lower_bound} to the steps $0,1,\ldots,g$ in this order, returning from $S_g$ to $S_0$. Each of the $g+1$ comparisons changes one index and thus contributes $1$ to the numerator. For $0\le i<g$, both indices involved in the change from $S_i$ to $S_{i+1}$ lie outside $[i]$, so the contribution to the denominator is zero. Only the final comparison contributes to the denominator, since it replaces $2g$ by $1$ at step $g$. The denominator is therefore $1$, and every lift of this point has $e\ge g+1$. We now show that this lower bound is attained for the given point. Let $\mathcal O$ be any complete DVR as above with $e\ge g+1$. In $\Lambda_{2g}\otimes_{\mathbb Z_p}K$, let $W$ be the $K$-span of the vectors
$$
w=\sum_{j=1}^{g}\pi^{j-1}v_j+\pi^g v_{2g},
\qquad
u_j=v_{j^*}-\pi^{j-1}v_{2g}\quad(2\le j\le g).
$$
These $g$ vectors are linearly independent, as one sees from their coefficients at $v_1$ and at $v_{j^*}$ for $2\le j\le g$. The vectors $u_j$ are pairwise orthogonal, and $\langle w,u_j\rangle=\pi^{j-1}-\pi^{j-1}=0$ for every $2\le j\le g$. Thus $W$ is Lagrangian.

We check its lattice intersections for $0\le i\le g$, using the basis $v_1,\ldots,v_i,pv_{i+1},\ldots,pv_{2g}$ of $\Lambda_i\otimes_{\mathbb Z_p}\mathcal O$. Since $j^*>g$ for $2\le j\le g$, the vectors $pu_j$ reduce to the basis vectors $pv_{j^*}$ indexed by $T$. To recover the remaining index of $S_i$, consider
$$
p\pi^{-i}w
=\sum_{j=1}^{i}p\pi^{j-1-i}v_j
+\sum_{j=i+1}^{g}\pi^{j-1-i}(pv_j)
+\pi^{g-i}(pv_{2g}).
$$
Every coefficient in the first sum belongs to $\pi\mathcal O$, since $e+j-1-i\ge e-i\ge1$. If $i<g$, the first term of the second sum is $pv_{i+1}$, and all subsequent terms, including the final term at $pv_{2g}$, have coefficients in $\pi\mathcal O$. If $i=g$, the second sum is empty and the final term is $pv_{2g}$. Thus the reductions of $pu_2,\ldots,pu_g,p\pi^{-i}w$ form precisely the coordinate basis indexed by $S_i$. These vectors span $W$ over $K$, and their reductions are linearly independent, so they form an $\mathcal O$-basis of $W\cap(\Lambda_i\otimes_{\mathbb Z_p}\mathcal O)$. The intersections for $g<i\le 2g$ have the prescribed reductions by self-duality, as in Lemma~\ref{GSp_subspace_version_lifting}.

It follows that the minimum ramification index for this point is exactly $g+1$ in every genus. For the Siegel Iwahori local model as a whole, the optimal uniform bound therefore lies between $g+1$ and $2g$, the upper bound being given by Theorem~\ref{postroid_GSp_2g_construction}. The uniform bound equals $g+1$ for $g=1$ and, by Remark~\ref{GSp4_optimality}, for $g=2$. We conjecture that the same equality holds in every genus.

\begin{conject}\label{Siegel_optimal_ramification}
Let $\mathcal M$ be the Siegel Iwahori local model for $\mathrm{GSp}_{2g}$ over $\mathbb Z_p$, with $g\ge1$. For every complete DVR $\mathcal O$ extending $\mathbb Z_p$, with finite residue field $k$ and ramification index $e\ge g+1$, the reduction map
$$
\mathcal M(\mathcal O)\longrightarrow\mathcal M(k)
$$
is surjective.
\end{conject}

Preliminary computations in genera $3\le g\le 8$ provide further evidence for the conjecture. For each self-dual strand using all $2g$ indices in these genera, the computation searches for a $2g\times g$ integer matrix $A$ of rank $g$ with pairwise orthogonal columns and integers $d_1,\ldots,d_{2g}$ such that $d_j+d_{j^*}$ is independent of $j$. This condition ensures that $D=\operatorname{diag}(\pi^{d_1},\ldots,\pi^{d_{2g}})$ preserves the alternating form up to a scalar. The output suggests that $A$ and the weights $d_j$ can be chosen so that the intersections of the $K$-span of the columns of $DA$ with the standard lattices have the prescribed reductions whenever $e\ge g+1$.

A self-dual strand on fewer than $2g$ indices reduces to lower genus by restricting to its support. For a pair of distinct dual strands with $s$ vertices each, we have $s\le g$. Theorem~\ref{postroid_GLn_construction} for $\mathrm{GL}_s$ gives a lift of one strand whenever $e\ge s$, and taking its annihilator in the coordinate space of the other strand gives the required lift of the pair, as in the proof of Theorem~\ref{GSp_strand_reduction}.

\section{Lifting via Curves in the Special Fiber}\label{curves_special_fiber}

In this section, we prove the existence of a uniform ramification bound for every split local model satisfying the hypotheses of Theorem~\ref{main_theorem}. By Lemma~\ref{parahoric_reduce_to_Iwahori}, it suffices to consider Iwahori level. For each standard representative in the special fiber, we construct a curve through that point whose generic point lies in the relative smooth locus. We then use the formal germ of the curve at the origin to lift the representative over every complete DVR extension of sufficiently large ramification index.

\subsection{Curves through the standard representatives}

We retain the notation and hypotheses of Theorem~\ref{main_theorem}. Throughout this subsection, we take $\mathcal P=\mathcal I$ to be an Iwahori group scheme and write $\mathcal M=\mathcal M_{\mathcal I}$ for the associated local model. Let $I$ denote the corresponding positive loop Iwahori group acting on the split affine flag variety over $k$ containing $\mathcal M_k$. Choose a split maximal torus whose apartment contains the alcove defining $\mathcal I$, and write $\widetilde W$ for the associated extended affine Weyl group. Using the identification in \cite[\S4.1.1]{PZ}, we view $\widetilde W$ as the Iwahori--Weyl group on the equal-characteristic side. For each $w\in\widetilde W$, choose a representative $\dot w$ in the torus normalizer over the Laurent series ring over $k$, and let $x_w=\dot wI/I$ be the corresponding $k$-point of the affine flag variety. Let $C_w=I\cdot x_w$ be the Schubert cell of $w$, and let $X_w$ be its closure with the reduced structure.

Let $W_0$ denote the finite Weyl group of $G$ with respect to the chosen torus, and choose a representative $\mu$ of $\{\mu\}$ in its cocharacter lattice. Recall that $\operatorname{Adm}(\mu)$ consists of the elements $w\in\widetilde W$ such that $w\leq t^\lambda$ in the Bruhat order for some $\lambda\in W_0\cdot\mu$, where $t^\lambda$ denotes translation by $\lambda$ \cite[(9.17)]{PZ}. By \cite[Theorem~6.12]{HR}, the reduced geometric special fiber of $\mathcal M$ is the union of the Schubert varieties $X_{w,\bar k}$ for $w\in\operatorname{Adm}(\mu)$. Since $w\leq t^\lambda$ implies $X_w\subseteq X_{t^\lambda}$ and each $t^\lambda$ with $\lambda\in W_0\cdot\mu$ is itself admissible, the varieties $X_{t^\lambda,\bar k}$ already cover this union. As $k$ is perfect and each $X_{t^\lambda}$ is defined over $k$, we obtain the following equality of reduced closed subschemes over $k$:
$$
(\mathcal M_k)_{\mathrm{red}}=\bigcup_{\lambda\in W_0\cdot\mu}X_{t^\lambda}.
$$

\begin{lem}\label{schubert_curve_lifting}
For every $w\in\operatorname{Adm}(\mu)$, there is a $k$-morphism $\gamma_w\colon\mathbb A^1_k\to\mathcal M_k$ such that $\gamma_w(0)=x_w$ and the generic point of $\mathbb A^1_k$ maps into the smooth locus of $\mathcal M$ over $\mathcal O$.
\end{lem}

\begin{proof}
By admissibility, choose $v=t^\lambda$ with $w\le v$ and $\lambda$ in the finite Weyl group orbit of $\mu$. By the proof of \cite[Theorem~6.12]{HR}, the cell $C_v$ lies in the smooth locus of $\mathcal M$ over $\mathcal O$.

We now construct a curve through $x_w$ whose generic point lies in $C_v$. Write $v=s_1\cdots s_\ell\tau$, where $s_1\cdots s_\ell$ is a reduced expression in the affine Weyl group and $\tau$ has length zero. Since $w\le v$, the subword characterization of the Bruhat order allows us to choose positions $1\le j_1<\cdots<j_d\le\ell$ such that
$$
w=s_{j_1}\cdots s_{j_d}\tau,
$$
where $s_{j_1}\cdots s_{j_d}$ is a reduced expression for $w\tau^{-1}$. Let $J=\{j_1,\ldots,j_d\}$ be the set of these positions. Choose representatives $\dot s_j$ and $\dot\tau$ in the normalizer of the chosen torus over the Laurent series ring, as in the definition of $x_w$. For each $j$, let $\alpha_j$ be the simple affine root corresponding to $s_j$, and let $u_{-\alpha_j}$ be the corresponding opposite root homomorphism from $\mathbb G_{a,k}$ to the loop group \cite[\S3.5]{dCHL18}.

Let $t$ be the coordinate on $\mathbb A^1_k$, independent of the variable defining the loop group. Set
$$
h_j(t)=
\begin{cases}
\dot s_j, & j\in J,\\
u_{-\alpha_j}(t), & j\notin J.
\end{cases}
$$
We have $u_{-\alpha_j}(0)=1$. For every $c\in\bar k^\times$, the rank-one Bruhat decomposition gives $u_{-\alpha_j}(c)\in I\dot s_jI$ over $\bar k$. 

Multiplying the factors and passing to the affine flag variety gives a morphism over $k$,
$$
\gamma_w(t)=h_1(t)\cdots h_\ell(t)\dot\tau I/I.
$$
At $t=0$, the factors outside $J$ are all equal to $1$, and the product of the remaining factors, followed by $\dot\tau$, represents $w$. It therefore has the same right $I$-coset as $\dot w$, so $\gamma_w(0)=x_w$.

For every $c\in\bar k^\times$, all the factors $h_j(c)$ belong to $I\dot s_jI$ over $\bar k$. Since $s_1\cdots s_\ell$ is reduced, repeated application of \cite[(3.36)]{dCHL18} puts their product in $I\dot s_1\cdots\dot s_\ell I$. Right multiplication by $\dot\tau$, which normalizes $I$, then gives $\gamma_w(c)\in C_v(\bar k)$. The points $c\in\bar k^\times$ are dense in $\mathbb A^1_{\bar k}$. Since $\mathbb A^1_{\bar k}$ is reduced and $X_{v,\bar k}$ is closed, the base change of $\gamma_w$ factors through $X_{v,\bar k}$. Hence $\gamma_w$ factors through $X_v\subset\mathcal M_k$ over $k$. The inverse image of $C_v$ is now a nonempty open subset of $\mathbb A^1_k$, so it contains the generic point. When $w=v$, the construction gives the constant curve at $x_v$.
\end{proof}

\subsection{Lifting a point via a formal arc}

Let $\pi$ be a uniformizer of $\mathcal O$. If $\mathcal O\subset\widetilde{\mathcal O}$ is an extension of DVRs with ramification index $e=e(\widetilde{\mathcal O}/\mathcal O)$ and $\widetilde{\pi}$ is a uniformizer of $\widetilde{\mathcal O}$, then
$$
\pi\widetilde{\mathcal O}=\widetilde{\pi}^{e}\widetilde{\mathcal O}.
$$
In particular, the structure map $\mathcal O\to\widetilde{\mathcal O}/\widetilde{\pi}^{e}\widetilde{\mathcal O}$ factors through $k$. This allows us to use the first $e$ coefficients of a formal curve in the special fiber to obtain an approximate solution over $\widetilde{\mathcal O}$.

\begin{lem}\label{curve_to_dvr_lift}
Let $X$ be a scheme of finite type over $\mathcal O$, and let $\gamma\colon\operatorname{Spec}k\pot{t}\to X_k$ be a $k$-morphism whose value at the closed point is $x\in X(k)$. Suppose that the generic point of $\operatorname{Spec}k\pot{t}$ maps into the smooth locus of $X$ over $\mathcal O$. There exists an integer $N_\gamma\ge1$ such that, for every complete DVR extension $\mathcal O\subset\widetilde{\mathcal O}$ with ramification index $e\ge N_\gamma$ and residue field $\widetilde{k}$, there is a point of $X(\widetilde{\mathcal O})$ reducing to the image of $x$ in $X(\widetilde{k})$.
\end{lem}

\begin{proof}
Choose an affine open neighborhood $U$ of $x$ in $X$ and a presentation
$$
U=\operatorname{Spec}(P/J),\qquad P=\mathcal O[X_1,\ldots,X_m].
$$
The inverse image of $U$ contains the closed point of $\operatorname{Spec}k\pot{t}$ and hence the whole spectrum. Thus $\gamma$ gives an $\mathcal O$-algebra homomorphism $\gamma^*\colon P\to k\pot{t}$ killing $J$. Let $\mathfrak q=\ker(\gamma^*)$. Since the generic point of $\operatorname{Spec}k\pot{t}$ corresponds to the zero ideal, its image in $U=\operatorname{Spec}(P/J)$ is the point $\mathfrak q/J$. For $h\in P$, the condition $h\notin\mathfrak q$ means that the series $\gamma^*(h)$ is nonzero, although its constant term may vanish.

\smallskip\noindent\emph{Choosing equations at the generic point of the curve.}
Since $X$ is smooth over $\mathcal O$ at $\mathfrak q/J$, the localized conormal map
$$
(J/J^2)_{\mathfrak q}\longrightarrow (P/J)_{\mathfrak q}^{\,m},\qquad f\longmapsto\left(\frac{\partial f}{\partial X_1},\ldots,\frac{\partial f}{\partial X_m}\right)
$$
is a split injection with finite free source \cite[Tag 07BU]{StaPro}. Here the subscript $\mathfrak q$ on a $P/J$-module denotes localization at $\mathfrak q/J$. Choose $f_1,\ldots,f_r$ from a finite generating set of $J$ so that their classes form a basis of $(J/J^2)_{\mathfrak q}$. This can be done by first choosing a basis modulo the maximal ideal and then applying Nakayama's lemma. Since the conormal map is split injective, the images of these basis vectors remain linearly independent over the residue field at $\mathfrak q$. After reordering the variables, we therefore have
$$
\Delta:=\det\left(\frac{\partial f_i}{\partial X_j}\right)_{1\le i,j\le r}\notin\mathfrak q.
$$
When $r=0$, we set $\Delta=1$.

The same equations generate $J_{\mathfrak q}$ as an ideal of $P_{\mathfrak q}$. Indeed, generation modulo $J_{\mathfrak q}^2$ gives
$$
J_{\mathfrak q}=(f_1,\ldots,f_r)_{\mathfrak q}+J_{\mathfrak q}^2,
$$
and Nakayama's lemma applies since $J_{\mathfrak q}\subset\mathfrak qP_{\mathfrak q}$. For each member of a finite generating set of $J$, we may thus choose an element of $P\setminus\mathfrak q$ that multiplies it into $(f_1,\ldots,f_r)$ in $P$. Taking the product of these elements gives $h\in P$ such that
$$
h\notin\mathfrak q,\qquad hJ\subset(f_1,\ldots,f_r).
$$
Both $\gamma^*(h)$ and $\gamma^*(\Delta)$ are nonzero. Set
$$
c=v_t(\gamma^*(h)),\qquad d=v_t(\gamma^*(\Delta)),\qquad N_\gamma=1+\max\{2d,c+d\}.
$$

\smallskip\noindent\emph{Obtaining an approximate solution.}
Fix $\widetilde{\mathcal O}$ as in the lemma with $e\ge N_\gamma$, and normalize its valuation by $v_{\widetilde{\pi}}(\widetilde{\pi})=1$. Since $\pi\widetilde{\mathcal O}=\widetilde{\pi}^{e}\widetilde{\mathcal O}$, the structure map induces a homomorphism $k\to\widetilde{\mathcal O}/\widetilde{\pi}^{e}\widetilde{\mathcal O}$. Sending $t$ to the class of $\widetilde{\pi}$ therefore defines a $k$-algebra map
$$
k\pot{t}/(t^e)\longrightarrow\widetilde{\mathcal O}/\widetilde{\pi}^{e}\widetilde{\mathcal O}.
$$
If the first nonzero term of a truncated series has degree $j<e$, its image lies in $\widetilde{\pi}^j\widetilde{\mathcal O}/\widetilde{\pi}^{e}\widetilde{\mathcal O}$ and is nonzero modulo $\widetilde{\pi}^{j+1}$, since its leading coefficient has nonzero image in $\widetilde{k}$.

Compose $\gamma^*$ with truncation and this map, and lift the images of $X_1,\ldots,X_m$ to a tuple $a\in\widetilde{\mathcal O}^{\,m}$. Since $\gamma^*$ kills $J$, we have $f(a)\in\widetilde{\pi}^{e}\widetilde{\mathcal O}$ for every $f\in J$. Moreover, $e>c$ and $e>d$, so the leading terms of $\gamma^*(h)$ and $\gamma^*(\Delta)$ survive the truncation. Thus
$$
v_{\widetilde{\pi}}(h(a))=c,\qquad v_{\widetilde{\pi}}(\Delta(a))=d.
$$

\smallskip\noindent\emph{Correcting the selected equations.}
We claim that there exists $b\in\widetilde{\mathcal O}^{\,m}$ such that
$$
f_1(b)=\cdots=f_r(b)=0,\qquad b\equiv a\pmod{\widetilde{\pi}^{e-d}}.
$$
For $r>0$, this claim is a special case of Elkik's approximation lemma \cite[\S I, Lemme~1]{Elkik} applied to the system $f_1,\ldots,f_r$. We give a direct proof to make the dependence on $d$ explicit.

For $r=0$, take $b=a$. Suppose $r>0$. We vary only the first $r$ coordinates of $a$. Let
$$
H=\left(\frac{\partial f_i}{\partial X_j}(a)\right)_{1\le i,j\le r},
$$
so that $\det H=\Delta(a)$. For a column $Y$ of $r$ variables, set
$$
\Phi_i(Y)=\widetilde{\pi}^{-e}f_i\bigl(a+\widetilde{\pi}^{e-d}(\operatorname{adj}(H)Y,0)\bigr)\qquad(1\le i\le r),
$$
where $(\operatorname{adj}(H)Y,0)$ is obtained by appending $m-r$ zeros to $\operatorname{adj}(H)Y$.

Setting $Y=0$ gives $\Phi_i(0)=\widetilde{\pi}^{-e}f_i(a)$. Thus the constant term of $\Phi_i$ lies in $\widetilde{\mathcal O}$, since $f_i(a)\in\widetilde{\pi}^{e}\widetilde{\mathcal O}$. Its linear term is $\widetilde{\pi}^{-d}$ times the $i$-th entry of $H\operatorname{adj}(H)Y$, hence equals $\widetilde{\pi}^{-d}\Delta(a)Y_i$. Each term of degree at least two acquires at least two factors of $\widetilde{\pi}^{e-d}$ before division by $\widetilde{\pi}^e$. Its coefficient is therefore divisible by $\widetilde{\pi}^{e-2d}$. Since $e>2d$ and $v_{\widetilde{\pi}}(\Delta(a))=d$, each $\Phi_i$ has coefficients in $\widetilde{\mathcal O}$ and satisfies
$$
\Phi_i(Y)\equiv\widetilde{\pi}^{-e}f_i(a)+\bigl(\widetilde{\pi}^{-d}\Delta(a)\bigr)Y_i\pmod{\widetilde{\pi}}.
$$
The coefficient $\widetilde{\pi}^{-d}\Delta(a)$ is a unit. Thus each reduced equation determines $Y_i$ uniquely in $\widetilde{k}$, and the Jacobian matrix of the reduced system is an invertible scalar matrix. By the Jacobian criterion, the scheme defined by $\Phi_1,\ldots,\Phi_r$ is \'etale over $\widetilde{\mathcal O}$ at this common zero. Since $\widetilde{\mathcal O}$ is henselian, the common zero lifts to a solution $y\in\widetilde{\mathcal O}^{\,r}$ of all $r$ equations \cite[Tag~04GG, (8)]{StaPro}. Set
$$
b=a+\widetilde{\pi}^{e-d}(\operatorname{adj}(H)y,0).
$$
Then $b\equiv a\pmod{\widetilde{\pi}^{e-d}}$, and the definition of $\Phi_i$ gives $f_i(b)=\widetilde{\pi}^{e}\Phi_i(y)=0$ for every $1\le i\le r$, as claimed.

\smallskip\noindent\emph{Recovering all the equations.}
Since $h$ is a polynomial and $b\equiv a\pmod{\widetilde{\pi}^{e-d}}$, we have $h(b)-h(a)\in\widetilde{\pi}^{e-d}\widetilde{\mathcal O}$. The choice of $N_\gamma$ gives $e-d>c=v_{\widetilde{\pi}}(h(a))$. It follows that $v_{\widetilde{\pi}}(h(b))=c$, so $h(b)\ne0$. For every $f\in J$, the inclusion $hJ\subset(f_1,\ldots,f_r)$ now gives $h(b)f(b)=0$. Since $\widetilde{\mathcal O}$ is a domain, $f(b)=0$. Thus $b$ defines a point of $U(\widetilde{\mathcal O})\subset X(\widetilde{\mathcal O})$. Finally, $e-d\ge1$, so $b$ has the same reduction as $a$, namely the image of $x$ in $X(\widetilde{k})$.
\end{proof}

\subsection{A uniform bound}

\begin{proof}[Proof of the uniform lifting assertion in Theorem~\ref{main_theorem}]
We first work at Iwahori level. For each $w\in\operatorname{Adm}(\mu)$, compose the curve $\gamma_w$ of Lemma~\ref{schubert_curve_lifting} with the natural map $\operatorname{Spec}k\pot{t}\to\mathbb A^1_k$ at the origin. The resulting formal curve has center $x_w$, and its generic point still maps into the relative smooth locus. By Lemma~\ref{curve_to_dvr_lift}, $x_w$ lifts over every complete DVR extension of $\mathcal O$ of ramification index at least $N_{\gamma_w}$. Since the curve is defined over $k$, the same $N_{\gamma_w}$ works for every finite extension of the residue field. The set $\operatorname{Adm}(\mu)$ is finite, so we may take
$$
N=\max_{w\in\operatorname{Adm}(\mu)}N_{\gamma_w}.
$$

Let $\widetilde{\mathcal O}$ be any complete DVR extension in the statement of the theorem, with residue field $\widetilde{k}$ and ramification index at least $N$. The points $x_w$ represent all the orbits of the positive loop Iwahori group in the special fiber, and every $x_w$, viewed as a $\widetilde{k}$-point, lifts over this same $\widetilde{\mathcal O}$. Lemma~\ref{orbit_one_point} therefore gives the surjectivity of
$$
\mathcal M(\widetilde{\mathcal O})\longrightarrow\mathcal M(\widetilde{k})
$$
at Iwahori level.

Finally, given the parahoric group scheme $\mathcal P$ in Theorem~\ref{main_theorem}, choose an alcove whose closure contains the facet defining $\mathcal P$, and let $\mathcal I$ be the corresponding Iwahori group scheme. By the Iwahori case just proved and Lemma~\ref{parahoric_reduce_to_Iwahori}, the reduction map for $\mathcal M_{\mathcal P}$ is surjective with the same bound as for $\mathcal M_{\mathcal I}$.
\end{proof}

We conclude by comparing the three approaches to the lifting problem developed in this paper.

For the standard minuscule Iwahori local models for $\mathrm{GL}_n$ and the Siegel Iwahori local models for $\mathrm{GSp}_{2g}$ over $\mathbb Z_p$, the strand method gives a self-contained construction of lifts for the standard orbit representatives. Lemma~\ref{orbit_one_point} then gives the same ramification bound for every point of the special fiber over a finite extension of $\mathbb F_p$. The basic object is a strand, whose vertices form a minimal nonempty set of indices closed under the coordinate replacements. Indeed, starting at any vertex and following the replacement arrows traverses the entire cycle. For $\mathrm{GL}_n$, we lift each strand separately and take the direct sum. In the Siegel case, we lift each singleton strand by its coordinate line, lift each self-dual strand separately, and treat each pair of distinct dual strands together. This decomposition also allows a finer analysis of the ramification required at individual points. For instance, in the rank-one Iwahori case for $\mathrm{GL}_n$, the minimum ramification index needed to lift a standard representative is exactly the number of vertices in its strand (Remark~\ref{rank_one_optimality}).

The Grassmann necklace method gives stronger control over the uniform ramification bound. For the same two families, it encodes the coordinate data in the maximal minors of an integer matrix. A diagonal rescaling then yields $N=n$ for $\mathrm{GL}_n$ with $0<r<n$ and $N=2g$ for $\mathrm{GSp}_{2g}$. These bounds are strictly smaller than the corresponding strand bounds when $1<r<n-1$ and $g>1$, respectively. The two methods give the same uniform bound when $r=1$ or $r=n-1$ for $\mathrm{GL}_n$, and when $g=1$ for $\mathrm{GSp}_{2g}$.

The curve method has the widest scope. It applies to every split parahoric local model covered by Theorem~\ref{main_theorem}, including those attached to non-minuscule cocharacters. After reducing to Iwahori level, we use the Schubert stratification to construct a curve through each standard representative. The generic point of each curve lies in the relative smooth locus, so applying Lemma~\ref{curve_to_dvr_lift} to these finitely many curves gives a uniform ramification bound.

\end{document}